\documentclass[11pt]{amsart}
 \usepackage{amsfonts,graphics,amsmath,amsthm,amsfonts,amscd,amssymb,amsmath,latexsym,multicol,
 mathrsfs}
\usepackage{epsfig,url}
\usepackage{flafter}
\usepackage{fancyhdr}
\usepackage{hyperref}
\hypersetup{colorlinks=true, linkcolor=black}
 \usepackage[matrix, arrow]{xy}
 \renewcommand{\mod}{\ \operatorname{mod}}

\DeclareMathOperator{\divi}{div}

\DeclareMathOperator{\Hom}{Hom}

\DeclareMathOperator{\Pic}{Pic}

\DeclareMathOperator{\Spec}{Spec}
\DeclareMathOperator{\Supp}{Supp}
\DeclareMathOperator{\Sym}{Sym}
\DeclareMathOperator{\vol}{vol}

\DeclareMathOperator{\rk}{rk}
\DeclareMathOperator{\Aut}{Aut}

 \numberwithin{equation}{subsection}
 \numberwithin{footnote}{subsection}
 \newtheorem{cor}[subsection]{Corollary}
 \newtheorem{lem}[subsection]{Lemma}
 \newtheorem{prop}[subsection]{Proposition}
 \newtheorem{thm}[subsection]{Theorem}

\theoremstyle{definition}

\newtheorem{constr}[subsection]{Construction}

\theoremstyle{remark}
\newtheorem{rem}[subsection]{Remark}
\newtheorem{exa}[subsection]{Example}

 \newcommand{\N}{\mathbb N}
 \newcommand{\PP}{\mathbb P}
 \newcommand{\A}{\mathbb A}
 \newcommand{\Q}{\mathbb Q}
 \newcommand{\R}{\mathbb R}
 \newcommand{\Z}{\mathbb Z}
  \newcommand{\C}{\mathbb C}
 
\title{\large F\MakeLowercase{unctorial divisor rules and moduli of polarised varieties}}
\author{\large C\MakeLowercase{aucher} B\MakeLowercase{irkar}}
\date{\today}
\begin{document}
\maketitle

\begin{abstract}
We study the problem of canonically choosing effective divisors
from the geometry of a polarised variety, with the aim of
constructing moduli morphisms and compactifications.
We introduce functorial divisor rules, which assign effective
divisors compatibly with families, allowing us to transform
certain classes of polarised varieties into stable minimal
models. Such rules induce morphisms to projective moduli spaces
and, under suitable hypotheses, yield projective compactifications
of the source moduli spaces.

A general mechanism for producing these divisors is provided
by cokernels of generically invertible morphisms of reflexive
sheaves. We develop this approach using sheaves of principal
parts and jet evaluation, including for varieties and pairs
with klt singularities. We investigate the associated notion
of jet stability and establish numerical, functoriality and
reconstruction properties of jet divisors. The resulting
moduli morphisms are quasi-finite whenever the source coarse
moduli spaces are of finite type.

We establish jet stability in a wide range of geometric
settings, including infinite series of families of polarised
K3 and abelian surfaces, general Fano-polarised Enriques
surfaces, and Fano varieties of lines on general smooth
cubic fourfolds, obtaining normal projective compactifications
of the corresponding jet-stable moduli spaces. Further
examples involving singular Calabi--Yau varieties, Fano
varieties and toric varieties illustrate the scope of the
construction.
\end{abstract}

\tableofcontents

%%%%%%%%%%%%%%%%%%%%%%%%
%%%%%%%%%%%%%%%%%%%%%%%%%%

\section{\bf Introduction}

We work over an algebraically closed field $k$ of characteristic zero.

\medskip
\noindent{\textbf{\sffamily Canonical marking of divisors in linear systems.}}
Given a projective variety $X$ and a divisor class $A$, can one
construct an effective divisor canonically determined by the
geometry of $X,A$? In general, the linear system $|A|$ has no
distinguished member, and choosing one requires auxiliary data.
However, in many contexts geometric properties of $X,A$
may single out certain loci and hence determine effective divisors
without arbitrary choices. One of the principal aims of this paper
is to initiate a systematic study of such \emph{canonical 
markings}, invariant under automorphisms of $X,A$. These markings
need not belong to $|A|$ itself, but may lie in linear systems
naturally associated to $X,A$.

Our guiding principle is to look for \emph{degenerate geometry} associated
to $|A|$ and related linear systems. For example, if $h^0(X,A)=2$, the pencil defines a
rational map to $\PP^1$, and its special fibres may give distinguished
divisors. If $\dim X=d$ and $h^0(X,A)=d+1$, a dominant rational map
$X\dashrightarrow\PP^d$ determines a Jacobian divisor. More generally,
singular members of a linear system, special incidence conditions, and
subschemes imposing fewer than the expected number of conditions on
$H^0(X,A)$ give rise to natural degeneracy loci. In particular, the failure
of fat points to impose independent conditions will lead to the jet
divisors considered in this paper. 

\medskip
\noindent{\textbf{\sffamily From moduli of polarised varieties to moduli of stable minimal models.}}
Our primary motivation is to make such markings in moduli theory. We work with
\emph{polarised minimal models} $X,A$: the canonical divisor $K_X$ is semi-ample,
and $A$ is a Weil divisor class so that 
$K_X+tA$ is ample for all sufficiently small $t>0$ (so $A$ is ample over the contraction defined by $K_X$). This includes the
Calabi--Yau case $K_X\equiv0$ with $A$ ample. 

Suppose the geometry of
$X,A$ singles out an effective divisor $D$ in a suitable positive
combination of $A$ and $K_X$. Under the natural singularity conditions,
$X,D$ is then a \emph{stable minimal model}. We are thus led to a passage from
minimal models polarised by \emph{divisor classes} to minimal models
polarised by \emph{actual effective divisors}, for which projective moduli
spaces are available \cite{Birkar-Moduli}. The essential additional requirement is that the
marking vary compatibly as $X,A$ varies in a family.

In Section~\ref{sec-functorial-divisor-rules} we formulate this through
\emph{functorial divisor rules}. Such a rule assigns an effective relative
divisor to each family in a prescribed moduli problem, compatibly with
isomorphisms and arbitrary base change, and turns it into a family of
stable minimal models. Although we focus on divisor rules on minimal models in this paper but they make sense in more general moduli contexts and can be defined similarly.  

The first main result may be summarised as in the next theorem.
Before stating the theorem let us emphasize that in this paper base schemes parametrising families are reduced and locally Noetherian unless stated otherwise (see the conventions paragraph at the end of this introduction). This is because the current version of \cite{Birkar-Moduli} is developed in this setting.

\begin{thm}[Moduli morphisms and compactifications]
\label{thm-intro-moduli}
Let $\mathfrak F$ be a moduli functor of polarised minimal models with a
reduced separated coarse moduli space $M_{\mathfrak F}$ of finite type,
and let $\mathfrak R$ be a functorial divisor rule on $\mathfrak F$
with fixed target numerical data $\Xi'$. Then:
\begin{enumerate}
\item The rule induces a natural morphism
$$
\rho_{\mathfrak R}:M_{\mathfrak F}\longrightarrow M_{\Xi'},
$$
where $M_{\Xi'}$ is the projective coarse moduli space of the
corresponding stable minimal models.
\item If $\mathfrak R$ is reconstructible, then $\rho_{\mathfrak R}$
is injective on geometric points, and hence quasi-finite.
\item If $\rho_{\mathfrak R}$ is a locally closed immersion, the reduced
closure of its image is a projective compactification of $M_{\mathfrak F}$.
\item If $M_{\mathfrak F}$ is normal and $\rho_{\mathfrak R}$
is quasi-finite, normalising the image closures in the
function fields of the source components gives a normal
projective compactification. 
\end{enumerate}
\end{thm} 

The theorem follows from Propositions~\ref{prop-rule-moduli-morphism}
and \ref{prop-rule-moduli-morphism-reconstructible},
Theorems~\ref{thm-compactification-by-divisor-rule}, 
and \ref{thm-normalised-rule-compactification} 
(also see Corollary~\ref{cor-normalised-rule-injective}).
Thus a canonical choice of divisor produces more than a numerical
invariant: it produces a morphism between moduli spaces and, under
natural hypotheses, a projective compactification. Reconstructibility
is the corresponding Torelli problem: does the marked variety $X,D$
recover the original polarisation class $A$? The compactifications
above have a modular interpretation through stable-minimal-model
limits, even when the original polarisation does not extend to a
limiting fibre.

There are precedents for using distinguished divisors to construct
modular compactifications. The simplest is the theta divisor of a
principally polarised abelian variety, underlying the theory
of stable semiabelic pairs in \cite{Alexeev-Semiabelic}.
For K3 surfaces, recognisable divisors are used to
construct KSBA compactifications, with further developments for
elliptic K3 surfaces
\cite{Alexeev-Engel-K3,Alexeev-Brunyate-Engel}.
Mirror symmetry provides another source of distinguished divisors:
canonical theta functions have been used in the study of
KSBA moduli of log Calabi--Yau surfaces
\cite{Gross-Hacking-Keel,Alexeev-Arguz-Bousseau}.

These constructions concern particular geometric settings;
our aim is to develop systematic methods for producing
canonical markings and modular compactifications across
a broad range of moduli problems. In these settings,
the KSBA and stable minimal model compactifications
agree. However, since we consider polarised minimal
models of arbitrary Kodaira dimension, it is more
natural to work with moduli spaces of stable minimal
models as our target spaces.

\medskip
\noindent{\textbf{\sffamily Cokernel divisors.}}
How can one associate a distinguished divisor to $X,A$ without making arbitrary choices? A main
mechanism, developed in Section~\ref{sec-canonically-determined-divisors},
is to take the determinant of a morphism of sheaves that is generically
an isomorphism. The resulting divisor measures, in codimension one,
precisely where that generic isomorphism fails.

\begin{thm}[Cokernel divisors]
\label{thm-intro-cokernel}
Let $X$ be a normal variety, and let
$$
\Phi:\mathcal E\longrightarrow\mathcal F
$$
be a generically invertible morphism of coherent reflexive sheaves
of the same positive rank. Then the following hold:
\begin{enumerate}
\item $\Phi$ determines a distinguished effective
Weil divisor $D_\Phi$ such that, for every prime divisor $P$ on $X$,
$$
\operatorname{mult}_P D_\Phi
=\operatorname{length}_{\mathcal O_{X,\eta_P}}
(\operatorname{coker}\Phi)_{\eta_P}.
$$
\item $D_\Phi=0$ if and only if $\Phi$ is an isomorphism.
\end{enumerate}
\end{thm}

The theorem follows from Proposition~\ref{prop-determinantal-divisor}.
There is also a relative version of the construction in a
more general setting. If $p:X\to S$ is a flat morphism
locally of finite presentation with geometrically integral
fibres, and $\Phi$ is a morphism of locally free sheaves
of the same rank which is generically invertible on every
geometric fibre, then its determinant defines a relative
effective Cartier divisor whose formation commutes with
arbitrary base change; see
Proposition~\ref{prop-determinantal-divisors-families}.

The theorem is especially useful when the geometry of $X,A$
canonically supplies the sheaves $\mathcal E,\mathcal F$ and the
morphism $\Phi$ between them. In this case the cokernel divisor
makes a distinguished choice without introducing auxiliary data.
Our main application in this paper uses sheaves of principal parts
and their natural jet evaluation morphisms, as explained below.
However, this is only one instance of a much broader principle:
different geometric structures associated to $X,A$ may give rise
to different canonical morphisms of sheaves, and hence to different
effective divisors and moduli morphisms. We will say more about this later in this introduction.

Note that cokernel divisors associated to generically invertible morphisms of
sheaves also play an important role in the study of sheaf stable pairs
and birational geometry in \cite{BJS,BJSW}.

\medskip
\noindent{\textbf{\sffamily Principal parts, Jet divisors and jet stability.}}
Our principal construction arises from the conditions imposed on
sections by non-reduced points. Let $X$ be a normal variety of dimension $d$, let $A$ be a $\Q$-Cartier integral Weil divisor class. The locus of smooth closed points $x\in X$ at which the
zero-dimensional subscheme defined by $\mathfrak m_x^{m+1}$
imposes fewer than the expected number of conditions on
$H^0(X,A)$ is canonically determined by $X,A$. When the
corresponding jet evaluation morphism is generically an
isomorphism, the closure of this locus in $X$ is the support
of a natural effective divisor, obtained as the determinant
divisor of the jet evaluation into the sheaf of principal
parts which we will now explain.

Write
$$
U:=X_{\mathrm{reg}},\qquad j:U\hookrightarrow X.
$$
On $U\times U$, let $\Delta$ be the diagonal and $\Delta^{(m)}$
its $m$-th infinitesimal neighbourhood, defined by $I_\Delta^{m+1}$.
The canonical quotient
$$
\mathcal O_{U\times U}\longrightarrow\mathcal O_{\Delta^{(m)}}
$$
induces, after tensoring with the pullback of $\mathcal O_U(A|_U)$
from the second factor and pushing forward along the first,
the principal-parts sheaf $P_U^m(A|_U)$ and its jet evaluation morphism.
Since $X$ is normal, $X\setminus U$ has codimension at least two.
Taking reflexive extension gives
$$
P_X^{[m]}(A):=j_*P_U^m(A|_U)
$$
and the natural jet evaluation morphism
$$
j_A^{[m]}:H^0(X,A)\otimes\mathcal O_X\longrightarrow P_X^{[m]}(A).
$$
At a smooth point
$x\in U$, the jet evaluation records sections modulo
$\mathfrak m_x^{m+1}$, so its degeneracy detects unexpectedly high
vanishing at $x$. The reflexive construction retains this information
in codimension one on a singular variety.

Put
$$
r_{d,m}:=\binom{d+m}{d},\qquad
c_{d,m}:=\binom{d+m}{d+1}.
$$
The reflexive sheaf $P_X^{[m]}(A)$ has rank $r_{d,m}$. We say that
$X,A$ is \emph{$m$-jet stable} if $j_A^{[m]}$ is generically an
isomorphism; in particular, $h^0(X,A)=r_{d,m}$. Its determinant on
$U$ extends uniquely as an effective Weil divisor on $X$, called
the \emph{jet divisor} $R_m(X,A)$. The construction and its
moduli-theoretic consequences, proved in
Section~\ref{sec-jet-evaluation-rules}, can be summarised as follows.

The sheaf of principal parts $P_X^{[m]}(A)$ is also commonly
called the $m$-th jet bundle of $A$ (at least in the smooth case); we use the terminology
``principal parts'' for the sheaf and ``jets'' for the associated
evaluation maps and divisors.

\begin{thm}[Jet divisors and moduli morphisms]
\label{thm-intro-jets}
Let $X,A$ be a projective $m$-jet stable variety of
dimension $d$, where $X$ is klt and $A$ is a $\Q$-Cartier
integral Weil divisor class. Then $R_m(X,A)$ is an effective
$\Q$-Cartier integral Weil divisor satisfying
$$
R_m(X,A)\sim r_{d,m}A+c_{d,m}K_X.
$$
Its formation is compatible with isomorphisms and, in
$m$-jet stable families, with arbitrary divisorial base
change. Moreover:
\begin{enumerate}
\item On a moduli functor of klt polarised minimal models (with zero boundary),
$m$-jet stability defines a locally closed subfunctor.
If the sheaves of sections are locally free and compatible
with arbitrary base change, this subfunctor is open.

\item The jet divisor defines a functorial divisor rule
on the jet-stable subfunctor. If the numerical polynomial
of the source is $\sigma(t)$, the corresponding target
polynomial is
$$
\sigma'(t)=(1+c_{d,m}t)^d
\sigma\!\left(\frac{r_{d,m}t}{1+c_{d,m}t}\right).
$$

\item The jet divisor determines the polarisation up to
$r_{d,m}$-torsion in the Weil divisor class group.
In particular, vanishing of $\operatorname{Cl}(X)[r_{d,m}]$
on the geometric fibres gives reconstructibility of the
jet rule, including in families.

\item If the jet-stable subfunctor admits a coarse moduli
space of finite type, the jet rule induces a quasi-finite
morphism to a projective moduli space of stable minimal
models. If the source coarse moduli space is separated
and normal, the rule gives a normal projective
compactification as in Theorem~\ref{thm-intro-moduli}.
\end{enumerate}
\end{thm}

The theorem follows from
Propositions~\ref{prop-klt-relative-jet-divisors}
and \ref{prop-jet-reconstruction},
Corollary~\ref{cor-jet-reconstruction-families},
Theorems~\ref{thm-jet-stable-locus}
and \ref{thm-jet-rules-moduli},
and Corollary~\ref{cor-jet-compactifications}.

\medskip
\noindent{\textbf{\sffamily Pairs.}}
We have described the main ideas and results without boundaries for simplicity.
The constructions naturally extend to klt pairs $(X,B),A$, using
reflexive principal parts and a boundary-corrected jet divisor;
the precise formulation and proofs are given in
Section~\ref{sec-jet-evaluation-rules}.

\medskip
\noindent{\textbf{\sffamily Examples and applications.}}
In Section 6 we investigate jet stability and jet divisors
in a wide range of geometric settings. The examples presented
there illustrate the scope of the general machinery and
represent only a small sample of its potential applications,
leaving considerable room for further investigation.
For every $m\geq1$,
using Zahariuc's interpolation theorem, we establish
$m$-jet stability for general primitively polarised K3
and abelian surfaces of appropriate degrees, giving normal
projective compactifications of the corresponding jet-stable
moduli spaces. We establish $2$-jet and $5$-jet stability
for general Fano-polarised Enriques surfaces with respect
to the original and doubled polarisations, respectively.
We also establish $2$-jet stability for the Pl\"ucker-polarised
Fano varieties of lines on general smooth cubic fourfolds,
identify their jet divisors with the degeneracy divisors
of their second fundamental forms, and obtain a normal
projective compactification of a dense open subset of
the moduli space of smooth cubic fourfolds.

We construct jet-stable singular Calabi--Yau varieties,
including examples with non-Cartier polarisations.
We relate jet divisors to Jacobian divisors and classical
Wronskians, and give a combinatorial characterisation
of jet stability and an explicit formula for jet divisors
on toric varieties. We also discuss canonical markings
on Fano varieties arising from jets and other geometric
constructions.

\medskip
\noindent{\textbf{\sffamily Problems and further directions.}}
The results of this paper are intended as a starting point of 
a broader program. The general theory provides a mechanism
for constructing moduli morphisms and compactifications, while
the examples reveal a large collection of geometric questions.
We highlight some directions for further research.

\begin{enumerate}
\item \emph{Jet stability.}
Investigate jet stability systematically for different classes
of varieties, in arbitrary dimension and for higher jet orders.
Determine the geometry of jet divisors and the loci where jet
stability fails. An important direction is the study of relative
jet constructions on fibrations, especially Iitaka fibrations
of varieties of intermediate Kodaira dimension.

\item \emph{Geometry of moduli morphisms.}
For the divisor rules constructed here and in future work,
study the resulting moduli morphisms in concrete examples.
Determine their images, degrees, reconstruction properties,
and whether they are locally closed immersions.

\item \emph{Boundary geometry.}
Describe the boundary objects of compactifications obtained
from divisor rules. Determine their singularities and geometric
structures, and investigate how much information about the
original polarised varieties and their canonical markings
is retained in the stable limits.

\item \emph{Comparison with existing compactifications.}
Investigate how the compactifications obtained from divisor
rules are related to those arising from GIT, Hodge theory,
toroidal constructions, and K-moduli. For K3 surfaces, compare with \cite{Alexeev-Engel-K3,Alexeev-Brunyate-Engel}.

\item \emph{Comparison of different divisor rules.}
A given moduli problem may admit several natural divisor rules,
each producing a potentially different moduli morphism and compactification.
Study the relationships among these compactifications,
their common refinements, and the birational transformations
between them. In particular, investigate whether the collection
of compactifications associated to different rules reveals
new structures in the birational geometry of the original
moduli space.

\item \emph{Further divisor rules.}
Find new geometric constructions that canonically assign
effective divisors to polarised varieties. There are many
potential sources of such constructions, including evaluation
and Gaussian maps, interpolation on Hilbert schemes of points,
higher diagonals, etc. More generally, kernels on products of varieties
and their Fourier--Mukai transforms, differential forms,
variations of Hodge structure, and deformation-theoretic
constructions may provide natural morphisms of sheaves
whose degeneracy loci give rise to canonical markings.

A particularly general source of candidates is the evaluation
morphism
$$
H^0(X,\mathcal F)\otimes_k\mathcal O_X
\longrightarrow\mathcal F
$$
and its jet variants
$$
H^0(X,\mathcal F)\otimes_k\mathcal O_X
\longrightarrow P_X^m(\mathcal F)
$$
for a coherent sheaf $\mathcal F$ canonically associated to $X$
or $X,A$. When such a morphism is generically invertible,
its cokernel determines an effective divisor (under suitable
reflexivity assumptions). More generally, when it is
generically surjective, the divisorial part of the zero
scheme of its maximal minors gives a canonical effective
divisor.
\end{enumerate}

These problems suggest a program extending well beyond the
particular jet construction developed in this paper. Even a
systematic study of jet stability and its associated moduli
morphisms would encompass a large range of varieties and
moduli problems. The broader objective is to understand how
different canonical geometric markings give rise to different
modular compactifications, and what the resulting collection
of compactifications reveals about the underlying moduli spaces. 

\medskip
\noindent{\textbf{\sffamily Conventions.}}
Base schemes parametrising families are reduced and locally
Noetherian unless stated otherwise. Moduli functors and base changes
are understood on this category. We follow the terminology for
stable minimal models and their families in \cite{Birkar-Moduli},
which uses ingredients from the stable pair theory in
\cite{Kollar-Moduli}. Moduli spaces are assumed to be schemes unless stated otherwise.

\medskip
\noindent{\textbf{\sffamily Acknowledgements.}}
This project was initiated at the beginning of September 2026 and completed gradually. This work was supported
by a grant of Tsinghua University and a grant of the National Program of Overseas
High Level Talent. The key ideas underlying the machinery for producing
distinguished divisors were developed by the author.
AI (ChatGPT) was used as a research assistant to explore
the literature and related topics, check proofs, and
work out examples.

%%%%%%%%%%%%%%%%%%%%%%%%%

\section{\bf Preliminaries}

\subsection{Divisors and their classes}
\label{subsec-divisor-classes}

We recall relative Cartier and Mumford divisor classes,
allowing the total space of a family to be nonnormal. We will sometimes abuse notation and use divisors and their associated sheaves and invertible sheaves interchangeably. 

\emph{Relative Cartier classes.}
Let $p:X\to S$ be a morphism of schemes. Put
$$
\Pic(X/S):=\Pic(X)/p^*\Pic(S).
$$
Thus two line bundles on $X$ represent the same relative
Cartier class if they differ by the pullback of a line
bundle from $S$. These classes admit natural pullbacks
under arbitrary base change.

\emph{Relative Mumford classes.}
Assume now that $p$ is flat and locally of finite
presentation, with geometrically $S_2$ fibres of pure
dimension $d>0$. 
An open subset $U\subseteq X$ is \emph{relatively big}
if
$$
\operatorname{codim}_{X_{\bar s}}
(X_{\bar s}\setminus U_{\bar s})\geq 2
$$
for every geometric point $\bar s\to S$.
Following \cite[Definition 7.8 and (7.8.1)]{Kollar-Moduli},
we define
$$
\operatorname{MCl}(X/S)
:=
\varinjlim_U\Pic(U/S),
$$
where $U$ runs over relatively big open subsets.
Thus classes are represented by line bundles on such
open subsets, modulo pullbacks from $S$, and two
representatives are equivalent if they agree in this
sense after further relatively big restriction.

Every effective relative Mumford divisor $D$ determines a
class in $\operatorname{MCl}(X/S)$, and divisorial addition
agrees with addition of these classes. Recall that effective
relative Mumford divisors are schematic closures of relative
effective Cartier divisors on suitable relatively big open
subsets, satisfying the conditions of
\cite[Definitions 4.24 and 4.68]{Kollar-Moduli}.

For two such divisors, relative linear equivalence means
$$
D_1\sim_p D_2
\quad\Longleftrightarrow\quad
\mathcal O_X(-D_1)
\simeq
\mathcal O_X(-D_2)\otimes p^*\mathcal N
$$
for some $\mathcal N\in\Pic(S)$.

By the relative $S_2$ extension property
\cite[Proposition 3.5]{Hassett-Kovacs}, restriction
induces an injection
$$
\Pic(X/S)\hookrightarrow\operatorname{MCl}(X/S).
$$
We identify $\Pic(X/S)$ with its image. A class
$A\in\operatorname{MCl}(X/S)$ is called $\Q$-Cartier
if $mA\in\Pic(X/S)$ for some integer $m>0$.

If $A$ is represented by a line bundle $L_U$ on a
relatively big open subset $j:U\hookrightarrow X$,
then $j_*L_U$ is coherent and reflexive by
\cite[Corollary 3.7]{Hassett-Kovacs}.
We write $\mathcal O_X(A)$ for such a representative
divisorial sheaf, determined up to tensoring by a
pullback from $S$. If $A$ is Cartier, we may take
$\mathcal O_X(A)$ to be invertible.

Every base change $T\to S$ induces
$$
\operatorname{MCl}(X/S)
\longrightarrow
\operatorname{MCl}(X_T/T).
$$
For relative Mumford divisors this is induced by
divisorial pullback, which need not agree with ordinary
scheme-theoretic pullback.

\begin{lem}
\label{lem-mumford-cartier-class}
Let $p:X\to S$ be as above, and let $D$ be an effective
relative Mumford divisor. If
$$
D\in\Pic(X/S)
$$
as a class in $\operatorname{MCl}(X/S)$, then $D$ is an
effective Cartier divisor on $X$.
\end{lem}

\begin{proof}
Choose a line bundle $\mathcal L$ representing the class
of $D$. On a suitable relatively big open subset
$j:U\hookrightarrow X$, we have
$$
\mathcal O_U(-D|_U)
\simeq
\mathcal L^{-1}|_U\otimes p_U^*\mathcal N
$$
for some $\mathcal N\in\Pic(S)$.
Since $D$ is the schematic closure of its restriction
to $U$, the relative $S_2$ extension property gives
$$
\begin{aligned}
\mathcal O_X(-D)
&\simeq j_*\mathcal O_U(-D|_U)\\
&\simeq\mathcal L^{-1}\otimes p^*\mathcal N.
\end{aligned}
$$
Thus the ideal sheaf of $D$ is invertible, so $D$ is
Cartier.
\end{proof}

\emph{Rational and étale classes.}
We write
$$
\operatorname{MCl}(X/S)_{\Q}
:=
\operatorname{MCl}(X/S)\otimes_{\Z}\Q.
$$
For relative rational divisor classes, the notation
$D_1\sim_{\Q,p}D_2$ means equality in this group.

The presheaves
$$
T\longmapsto\Pic(X_T/T),
\qquad
T\longmapsto\operatorname{MCl}(X_T/T)
$$
on the category of $S$-schemes have associated étale
sheaves, denoted respectively by
$$
\underline{\Pic}_{X/S}^{\,\mathrm{et}},
\qquad
\underline{\operatorname{MCl}}_{X/S}^{\,\mathrm{et}}.
$$
Their sections over $S$ are called étale Cartier and
étale Mumford classes. Such classes are represented
étale locally on $S$ by the corresponding relative
classes, compatibly on overlaps.

An étale Mumford class is $\Q$-Cartier if, étale locally
on $S$, some positive multiple is a relative Cartier
class. These notions should not be confused with
étale sheafification of moduli functors of families.

\subsection{Polarised minimal models}
\label{subsec-polarised-pairs}

Fix
$$
d\in\Z_{>0},\qquad c\in\Q_{\ge 0},\qquad
\rm{finite} \ \Gamma\subset\Q_{>0},\qquad \sigma\in\Q[t],
$$
and put $\Phi_c=c\Z_{\geq0}$. We denote by
$$
\mathcal F_{\rm slc}(d,\Phi_c,\Gamma,\sigma)
$$
the class of \emph{$(d,\Phi_c,\Gamma,\sigma)$-polarised minimal models}
$(X,B),A$ satisfying:
\begin{itemize}
\item $(X,B)$ is a projective connected slc pair of dimension $d$;
\item the coefficients of $B$ are in $\Phi_c$;
\item $K_X+B$ is semi-ample, defining a contraction $f:X\to Z$;
\item $A$ is a $\Q$-Cartier integral Mumford divisor class which is ample
over $Z$;
\item we have
$$
\vol(A|_F)\in\Gamma
$$
for the general fibres $F$ of $f$ over any irreducible component of $Z$;
\item and
$$
\vol(K_X+B+tA)=\sigma(t)
\quad \mbox{for} \quad 0<t\ll 1.
$$
\end{itemize}
The main differences with the notion of a stable minimal model introduced
in \cite{Birkar-Moduli} are that $A$ is just a divisor class rather than
an effective actual divisor and that we do not impose singularity conditions on $A$. 

Since $A$ is ample over $Z$, the divisor $K_X+B+tA$ is ample for
sufficiently small $t>0$. Thus $\sigma$ is the intersection polynomial
$$
(K_X+B+tA)^d
$$
near $t=0$. In particular, $\deg\sigma\leq d$.

When $K_X+B\equiv0$, the contraction $f$ is constant, $A$ is globally
ample, and
$$
\vol(A)\in\Gamma,\qquad
\sigma(t)=A^dt^d=\vol(A)t^d.
$$
For a zero-dimensional general fibre, we use the convention
$\vol(A|_F)=1$.

\subsection{Families and moduli functors}
\label{subsec-families-polarised-pairs}

A \emph{family of $(d,\Phi_c,\Gamma,\sigma)$-polarised minimal models}
$$
(X,B),A\to S
$$
over a base scheme $S$ consists of:
\begin{itemize}
\item a projective locally stable family $(X,B)\to S$,
\item a $\Q$-divisor $B=cM$, where $M$ is a relative Mumford divisor,
\item a $\Q$-Cartier integral relative Mumford class $A\in\operatorname{MCl}(X/S)$,
\end{itemize}
such that every geometric fibre $(X_{\bar s},B_{\bar s}),A_{\bar s}$
belongs to $\mathcal F_{\rm slc}(d,\Phi_c,\Gamma,\sigma)$ over
$k(\bar s)$ (here $\bar s$ is Spectrum of an algebraically closed field containing $k(s)$). 
We will sometimes refer to such geometric fibres as \emph{geometric object} in $\mathfrak{F}$. 
Also $B_{\bar s},A_{\bar s}$ are obtained by divisorial
pullback. Local stability is understood as in \cite[Definition--Theorem 4.7]{Kollar-Moduli} and we assume that $K_{X/S}+B$ is $\Q$-Cartier globally over $S$ (note we are working on locally Noetherian spaces unlike \cite{Kollar-Moduli}).
And relative Mumford divisors and their divisorial
pullbacks as in \cite[Definition 4.68]{Kollar-Moduli};
see also \cite[Sections 7.1--7.2]{Birkar-Moduli}.

An \emph{isomorphism} between families of polarised minimal models over \(S\) is an isomorphism of the underlying families preserving the boundary \(B\) and the divisor class \(A\) over \(S\).
The resulting contravariant functor on reduced locally Noetherian
$k$-schemes is denoted by
$$
\mathfrak F_{\rm slc}(d,\Phi_c,\Gamma,\sigma):
\operatorname{Sch}^{\mathrm{red,ln}}_k
\longrightarrow\operatorname{Sets},
$$
where $\mathfrak F_{\rm slc}(d,\Phi_c,\Gamma,\sigma)(S)$ is the set of
isomorphism classes of such families over $S$, with pullback induced by
base change of the family, the boundary, and the relative divisor
class. 

By a \emph{subfunctor} $\mathfrak F\subseteq\mathfrak F_{\rm slc}(d,\Phi_c,\Gamma,\sigma)$ we mean subsets
$$
\mathfrak F(S)\subseteq\mathfrak F_{\rm slc}(d,\Phi_c,\Gamma,\sigma)(S)
$$
for every base $S$, such that pullback along every morphism $T\to S$
carries $\mathfrak F(S)$ into $\mathfrak F(T)$. A subfunctor may restrict the allowed families, not
merely their geometric fibres.
When retaining families and their isomorphisms, we write
$\mathfrak F^{\mathrm{gpd}}(S)$ for the full subgroupoid
of the ambient family groupoid $\mathfrak F_{\rm slc}(d,\Phi_c,\Gamma,\sigma)^{\mathrm{gpd}}(S)$
consisting of objects whose isomorphism classes belong to
$\mathfrak F(S)$.

Important subfunctors include
$$
\mathfrak F_{\rm lc}(d,\Phi_c,\Gamma,\sigma)
\quad\text{and}\quad
\mathfrak F_{\rm klt}(d,\Phi_c,\Gamma,\sigma)
$$
requiring the geometric fibres to be lc or klt.

\medskip
\noindent\textit{\'Etale sheafification and stackification.}
We write $\mathfrak F^{\rm et}$ for the associated \'etale sheaf of the
set-valued presheaf $\mathfrak F$, with its natural map
$$
\mathfrak F\longrightarrow\mathfrak F^{\rm et}.
$$
This map induces a bijection on values over algebraically closed field
extensions of $k$. Sheafification however may identify distinct families that
become isomorphic \'etale locally, and may introduce classes that are
only locally represented by actual families. Thus
$\mathfrak F^{\rm et}$ does not retain the isomorphisms and
automorphisms of families.

Similarly, let $\mathcal F$ denote the \'etale stackification of
$\mathfrak F^{\mathrm{gpd}}$. This is a stack in groupoids on our
category of reduced bases, retaining isomorphisms and automorphisms,
but possibly introducing objects not represented by global families
in the original moduli problem. The stack $\mathcal F$ need not be
algebraic.

\begin{lem}[Sheafification, stackification and coarse moduli spaces]
\label{lem-etale-sheafification-coarse}
For every scheme (or algebraic space) $Y$ over $k$, write
$$
\underline Y(S)=\Hom(S,Y).
$$
There are canonical bijections
$$
\operatorname{Hom}(\mathcal F,\underline Y)
\simeq
\operatorname{Nat}(\mathfrak F,\underline Y)
\simeq
\operatorname{Nat}(\mathfrak F^{\rm et},\underline Y)
$$
where $\underline Y$ is viewed as a stack with only identity
automorphisms in the first term.

Consequently, $\mathfrak F$, $\mathfrak F^{\rm et}$ and
$\mathcal F$ have canonically the same coarse moduli space,
as a scheme (or algebraic space), whenever any one of them
admits one, in the sense of our category of reduced bases.
\end{lem}

\begin{proof}
We regard $\underline Y$ as a stack with only identity
automorphisms. A morphism from $\mathfrak F^{\mathrm{gpd}}$
to $\underline Y$ is equivalent to a natural transformation
from $\mathfrak F$ to $\underline Y$, since isomorphic families
must have the same image. By the universal property of
stackification, this gives the first bijection
$$
\operatorname{Hom}(\mathcal F,\underline Y)
\simeq
\operatorname{Nat}(\mathfrak F,\underline Y);
$$
see \cite[Lemmas 8.9.1--8.9.2, Tag 02ZO]{Stacks}.
Indeed, uniqueness follows since every object of $\mathcal F$
is \'etale locally represented by an object of
$\mathfrak F^{\mathrm{gpd}}$ and $\underline Y$ is an \'etale sheaf.

The second bijection follows from the universal property
of sheafification, since $\underline Y$ is an \'etale sheaf;
see \cite[Proposition 7.10.12, Tag 00W1]{Stacks}.

Now let $K/k$ be an algebraically closed field extension.
Every \'etale covering of $\Spec K$ admits a section.
Consequently, sheafification and stackification do not
change isomorphism classes over $K$, giving canonical
bijections
$$
\mathfrak F(K)\simeq
\mathfrak F^{\mathrm{et}}(K)
\simeq \pi_0\mathcal F(K).
$$
Thus the three moduli problems have the same geometric
isomorphism classes and, by the bijections above, the same
universal mapping property for algebraic spaces.
The assertion about coarse moduli spaces follows.
\end{proof}

\medskip
\noindent\textit{Subsequent sections.}
For most of the paper, we work directly with the moduli functor
$\mathfrak F$, whose objects are families defined globally over
the base with relative divisor classes in $\operatorname{MCl}(X/S)$.
We use $\mathfrak F^{\mathrm{gpd}}$ when retaining families and
their isomorphisms. In a few places, we also use the \'etale
sheafification $\mathfrak F^{\rm et}$, the stackification
$\mathcal F$, or \'etale Mumford classes on a fixed family.
No algebraicity assumption is made on $\mathcal F$.

\subsection{Stable minimal models}

We recall the definition of stable minimal models and their
families from \cite{Birkar-Moduli}.
A \emph{stable minimal model} $(X,B),D$ consists of:
\begin{itemize}
\item a projective connected slc pair $(X,B)$;
\item an effective $\Q$-divisor $D\geq 0$;
\item $K_X+B$ is semi-ample, defining a contraction $f:X\to Z$;
\item $D$ is ample over $Z$, equivalently
$K_X+B+tD$ is ample for $0<t\ll 1$;
\item $(X,B+tD)$ is slc for $0<t\ll 1$.
\end{itemize}

Fix numerical data
$$
\Xi=(d,\Phi_c,\Gamma,\sigma)
$$
as above. A \emph{$\Xi$-stable minimal model} is a stable minimal
model $(X,B),D$ such that
\begin{itemize}
\item $\dim X=d$ and the coefficients of $B,D$ belong to $\Phi_c$;
\item $\vol(D|_F)\in\Gamma$ for the general fibres $F$ of
$f$ over any irreducible component of $Z$;
\item $\vol(K_X+B+tD)=\sigma(t)$ for $0<t\ll 1$.
\end{itemize}

A \emph{family of $\Xi$-stable minimal models}
$$
(X,B),D\to S
$$
over a reduced locally Noetherian base $S$ consists of a
projective family $X\to S$ and effective $\Q$-divisors
$B=cM$, $D=cN$, where $M,N$ are relative Mumford divisors,
such that:
\begin{itemize}
\item $(X,B+tD)\to S$ is locally stable for every sufficiently
small rational $t\geq 0$;
\item every geometric fibre
$(X_{\bar s},B_{\bar s}),D_{\bar s}$ is a
$\Xi$-stable minimal model.
\end{itemize}
Here the fibre divisors are obtained by divisorial pullback.

We denote by $\mathfrak S_{\rm slc}(\Xi)$ the corresponding
moduli functor of isomorphism classes of families.
By \cite[Theorem 1.14]{Birkar-Moduli}, it admits a projective
coarse moduli space $M_{\rm slc}(\Xi)$.

%%%%%%%%%%%%%%%%%%
%%%%%%%%%%%%%%%%%%

\section{\bf Functorial divisor rules}
\label{sec-functorial-divisor-rules}

The purpose of this section is to introduce functorial divisor rules formalising the idea of choosing a ``canonical" effective divisor in the linear system $|A|$ or some other associated linear system on a variety $X$ equipped with a divisor class $A$. Since we are mainly concerned with moduli of polarised minimal models, we will introduce functorial divisor rules in this context but emphasize that the framework makes sense in a more general setting. 
In the context of moduli of polarised varieties, such a rule gives a natural transformation
from the moduli functor of the class to a corresponding moduli functor
of stable minimal models. It provides a convenient framework as we
construct such rules by various geometric methods and apply the
machinery without repeating the moduli arguments.

\subsection{Functorial divisor rules}
\label{subsec-definition-divisor-rules}

A functorial divisor rule $\mathfrak R$ associates to a polarised
minimal model $(X,B),A$ a divisor
$$
D_{\mathfrak R}(X,B,A)\geq0
$$
such that
$$
(X,B),D_{\mathfrak R}(X,B,A)
$$
is a stable minimal model, and so that this association is consistent
in families.

More precisely, let
$$
\mathfrak F\subseteq
\mathfrak F_{\rm slc}(d,\Phi_c,\Gamma,\sigma)
$$
be a subfunctor and fix target data
$$
\Xi'=(d,\Phi_{c'},\Gamma',\sigma'),
$$
where
$$
c'\in\Q_{>0},\quad c/c'\in\Z_{\ge 0},\quad
\Gamma'\subset\Q_{>0} \ \mbox{is finite},\quad \sigma'\in\Q[t].
$$
Consider the corresponding functor of stable minimal models
$$
\mathfrak S_{\Xi'}
:=
\mathfrak S_{\mathrm{slc}}(d,\Phi_{c'},\Gamma',\sigma').
$$

A \emph{functorial divisor rule} $\mathfrak R$ on $\mathfrak F$, with
target data $\Xi'$, assigns to every family
$$
(X,B),A\to S
$$
in $\mathfrak F(S)$ an effective relative divisor
$$
D_{\mathfrak R}(X/S,B,A)=c'N_{\mathfrak R}\geq0
$$
on $X$, such that:
\begin{enumerate}
\item $N_{\mathfrak R}$ is a relative Mumford divisor and
$$
(X,B),D_{\mathfrak R}(X/S,B,A)\to S
$$
belongs to $\mathfrak S_{\Xi'}(S)$;
\item every isomorphism of families of polarised minimal models
carries the assigned divisor to the assigned divisor;
\item for every morphism of base schemes $T\to S$,
$$
D_{\mathfrak R}(X_T/T,B_T,A_T)
=
D_{\mathfrak R}(X/S,B,A)_T,
$$
where the right hand side is divisorial pullback.
\end{enumerate}
The target data $\Xi'$ is fixed for the rule $\mathfrak R$ independent
of the individual family. This data is not unique but in practice one
can take a ``minimal'' one. When there is no danger of confusion we
will sometimes abbreviate $D_{\mathfrak R}(X,B,A)$ to
$D_{\mathfrak R}$ to simplify the exposition.

Thus a rule retains the pair $(X,B)$ and replaces the polarisation
class $A$ by an effective divisor $D_{\mathfrak R}$. The first condition
incorporates all the requirements needed for the resulting object to
be a family of stable minimal models.

\begin{prop}
\label{prop-rule-natural-transformation}
A functorial divisor rule $\mathfrak R$ induces a natural transformation
$$
\mathfrak R:\mathfrak F\longrightarrow\mathfrak S_{\Xi'},
\qquad
[(X,B),A\to S]
\longmapsto
[(X,B),D_{\mathfrak R}\to S].
$$
It also induces compatible functors
$$
\mathfrak R^{\mathrm{gpd}}_S:
\mathfrak F^{\mathrm{gpd}}(S)
\longrightarrow
\mathfrak S_{\Xi'}^{\mathrm{gpd}}(S).
$$
Sheafification also gives a natural transformation
$$
\mathfrak R^{\rm et}:\mathfrak F^{\rm et}
\longrightarrow\mathfrak S_{\Xi'}^{\rm et}.
$$
\end{prop}

\begin{proof}
Compatibility with isomorphisms makes the assignment well defined on
isomorphism classes, and compatibility with base change gives
naturality. The last assertion follows by functoriality of
sheafification.
\end{proof}

\begin{lem}[Divisor rules for \'etale polarisation classes]
\label{lem-rule-etale-polarisation}
Let $\mathfrak R$ be a functorial divisor rule on $\mathfrak F$ with
target data $\Xi'$. Suppose that $(X,B)\to S$ is a projective locally
stable family equipped with an \'etale polarisation class $A$ whose
representatives define objects of $\mathfrak F$ on an \'etale covering
of $S$. Then the local assigned divisors descend uniquely to an
effective relative divisor
$$
D_{\mathfrak R}(X/S,B,A)
$$
on $X$, giving a family in $\mathfrak S_{\Xi'}(S)$. This construction
is compatible with base change and with isomorphisms of such families.
\end{lem}

\begin{proof}
Choose an \'etale covering $\{S_i\to S\}$ and representatives
$A_i$ defining objects of $\mathfrak F(S_i)$.
On overlaps, the relative classes agree after a further
\'etale covering. Functoriality therefore identifies their
assigned divisors after this covering, and hence on the
overlaps themselves. Writing the local assigned divisors
as $D_i=c'N_i$, the ideal sheaves of the effective relative
Mumford divisors $N_i$ descend by faithfully flat descent;
see \cite[Tag 023T]{Stacks}. This gives an effective relative
Mumford divisor $N$ on $X$. Put $D=c'N$.

Every geometric fibre $(X_{\bar s},B_{\bar s}),D_{\bar s}$
is a stable minimal model with data $\Xi'$.
By \cite[Lemma 10.2]{Birkar-Moduli}, there exist a rational
number $a>0$ and an integer $r>0$, depending only on
$\Xi'$, such that $ra\in\N$ and
$$
(X_{\bar s},B_{\bar s}+aD_{\bar s})
$$
is slc, while
$$
r(K_{X_{\bar s}}+B_{\bar s}+aD_{\bar s})
$$
is Cartier for every geometric point $\bar s\to S$.

Since the local assigned divisors define stable minimal
model families, $D$ is locally $\Q$-Cartier.
Thus $K_{X/S}+B+aD$ is locally $\Q$-Cartier, hence 
$(X,B+aD)\to S$ is locally stable, locally over $S$.  
Applying \cite[4.34 and 5.29]{Kollar-Moduli},
as in \cite[Section 10.7, Step 1]{Birkar-Moduli},
we deduce that
$$
r(K_{X/S}+B+aD)
$$
is Cartier on $X$. Here the cited results are applied
locally on Noetherian affine opens of the $S_i$,
and Cartierness descends \'etale locally.

By our convention in \ref{subsec-families-polarised-pairs}, there is an integer
$n>0$ such that $n(K_{X/S}+B)$ is Cartier on $X$.
Taking the difference, we obtain that
$$
nraD
$$
is Cartier. Hence $D$ is globally $\Q$-Cartier,
and so is
$$
K_{X/S}+B+tD
$$
for every rational $t$.

Moreover, $(X_{\bar s},B_{\bar s}+tD_{\bar s})$
is slc for every rational $0\le t\le a$.
Therefore $(X,B+tD)\to S$ is locally stable for all such $t$.

The remaining conditions defining a family in
$\mathfrak S_{\Xi'}(S)$ follow from the geometric
fibres and the descended relative Mumford divisor.
Uniqueness of descent gives compatibility with
base change and isomorphisms.
\end{proof}

The following lemma shows that in applications the base change
condition in the definition of a functorial divisor rule can be
checked fibrewise.

\begin{lem}
\label{lem-mumford-divisors-fibrewise}
Let $(X,B)\to S$ be a projective locally stable family over a base
scheme $S$, and let $D_1,D_2$ be effective relative Mumford divisors
on $X$. If
$$
(D_1)_{\bar s}=(D_2)_{\bar s}
$$
for every geometric point $\bar s\to S$, then $D_1=D_2$.
\end{lem}

\begin{proof}
The assertion is local on $S$. After replacing $S$ by an open subset,
we may choose an embedding
$$
X\hookrightarrow\PP^n_S.
$$
A relative Mumford divisor is generically flat over $S$ by
Definitions 4.24 and 4.68 of \cite{Kollar-Moduli}. Since the degrees of relative Mumford divisors are
locally constant and agree on geometric fibres,
we may work locally on $S$ and assume that
$D_1,D_2$ have the same constant degree $r$. Then, by \cite[Theorem 4.76]{Kollar-Moduli}, effective
relative Mumford divisors of degree $r$ on $X/S$ are represented by
an $S$-scheme $\operatorname{MDiv}_r(X/S)$ which is a locally closed subscheme of a projective \(S\)-scheme, hence separated. The divisors
$D_1,D_2$ therefore determine two sections
$$
\tau_1,\tau_2:S\longrightarrow\operatorname{MDiv}_r(X/S).
$$
The set of points on which they agree is a closed subscheme of $S$
by the separatedness of $\operatorname{MDiv}_r(X/S)$. By assumption
this subset contains the image of every geometric point of $S$.
Since $S$ is reduced, this closed subscheme is $S$, hence
$\tau_1=\tau_2$ and therefore $D_1=D_2$.
\end{proof}

\subsection{Numerical data}
\label{subsec-rule-numerical-data}

The target numerical data
$$
\Xi'=(d,\Phi_{c'},\Gamma',\sigma'),
$$
can often be calculated directly from the source data
$$
\Xi=(d,\Phi_c,\Gamma,\sigma).
$$

\begin{prop}
\label{prop-rule-numerical-data}
Suppose that a functorial divisor rule $\mathfrak R$ satisfies
$$
D_{\mathfrak R}(X,B,A)
\equiv
aA+b(K_X+B)
$$
on every geometric object, for fixed
$$
a\in\Q_{>0},\qquad b\in\Q
$$
depending only on $\mathfrak R$.
Then for $0<t\ll1$ we have
$$
\sigma_{\mathfrak R}(t)
:=
(K_X+B+tD_{\mathfrak R})^d
=
(1+bt)^d
\sigma\left(\frac{at}{1+bt}\right).
$$
Moreover, if $F$ is a general fibre of dimension $r$ of the contraction
$f:X\to Z$ defined by $K_X+B$, then
$$
\vol(D_{\mathfrak R}|_F)=a^r\vol(A|_F).
$$
Hence the target fibre volumes belong to
$$
\Gamma_{\mathfrak R}
:=
\{a^rv\mid v\in\Gamma,\ 0\leq r\leq d\}.
$$
\end{prop}

\begin{proof}
Since $(K_X+B)|_F\equiv0$,
$$
D_{\mathfrak R}|_F\equiv aA|_F,
$$
which gives the fibre-volume formula. Moreover,
$$
K_X+B+tD_{\mathfrak R}
\equiv
(1+bt)\left(K_X+B+\frac{at}{1+bt}A\right),
$$
giving the formula for $\sigma_{\mathfrak R}$.
\end{proof}

The numerical relation in Proposition~\ref{prop-rule-numerical-data}
is not part of the definition of a rule; it is only a convenient way
to determine its target data, especially $\Gamma',\sigma'$. Moreover,
$c'$ is usually immediately determined by the definition of
$\mathfrak R$. Thus a unique ``minimal'' choice of $\Xi'$ is often
determined by the rule.

\subsection{Moduli morphisms, Torelli problems, and reconstructibility}
\label{subsec-reconstructible-rules}

One of the main applications of a functorial divisor rule on a functor
$\mathfrak F$ is that, whenever $\mathfrak F$ has a coarse moduli space,
it induces a natural morphism from this space to the target moduli
space of stable minimal models. This provides an important tool for
studying the geometry of the moduli space of $\mathfrak F$, and leads
naturally to Torelli-type questions concerning how much of the original
polarised object is determined by its associated stable minimal model.

\begin{prop}
\label{prop-rule-moduli-morphism}
Suppose that
$\mathfrak F\subseteq\mathfrak F_{\rm slc}(d,\Phi_c,\Gamma,\sigma)$
and $\mathfrak S_{\Xi'}$ have coarse moduli spaces $M_{\mathfrak F}$
and $M_{\Xi'}$, respectively. Then a functorial divisor rule
$\mathfrak R$ on $\mathfrak F$ with target data $\Xi'$ induces a
natural morphism
$$
\rho_{\mathfrak R}:M_{\mathfrak F}\longrightarrow M_{\Xi'}.
$$
\end{prop}

\begin{proof}
The rule $\mathfrak R$ induces a natural transformation
$$
\mathfrak R:\mathfrak F\longrightarrow\mathfrak S_{\Xi'}
$$
as in Proposition~\ref{prop-rule-natural-transformation}.
Composing with the classifying transformation of the coarse moduli
space
$$
\mu_{\Xi'}:\mathfrak S_{\Xi'}\longrightarrow\underline{M_{\Xi'}},
\qquad
\underline{M_{\Xi'}}(S)=\Hom(S,M_{\Xi'}),
$$
gives a natural transformation
$$
\mu_{\Xi'}\circ\mathfrak R:
\mathfrak F\longrightarrow\underline{M_{\Xi'}}.
$$
By the universal property of the coarse moduli space $M_{\mathfrak F}$,
this factors uniquely through a morphism
$$
\rho_{\mathfrak R}:M_{\mathfrak F}\longrightarrow M_{\Xi'}.
$$
\end{proof}

\medskip
\noindent\textit{Torelli-type questions.}
A rule replaces a polarisation class by an actual effective divisor.
It is therefore natural to ask how much of the original polarised
object the effective divisor determines.

We say that the rule $\mathfrak R$ satisfies \emph{global Torelli}
if two geometric source objects with isomorphic associated stable
minimal models are isomorphic. Equivalently, when coarse spaces exist,
$\rho_{\mathfrak R}$ is injective on geometric points. This is weaker
than reconstructibility defined below: it does not require every
target isomorphism to preserve the polarisation, nor does it assert
reconstruction in families.

One can similarly ask for \emph{generic Torelli}, meaning injectivity
on geometric points after restriction to a dense open subspace of the
source, when the source coarse moduli space exists, or for \emph{finite Torelli}, meaning that every geometric
target object has only finitely many source isomorphism classes above
it. On finite-type coarse spaces the latter is equivalent to
quasi-finiteness of
$\rho_{\mathfrak R}:M_{\mathfrak F}\longrightarrow M_{\Xi'}$.
For an integral finite-type source, generic Torelli gives birationality
onto the reduced closure of the image, but does
not exclude exceptional positive-dimensional fibres away from that
open subset.

Linear-equivalence formulae often provide a first reconstruction test.
For example, suppose that $A$ is Cartier and the stable minimal model
object determines a class $C$ with
$$
q[A]=C,\qquad q\in\N.
$$
For a fixed underlying variety, any two solutions differ by an element
of $\Pic(X)[q]$. Thus vanishing of this torsion gives uniqueness of
the geometric polarisation, while finite torsion bounds the possible
choices. The actual divisor can contain more information than its
class and may distinguish different roots. Reconstruction in families
is a separate assertion.

There is also an \emph{infinitesimal Torelli} question, concerning
injectivity on first-order deformations. At the coarse-space level
this asks whether
$$
d\rho_{\mathfrak R}:
T_xM_{\mathfrak F}
\longrightarrow
T_{\rho_{\mathfrak R}(x)}M_{\Xi'}
$$
is injective; a family-theoretic formulation requires extending the
relevant functors to nonreduced bases.

\medskip
\noindent\textit{Reconstructibility.}
A functorial divisor rule $\mathfrak R$ on $\mathfrak F$ is
\emph{reconstructible} if
$$
\mathfrak R^{\mathrm{gpd}}_S:
\mathfrak F^{\mathrm{gpd}}(S)
\longrightarrow
\mathfrak S_{\Xi'}^{\mathrm{gpd}}(S)
$$
is fully faithful for every base $S$. Equivalently, every isomorphism
between the associated stable minimal models preserves the original
relative polarisation classes.

\begin{prop}
\label{prop-reconstruction-criterion}
A functorial divisor rule $\mathfrak R$ is reconstructible if and only
if, for every fixed family $(X,B)\to S$ and every two relative
polarisation classes $A,A'$ defining objects of $\mathfrak F(S)$,
$$
D_{\mathfrak R}(X/S,B,A)
=
D_{\mathfrak R}(X/S,B,A')
\quad\Longrightarrow\quad
A=A'\in\operatorname{MCl}(X/S).
$$
\end{prop}

\begin{proof}
If $\mathfrak R$ is reconstructible and
$$
D_{\mathfrak R}(X/S,B,A)
=
D_{\mathfrak R}(X/S,B,A'),
$$
then the identity of the associated stable minimal model family lifts
uniquely to an isomorphism between $(X,B),A$ and $(X,B),A'$
inducing the identity on $(X,B)$ and preserving the polarisation. Hence $A=A'$.

Conversely, let
$$
\alpha:(X',B'),D_{\mathfrak R}(X'/S,B',A')
\longrightarrow
(X,B),D_{\mathfrak R}(X/S,B,A)
$$
be an isomorphism of families of stable minimal models over $S$. Since $(X',B'),\alpha^*A$ is isomorphic to $(X,B),A$, it defines an object of $\mathfrak F(S)$.
Functoriality gives
$$
D_{\mathfrak R}(X'/S,B',\alpha^*A)
=
\alpha^*D_{\mathfrak R}(X/S,B,A)
=
D_{\mathfrak R}(X'/S,B',A'),
$$
hence $\alpha^*A=A'$. Thus $\alpha$ is an isomorphism of the original
families of polarised minimal models. 
\end{proof}

Reconstructibility concerns the actual relative polarisation class,
not merely its numerical class or a fixed multiple. In particular,
it identifies the automorphisms of a source family with those of its
associated stable minimal model family.

If $\mathfrak R$ is reconstructible, the same uniqueness holds for the
\'etale polarisation classes in
Lemma~\ref{lem-rule-etale-polarisation}. Indeed, equality of the
assigned divisors implies equality of the local source classes, and
these equalities give equality of the \'etale classes. Applying this
after transporting a class along a target isomorphism gives the
corresponding reconstruction of isomorphisms. 

\begin{prop}
\label{prop-rule-moduli-morphism-reconstructible}
Suppose that
\begin{itemize}
\item
$
\mathfrak F\subseteq
\mathfrak F_{\rm slc}(d,\Phi_c,\Gamma,\sigma)
$
and $\mathfrak S_{\Xi'}$ have coarse moduli spaces
$M_{\mathfrak F}$ and $M_{\Xi'}$, respectively;
\item $\mathfrak R$ is a reconstructible functorial divisor rule on
$\mathfrak F$ with target data $\Xi'$.
\end{itemize}
Then the induced morphism
$$
\rho_{\mathfrak R}:M_{\mathfrak F}\longrightarrow M_{\Xi'}
$$
is injective on geometric points. If, in addition, the coarse spaces
are of finite type over $k$, then $\rho_{\mathfrak R}$ is quasi-finite.
\end{prop}

\begin{proof}
The morphism $\rho_{\mathfrak R}$ is provided by
Proposition~\ref{prop-rule-moduli-morphism}. If two geometric source
objects have the same image in $M_{\Xi'}$, their associated stable
minimal models are isomorphic. Reconstructibility therefore implies
that the source objects are isomorphic. Hence $\rho_{\mathfrak R}$
is injective on geometric points.

If, in addition, $M_{\mathfrak F}$ and $M_{\Xi'}$ are of finite type
over $k$, then $\rho_{\mathfrak R}$ is of finite type. Its geometric
fibres contain at most one point, hence it is quasi-finite.
\end{proof}

\subsection{Compactification of moduli spaces}
\label{subsec-rule-compactification}

Fix target data $\Xi'$, and let
$$
M_{\Xi'}
=
M_{\mathrm{slc}}(d,\Phi_{c'},\Gamma',\sigma')
$$
be the projective coarse moduli space for the functor
$\mathfrak S_{\Xi'}$ provided by
\cite[Theorem 1.14]{Birkar-Moduli}.
For a reduced finite-type scheme $Z$ with a morphism
$\gamma:Z\to M_{\Xi'}$, define
$$
\mathfrak S_Z(S)
=
\{(\xi,h)\mid
\xi\in\mathfrak S_{\Xi'}(S),\
h:S\to Z,\
\mu_\xi=\gamma\circ h\}
$$
on our base schemes where $\mu_\xi$ is the moduli map $S\to M_{\Xi'}$ determined by $\xi$. 
The corresponding groupoid has objects $(\xi,h)$ as above, and
morphisms $(\xi,h)\to(\xi',h')$ are isomorphisms
$\xi\to\xi'$ over $S$ with $h=h'$.
If $\gamma$ is an immersion, the lift $h$ is unique, and this is
simply the subfunctor of stable minimal model families whose
classifying morphisms factor through $Z$.

\begin{lem}
\label{lem-smm-coarse-base-change}
The scheme $Z$ is the coarse moduli space of the functor $\mathfrak S_Z$.
\end{lem}
\begin{proof}
For every algebraically closed extension $K/k$, the
geometric-point property of $M_{\Xi'}$ gives a bijection
between $Z(K)$ and the isomorphism classes of pairs
$(\xi,h)$ over $\Spec K$.

We verify the universal property. Let $Y$ be a scheme (or an algebraic
space) and let
$$
\varphi:\mathfrak S_Z\longrightarrow\underline Y
$$
be a natural transformation.

As in \cite[Proposition 9.5 and Section 10.7]{Birkar-Moduli},
write $M_{\Xi'}=\coprod_i M_i$, where $M_i$ is the quotient
of a fine moduli scheme $H_i$ of strongly embedded stable
minimal models by $G_i=\operatorname{PGL}_{n_i+1}$.
Put
$$
Z_i=Z\times_{M_{\Xi'}}M_i,\qquad
H_i'=(H_i\times_{M_i}Z_i)_{\mathrm{red}}.
$$
The universal family on $H_i'$ gives, by applying
$\varphi$, a morphism $H_i'\to Y$.
This morphism is $G_i$-invariant, since changing the
strong embedding does not change the underlying family
or its map to $Z_i$.

The quotient stack $[H_i/G_i]$ is tame Deligne--Mumford.
By \cite[Lemma 2.3.3]{AV-Stable-Maps}, its coarse
moduli space remains $Z_i$ after base change and
reduction. Thus the invariant morphism descends uniquely
to a morphism $Z_i\to Y$.

These morphisms combine to give $Z\to Y$.
Since every stable minimal model family admits strong
embeddings locally on its base, the resulting morphism
induces $\varphi$. Uniqueness follows from the same
quotient property. Hence $Z$ satisfies the universal
property of a coarse moduli space.
\end{proof}

\begin{thm}[Embedded stable minimal model compactification]
\label{thm-compactification-by-divisor-rule}
Suppose that
\begin{itemize}
\item
$
\mathfrak F\subseteq
\mathfrak F_{\rm slc}(d,\Phi_c,\Gamma,\sigma)
$
has a reduced separated coarse moduli space $M_{\mathfrak F}$ of
finite type over $k$;
\item $\mathfrak R$ is a functorial divisor rule on $\mathfrak F$ with
target data $\Xi'$;
\item the induced morphism
$$
\rho_{\mathfrak R}:M_{\mathfrak F}\longrightarrow M_{\Xi'}
$$
is a locally closed immersion.
\end{itemize}
Then
$$
\overline M_{\mathfrak F}^{\,\mathfrak R}
:=
\overline{\rho_{\mathfrak R}(M_{\mathfrak F})}_{\rm red}
\subseteq M_{\Xi'}
$$
is a projective compactification of $M_{\mathfrak F}$ canonically
determined by $\mathfrak R$ and $\Xi'$. It is the coarse moduli space
of the functor
$$
\overline{\mathfrak F}^{\,\mathfrak R}(S)
=
\{\xi\in\mathfrak S_{\Xi'}(S)\mid
\mu_\xi\text{ factors through }
\overline M_{\mathfrak F}^{\,\mathfrak R}\}.
$$
\end{thm}

\begin{proof}
Since $\rho_{\mathfrak R}$ is a locally closed immersion and
$M_{\mathfrak F}$ is reduced, it identifies $M_{\mathfrak F}$ with an
open dense subscheme of $\overline M_{\mathfrak F}^{\,\mathfrak R}$.
The latter is projective, being closed in $M_{\Xi'}$. The assertion
about $\overline{\mathfrak F}^{\,\mathfrak R}$ follows from
Lemma~\ref{lem-smm-coarse-base-change} with
$Z=\overline M_{\mathfrak F}^{\,\mathfrak R}$.
\end{proof}

The theorem compactifies the coarse moduli space $M_{\mathfrak F}$.
The restriction of $\overline{\mathfrak F}^{\,\mathfrak R}$
over $M_{\mathfrak F}$ is the functor
$\mathfrak S_{M_{\mathfrak F}}$ defined using
$\rho_{\mathfrak R}$. The divisor rule induces a natural
transformation
$$
\mathfrak F\longrightarrow\mathfrak S_{M_{\mathfrak F}}
$$
which need not be an isomorphism.
If $\mathfrak{R}$ is reconstructible, then the induced maps $\mathfrak F(S)\to \mathfrak S_{M_{\mathfrak F}}(S)$ are injective, but  need not be surjective: a stable minimal
model family whose classifying morphism factors through
$M_{\mathfrak F}$ need not arise from a globally defined
source polarisation.

This is one reason for considering the \'etale sheafification
$\mathfrak F^{\rm et}$. Suppose that \(\mathfrak R\) is reconstructible and every family in \(\mathfrak S_{M_{\mathfrak F}}\) is étale locally isomorphic to one induced from \(\mathfrak F\). Then the induced natural
transformation
$$
\mathfrak F^{\rm et}
\to 
\mathfrak S_{M_{\mathfrak F}}^{\rm et}
$$
is an isomorphism.
Indeed, reconstructibility gives injectivity, while local
existence gives surjectivity after sheafification.

\medskip
\noindent\textit{Normalised compactifications.}
Let $\gamma:Z\to M_{\Xi'}$ be a quasi-finite morphism from a
separated normal scheme of finite type over $k$, and write
$Z=\coprod_{\alpha\in I}Z_\alpha$ for its connected components.
There are finitely many such components, each integral and normal.
For each $\alpha$, put
$$
\overline Z_\alpha
:=\overline{\gamma(Z_\alpha)}_{\rm red}
\subseteq M_{\Xi'},
$$
and let
$$
\nu_\alpha:\overline Z_\alpha^\nu\to\overline Z_\alpha
$$
be the normalisation in the finite field extension
$k(\overline Z_\alpha)\subseteq k(Z_\alpha)$.

By Zariski's Main Theorem \cite[Tag 02LR]{Stacks},
the natural factorisation
$$
Z_\alpha
\overset{j_\alpha}{\hookrightarrow}
\overline Z_\alpha^\nu
\overset{\nu_\alpha}{\longrightarrow}
\overline Z_\alpha
$$
identifies $Z_\alpha$ with a dense open subscheme of
$\overline Z_\alpha^\nu$. Moreover, $\overline Z_\alpha^\nu$
is normal and projective, since $\overline Z_\alpha$
is projective and $\nu_\alpha$ is finite.

Set
$$
\overline Z^\nu
:=\coprod_{\alpha\in I}\overline Z_\alpha^\nu.
$$
Thus $Z$ is a dense open subscheme of the normal projective
scheme $\overline Z^\nu$, which carries a natural morphism
$\overline\gamma:\overline Z^\nu\to M_{\Xi'}$.

When $Z=M_{\mathfrak F}$ and $\gamma=\rho_{\mathfrak R}$,
we write $M_\alpha$, $\overline M_\alpha^{\,\mathfrak R}$
and $\overline M_\alpha^{\,\mathfrak R,\nu}$ for the
corresponding components, image closures and normalisations,
and put
$$
\overline M_{\mathfrak F}^{\,\mathfrak R,\nu}
:=\overline Z^\nu.
$$

\begin{thm}[Normalised stable minimal model compactification]
\label{thm-normalised-rule-compactification}
Suppose that
\begin{itemize}
\item
$
\mathfrak F\subseteq
\mathfrak F_{\rm slc}(d,\Phi_c,\Gamma,\sigma)
$
has a separated normal coarse moduli space $M_{\mathfrak F}$ of
finite type over $k$;
\item $\mathfrak R$ is a functorial divisor rule on
$\mathfrak F$ with target $\mathfrak S_{\Xi'}$;
\item the induced morphism
$$
\rho_{\mathfrak R}:M_{\mathfrak F}\longrightarrow M_{\Xi'}
$$
is quasi-finite.
\end{itemize}
Then $\overline M_{\mathfrak F}^{\,\mathfrak R,\nu}$ is a normal
projective compactification of $M_{\mathfrak F}$ canonically
determined by $\mathfrak R$ and $\Xi'$.
Moreover, $\overline M_{\mathfrak F}^{\,\mathfrak R,\nu}$ is the
coarse moduli space of the functor
$$
\overline{\mathfrak F}^{\,\mathfrak R,\nu}(S)
=
\left\{
(\xi,h)
\ \middle|\
\begin{array}{l}
\xi\in\mathfrak S_{\Xi'}(S),\\
h:S\to\overline M_{\mathfrak F}^{\,\mathfrak R,\nu},\\
\mu_\xi=\overline\gamma\circ h
\end{array}
\right\},
$$
on our base schemes, where $\mu_\xi:S\to M_{\Xi'}$ is the classifying
morphism of $\xi$.
\end{thm}

\begin{proof}
Applying the preceding construction to
$Z=M_{\mathfrak F}$ and $\gamma=\rho_{\mathfrak R}$
identifies $M_{\mathfrak F}$ with a dense open subscheme
of the normal projective scheme
$\overline M_{\mathfrak F}^{\,\mathfrak R,\nu}$.
Thus the latter is a normal projective compactification
of $M_{\mathfrak F}$, canonically determined by
$\mathfrak R$ and $\Xi'$.

The coarse moduli assertion follows from
Lemma~\ref{lem-smm-coarse-base-change}, applied to
$\overline\gamma:
\overline M_{\mathfrak F}^{\,\mathfrak R,\nu}
\to M_{\Xi'}$.
\end{proof}

The theorem also holds when $M_{\mathfrak F}$ is an
algebraic space. Indeed, since $\rho_{\mathfrak R}$ is
separated and quasi-finite and $M_{\Xi'}$ is a scheme,
$M_{\mathfrak F}$ is itself a scheme by
\cite[Proposition 67.50.2, Tag 03XX]{Stacks}.

\begin{cor}[Normalisation of the image closure]
\label{cor-normalised-rule-injective}
In the setting of Theorem~\ref{thm-normalised-rule-compactification},
suppose in addition that $\rho_{\mathfrak R}$ is generically injective
on each connected component of $M_{\mathfrak F}$. Then
$$
\overline M_{\mathfrak F}^{\,\mathfrak R,\nu}
=
\coprod_{\alpha\in I}
\left(\overline M_\alpha^{\,\mathfrak R}\right)^\nu,
$$
where the right-hand side denotes the ordinary normalisation of each
image closure. In particular, the natural morphism
$$
\overline M_{\mathfrak F}^{\,\mathfrak R,\nu}
\longrightarrow M_{\Xi'}
$$
is finite and birational onto its image on each component.

This applies, in particular, if $\mathfrak R$ satisfies global Torelli,
and hence if $\mathfrak R$ is reconstructible.
\end{cor}

\begin{proof}
Since $\rho_{\mathfrak R}$ is generically injective on each component
and we work in characteristic zero, the finite field extensions
$$
k(\overline M_\alpha^{\,\mathfrak R})
\subseteq k(M_\alpha)
$$
have degree one. Thus
$$
k(\overline M_\alpha^{\,\mathfrak R})=k(M_\alpha),
$$
so the normalisation of $\overline M_\alpha^{\,\mathfrak R}$ in
$k(M_\alpha)$ is its ordinary normalisation. The remaining assertions
follow from the definitions and
Proposition~\ref{prop-rule-moduli-morphism-reconstructible}.
\end{proof}

\medskip
\noindent\textit{Stable limits.}
In either compactification construction the underlying limiting
geometric objects are stable minimal models. A source family over a
punctured smooth curve gives a stable minimal model family, which
extends after finite base change by
\cite[Lemma 10.6]{Birkar-Moduli}. In the normalised construction,
the classifying map to
$\overline M_{\mathfrak F}^{\,\mathfrak R,\nu}$ extends uniquely,
since this space is projective. 
The limiting stable minimal model need not determine
the limiting point of the normalised compactification,
since the morphism
$\overline M_{\mathfrak F}^{\,\mathfrak R,\nu}
\to M_{\Xi'}$ need not be injective.
Neither the original polarisation $A$ nor the divisor rule
$\mathfrak R$ is required to extend to the special fibre.

%%%%%%%%%%%%%%%%%%%%
\section{\bf Sheaf cokernel rules}
\label{sec-canonically-determined-divisors}

In this section we investigate divisors associated to cokernels
of certain morphisms of sheaves. This machinery applies to
various natural morphisms of sheaves and, when compatible with
families and satisfying the conditions of Section~3, produces
functorial divisor rules leading to potentially different moduli
morphisms and compactifications.

\subsection{Morphisms of reflexive sheaves and cokernel divisors}

For a coherent reflexive sheaf $E$ of rank $r$ on a normal variety, write
$$
\det E:=\left(\bigwedge^rE\right)^{**}
$$
where the double star denotes double dual.
For a rank-one reflexive sheaf $M$ and an integer $m>0$, write
$$
M^{[m]}:=(M^{\otimes m})^{**}.
$$

\begin{prop}[Cokernel divisor]
\label{prop-determinantal-divisor}
Assume that 
\begin{itemize}
\item $X$ is a normal variety and 
$$
\Phi:E\to F
$$
is a morphism of coherent reflexive sheaves of the same positive rank $r$;
\item $\Phi$ is an isomorphism at the generic point of $X$;
\item and 
$$
M_\Phi
:=
\left(\det F\otimes(\det E)^\vee\right)^{**}.
$$
\end{itemize}
Then the following hold:
\begin{enumerate}
\item
 $\Phi$ determines a nonzero section
$$
s_\Phi\in H^0(X,M_\Phi)
$$
and an effective Weil divisor $D_\Phi$ with an isomorphism
$$
\mathcal O_X(D_\Phi)\simeq M_\Phi
$$
taking the distinguished section of $\mathcal O_X(D_\Phi)$ to $s_\Phi$.
More precisely, if $U\subset X$ is an open subset whose complement has codimension at least two and on which $E$ and $F$ are locally free, then
$$
D_\Phi|_U=\operatorname{div}(\det(\Phi|_U)).
$$

\item
For every prime divisor $P\subset X$,
\begin{equation}\label{eq-determinantal-multiplicity}
\operatorname{mult}_P D_\Phi
=
\operatorname{length}_{\mathcal O_{X,\eta_P}}
\left(\operatorname{coker}\Phi_{\eta_P}\right).
\end{equation}

\item
We have 
$$
D_\Phi=0
\quad\Longleftrightarrow\quad
\Phi\text{ is an isomorphism}.
$$

\item
If $E$ and $F$ are locally free, then the ideal sheaf
$$
\mathcal I_{D_\Phi}
=
\operatorname{Fitt}_0(\operatorname{coker}\Phi).
$$
\end{enumerate}
\end{prop}

\begin{proof}
Choose $U\subset X$ as in (1). Taking exterior powers gives
$$
\bigwedge^r(\Phi|_U):\bigwedge^r(E|_U)\longrightarrow\bigwedge^r(F|_U),
$$
which in turn gives a nonzero section, which we denote by
$$
\det(\Phi|_U):\mathcal O_U\longrightarrow \bigwedge^r(F|_U)\otimes\left(\bigwedge^r(E|_U)\right)^\vee=M_\Phi|_U
$$
and it is $s_\Phi|_U$ in the statement.
This defines an effective Cartier divisor $D_U$. Let $D_\Phi$ be its closure in $X$, retaining multiplicities. By reflexivity, the section and the isomorphism
$$
\mathcal O_U(D_U)\simeq M_\Phi|_U
$$
extend uniquely over $X$, giving (1). These constructions are independent of $U$, since they agree on a common open subset whose complement has codimension at least two.

For a prime divisor $P$, the ring $R:=\mathcal O_{X,\eta_P}$ is a discrete valuation ring, and $E_{\eta_P},F_{\eta_P}$ are free of rank $r$. After choosing bases, the induced morphism
$$
\Phi_{\eta_P}:E_{\eta_P}\to F_{\eta_P}
$$
is given by an $r\times r$ matrix over $R$. The induced morphism on top exterior powers is multiplication by its determinant, so
$$
D_\Phi|_{\Spec R}=\operatorname{div}(\det(\Phi_{\eta_P})).
$$
Changing the bases only multiplies the determinant by a unit. Smith normal form gives bases in which the matrix is of the form
$$
\operatorname{diag}(t^{a_1},\ldots,t^{a_r}),\qquad a_i\geq 0,
$$
where $t$ is a local parameter.
Hence
$$
\operatorname{mult}_P D_\Phi
=\sum_i a_i
=\operatorname{length}_R(\operatorname{coker}\Phi_{\eta_P}),
$$
proving (2).

If $D_\Phi=0$, then (2) shows that $\Phi$ is an isomorphism in codimension one. Thus $\Phi^{-1}$ is defined on an open subset whose complement has codimension at least two, and extends uniquely over $X$ by reflexivity. The compositions $\Phi\circ\Phi^{-1}$ and $\Phi^{-1}\circ\Phi$ are identities since they are identities on this open subset. The converse is immediate, proving (3).

Finally, suppose that $E$ and $F$ are locally free. After choosing local bases, $\Phi$ is represented by a square matrix $A$. Then
$$
\operatorname{Fitt}_0(\operatorname{coker}\Phi)=(\det A),
$$
while $\det A$ is also a local equation for $D_\Phi$. Hence
$$
\mathcal I_{D_\Phi}=\operatorname{Fitt}_0(\operatorname{coker}\Phi),
$$
proving (4).
\end{proof}

We call $D_\Phi$ the \emph{cokernel divisor} of $\Phi$.
The divisor $D_\Phi$ is Cartier if and only if $M_\Phi$ is invertible.
It is $\Q$-Cartier if and only if $M_\Phi^{[m]}$ is invertible for some $m>0$.
In particular, if $X$ is smooth, then $D_\Phi$ is an effective Cartier divisor and
$$
\mathcal O_X(D_\Phi)
\simeq
\det F\otimes(\det E)^{-1}.
$$

It is worth mentioning that generically isomorphic morphisms
$\mathcal O_X^r\to F$ and their cokernel divisors are studied systematically in
\cite{BJS,BJSW}, where they are used to relate moduli of sheaves and Quot schemes
to birational geometry and stable minimal models.

\subsection{A general construction}

We now apply Proposition~\ref{prop-determinantal-divisor} to produce divisors from additional geometric data.
For the applications in this paper, this data will usually be a Weil divisor class.

Let $\mathcal C$ be a class of objects $X,A$, where $X$ is a normal variety and $A$ is a Weil divisor class on $X$. By an isomorphism
$$
f:X',A'\to X,A
$$
we mean an isomorphism $f:X'\to X$ such that
$$
A'=f^*A
$$
as Weil divisor classes.

\begin{constr}[Canonically determined cokernel divisors]
\label{constr-canonically-determined-divisors}
Suppose that a fixed process $\Phi$ assigns to every $X,A\in\mathcal C$ a morphism
$$
\Phi_{X,A}:E_{X,A}\to F_{X,A}
$$
of non-zero coherent reflexive sheaves on $X$, subject to the following conditions:

\begin{itemize}
\item
$\Phi_{X,A}$ is generically an isomorphism.

\item
The process is invariant under isomorphisms in the sense that for every isomorphism
$$
f:X',A'\to X,A,
$$
there exist isomorphisms
$$
\alpha_f:E_{X',A'}\simeq f^*E_{X,A},
\qquad
\beta_f:F_{X',A'}\simeq f^*F_{X,A},
$$
such that
$$
\beta_f\circ\Phi_{X',A'}
=
c_f\,f^*\Phi_{X,A}\circ\alpha_f
$$
for some $c_f\in k^*$.
\end{itemize}

Then Proposition~\ref{prop-determinantal-divisor} assigns to every $X,A\in\mathcal C$ an effective Weil divisor
$$
D_{X,A}:=D_{\Phi_{X,A}}
$$
such that
\begin{equation}\label{eq-invariant-divisor}
D_{X',A'}=f^*D_{X,A}
\end{equation}
for every isomorphism
$$
f:X',A'\to X,A.
$$
\end{constr}

\begin{proof}
Apply Proposition~\ref{prop-determinantal-divisor} to each $\Phi_{X,A}$ to get $D_{X,A}:=D_{\Phi_{X,A}}$.
Let
$$
f:X',A'\to X,A
$$
be an isomorphism.
The isomorphisms $\alpha_f$ and $\beta_f$ induce an isomorphism
$$
M_{\Phi_{X',A'}}
\simeq
f^*M_{\Phi_{X,A}}.
$$
Under this isomorphism, the determinant section $s_{\Phi_{X',A'}}$ corresponds to
$$
c_f^r f^*s_{\Phi_{X,A}},
$$
where $r$ is the common rank.
Multiplication by a nonzero scalar does not change the associated divisor.
Hence
$$
D_{X',A'}=f^*D_{X,A},
$$
proving \eqref{eq-invariant-divisor}.
\end{proof}

We call $D_{X,A}$ the \emph{canonically determined divisor associated to the process $\Phi$}.
In particular, every automorphism of $X,A$ preserves $D_{X,A}$.
If $X$ is smooth, then $D_{X,A}$ is an effective Cartier divisor.

The divisor $D_{X,A}$ is determined relative to the fixed process $\Phi$.
Different processes may assign different divisors to the same object $X,A$.

\subsection{Cokernel divisors in families}

We look at the family version starting with the locally free case.

\begin{prop}[Cokernel divisors in families]
\label{prop-determinantal-divisors-families}
Assume that
\begin{itemize}
\item $p:X\to S$ is a flat morphism of schemes, locally
of finite presentation, with geometrically integral fibres;
\item
$
\Phi:\mathcal E\to\mathcal F
$
is a morphism of locally free sheaves of the same positive
rank on $X$;
\item for every geometric point $\bar s\to S$, the induced
morphism
$$
\Phi_{\bar s}:
\mathcal E_{\bar s}\to\mathcal F_{\bar s}
$$
is generically an isomorphism
\item we let 
$$
\mathcal M_\Phi
:=
\det\mathcal F\otimes(\det\mathcal E)^{-1},
\qquad
s_\Phi:=\det\Phi\in H^0(X,\mathcal M_\Phi),
$$
and 
$$
D_\Phi:=Z(s_\Phi)
$$
is the zero divisor of $s_\Phi$.
\end{itemize}
Then the following hold:
\begin{enumerate}
\item $D_\Phi$ is a relative effective Cartier divisor on
$X/S$; in particular, it is flat over $S$.

\item For every base change $g:T\to S$, with induced morphism
$$
g_X:X_T\to X,
$$
we have
$$
D_{g_X^*\Phi}=g_X^*D_\Phi.
$$

\item For every geometric point $\bar s\to S$,
$$
D_\Phi|_{X_{\bar s}}=D_{\Phi_{\bar s}}.
$$
\end{enumerate}
\end{prop}

\begin{proof}
We first work in a more general setting. Let $\mathcal M$
be an invertible sheaf on $X$ and let
$$
s\in H^0(X,\mathcal M)
$$
be a section whose restriction to every geometric fibre
is nonzero.
Then its restriction to every fibre $X_s$ is nonzero.
Since the fibres are integral, the restriction of $s$
defines an effective Cartier divisor on each fibre.
As $p$ is flat and locally of finite presentation,
the fibrewise Cartier criterion
\cite[Tag 062Y]{Stacks}
shows that
$$
Z(s)\subseteq X
$$
is a relative effective Cartier divisor.
In particular, it is flat over $S$, and its formation
commutes with arbitrary base change.

Now apply this to
$$
\mathcal M=\mathcal M_\Phi
=
\det\mathcal F\otimes(\det\mathcal E)^{-1},
\qquad
s=s_\Phi=\det\Phi.
$$
For every geometric point $\bar s\to S$, the restriction
of $s_\Phi$ is $\det\Phi_{\bar s}$, which is nonzero since
$\Phi_{\bar s}$ is generically an isomorphism.
Thus (1) follows.

Formation of the determinant line bundle and determinant
section commutes with arbitrary base change for locally
free sheaves. This gives (2), and (3) is a special case
of (2).
\end{proof}

\begin{thm}[Relative cokernel divisors with boundary correction]\label{thm-relative-cokernel-div-with-boundary}
Let
$$
p:(X,B)\to S
$$
be a separated locally stable family with geometrically integral
normal fibres of dimension $d\geq 1$. Assume that
\begin{itemize}
\item $B=cN$ for some $c\in \Q_{\ge 0}$ and relative Mumford divisor $N$;
\item $A$ is a $\Q$-Cartier integral relative Mumford divisor class.
\end{itemize}
Let $j:U\hookrightarrow X$ be an open immersion such that
\begin{itemize}
\item $p_U:=p|_U:U\to S$ is smooth;
\item $X\setminus U$ has codimension at least two in every
  geometric fibre;
\item $A|_U$ is a relative Cartier class and $N|_U$ is a
  relative effective Cartier divisor.
\end{itemize}
Suppose that:
\begin{itemize}
\item $
\Phi_U:\mathcal E_U\to\mathcal F_U
$
is a morphism of locally free sheaves of the same positive
rank on $U$;
\item for every geometric point $\bar s\to S$, the morphism
$$
(\Phi_U)_{\bar s}:
(\mathcal E_U)_{\bar s}\to(\mathcal F_U)_{\bar s}
$$
is generically an isomorphism;

\item there are fixed integers $a>0$ and $b\geq 0$ such that
$$
[\det\mathcal F_U]-[\det\mathcal E_U]
=
aA|_U+bK_{U/S}
\quad\text{in }\Pic(U/S)
$$
where $[]$ denotes the corresponding divisor class;
\item $D_{\Phi_U}$ is the zero divisor of $\det\Phi_U$, and 
$$
D_\Phi:=\overline{D_{\Phi_U}}
$$
is its schematic closure in $X$, and 
$$
D_{\Phi,B}:=D_\Phi+bB.
$$
\end{itemize}
Then the following hold:
\begin{enumerate}
\item $D_\Phi$ is an effective relative Mumford divisor, and 
\[
(D_\Phi)_{\bar s}
=
D_{(j_{\bar s})_*((\Phi_U)_{\bar s})},
\qquad j_{\bar s}\colon U_{\bar s}\hookrightarrow X_{\bar s},
\]
where the left side denotes divisorial restriction. 

\item We have 
$$
D_\Phi=aA+bK_{X/S}
\quad\text{in }\operatorname{MCl}(X/S)
$$
and 
$$
D_{\Phi,B}\sim_{\Q,p}aA+b(K_{X/S}+B).
$$

\item The construction is independent of replacing $U$ by
  a smaller open subset whose complement has codimension
  at least two in every geometric fibre.

\item  For every base change $g:T\to S$, applying the
  construction on $U_T:=U\times_S T$ to the pullback of
  $\Phi_U$ gives
$$
D_{\Phi_T}=(D_\Phi)_T,
\qquad
D_{\Phi_T,B_T}=(D_{\Phi,B})_T,
$$
  where the right-hand sides are divisorial pullbacks.

\item  $qD_{\Phi,B}$ is a relative effective Cartier divisor for some positive integer $q>0$; for any such $q$,
$$
qD_{\Phi_T,B_T}=g_X^*(qD_{\Phi,B})
$$
  as relative effective Cartier divisors, where
  $g_X:X_T\to X$ is the induced morphism.
\end{enumerate}
\end{thm}

\begin{proof}
Put
$$
\mathcal M_U
:=
\det\mathcal F_U\otimes(\det\mathcal E_U)^{-1},
\qquad
s_U:=\det\Phi_U\in H^0(U,\mathcal M_U).
$$
By assumption, $s_U$ is nonzero on every geometric fibre
of $p_U$. Since $p_U$ is smooth with geometrically integral
fibres, Proposition~\ref{prop-determinantal-divisors-families} shows that
$$
D_{\Phi_U}=Z(s_U)
$$
is a relative effective Cartier divisor on $U/S$.

Since $X\setminus U$ has codimension at least two in every
geometric fibre, its schematic closure $D_\Phi$ is a
relative, generically Cartier effective divisor in the
sense of \cite[Definition 4.24]{Kollar-Moduli}.
Moreover, the generic points of its divisorial restrictions
to the geometric fibres lie in $U$, where $p$ is smooth. Thus $D_\Phi$ is a
relative Mumford divisor by
\cite[Definition 4.68]{Kollar-Moduli}.

Let $\bar s\to S$ be a geometric point. By the definition
of divisorial restriction, $(D_\Phi)_{\bar s}$ is the
schematic closure in $X_{\bar s}$ of
$$
Z\bigl(\det(\Phi_U)_{\bar s}\bigr).
$$
Since $X_{\bar s}$ is normal and
$X_{\bar s}\setminus U_{\bar s}$ has codimension at least
two, the sheaves
$$
(j_{\bar s})_*(\mathcal E_U)_{\bar s},
\qquad
(j_{\bar s})_*(\mathcal F_U)_{\bar s}
$$
are coherent and reflexive.
Proposition~\ref{prop-determinantal-divisor} therefore
identifies $(D_\Phi)_{\bar s}$ with the cokernel divisor
of the morphism obtained by pushing forward
$(\Phi_U)_{\bar s}$. This proves (1).

We prove (2). Since $D_{\Phi_U}$ is the zero divisor
of $s_U$, we have
$$
\mathcal O_U(D_{\Phi_U})\simeq\mathcal M_U.
$$
From 
$$
[\det\mathcal F_U]-[\det\mathcal E_U]
=
aA|_U+bK_{U/S}
\quad\text{in }\Pic(U/S)
$$
we get
$$
D_{\Phi_U}=aA|_U+bK_{U/S}
\quad\text{in }\Pic(U/S).
$$
Since $\Pic(U/S)$ maps to $\operatorname{MCl}(X/S)$, we obtain
$$
D_\Phi=aA+bK_{X/S}
\quad\text{in }\operatorname{MCl}(X/S).
$$

Recall that $B=cN$ and $D_{\Phi,B}=D_\Phi+bB$.
Choose a positive integer $m$ such that $mc$ is an
integer. Then
$$
\begin{aligned}
mD_{\Phi,B}
&=mD_\Phi+mbB\\
&=maA+mbK_{X/S}+mbB\\
&=maA+mb(K_{X/S}+B)
\end{aligned}
$$
in $\operatorname{MCl}(X/S)$.
Consequently,
$$
D_{\Phi,B}\sim_{\Q,p}aA+b(K_{X/S}+B).
$$
This proves (2).

We prove (3). Let $V\subseteq U$ be an open subset whose
complement has codimension at least two in every geometric
fibre, and let $i:V\hookrightarrow U$ be the inclusion.
Since $p_U:U\to S$ is smooth, it is flat with $S_2$
fibres. The relative $S_2$ extension property
\cite[Proposition 3.5]{Hassett-Kovacs} therefore gives
$$
\mathcal O_U\simeq i_*\mathcal O_V
$$
and
$$
\mathcal O_U(-D_{\Phi_U})
\simeq i_*\mathcal O_V(-D_{\Phi_U}|_V).
$$
These isomorphisms are compatible with the inclusions of
the ideal sheaves into the structure sheaves. Hence
$D_{\Phi_U}$ is the schematic closure in $U$ of its
restriction to $V$. Taking schematic closures in $X$
shows that $D_\Phi$ is unchanged. The same then holds
for $D_{\Phi,B}$.

We next prove (4). Let $g:T\to S$ be a base change, and
write
$$
g_U:U_T\to U,
\qquad
g_X:X_T\to X
$$
for the induced morphisms.
Formation of determinants of locally free sheaf
morphisms commutes with arbitrary base change. Hence
$$
\det(g_U^*\Phi_U)=g_U^*(\det\Phi_U).
$$
Since $D_{\Phi_U}$ is a relative effective Cartier
divisor, Proposition~\ref{prop-determinantal-divisors-families} gives
$$
D_{g_U^*\Phi_U}=g_U^*D_{\Phi_U}
$$
as relative effective Cartier divisors on $U_T/T$.

Taking schematic closures in $X_T$ gives
$$
D_{\Phi_T}=(D_\Phi)_T,
$$
by the definition of divisorial pullback.
Since $B_T$ is the divisorial pullback of $B$ and
divisorial pullback commutes with addition and
multiplication, we obtain
$$
\begin{aligned}
D_{\Phi_T,B_T}
&=D_{\Phi_T}+bB_T\\
&=(D_\Phi)_T+bB_T\\
&=(D_{\Phi,B})_T.
\end{aligned}
$$
This proves (4).

Finally, we prove (5). Choose a positive integer $q$
such that $qA$ and $q(K_{X/S}+B)$ are Cartier classes
over $S$ and $qc$ is an integer. By (2),
$$
qD_{\Phi,B}=qaA+qb(K_{X/S}+B)
\quad\text{in }\operatorname{MCl}(X/S).
$$
Since the right-hand side belongs to $\Pic(X/S)$,
so does the class of $qD_{\Phi,B}$. Thus the actual divisor $qD_{\Phi,B}$ is Cartier on $X$, by Lemma \ref{lem-mumford-cartier-class}.

Now let $q>0$ be any integer such that $qD_{\Phi,B}$
is Cartier. Since $D_{\Phi,B}$ is effective, so is
$qD_{\Phi,B}$. Moreover, its restriction to $U$ is
$$
qD_{\Phi,B}|_U
=
qD_{\Phi_U}+qbcN|_U,
$$
whose support contains no generic point of any
geometric fibre. Hence the canonical section of
$\mathcal O_X(qD_{\Phi,B})$ is nonzero on every
geometric fibre. By the fibrewise Cartier criterion
\cite[Tag 062Y]{Stacks}, $qD_{\Phi,B}$ is a
relative effective Cartier divisor.

Now by (4) and compatibility of divisorial
pullback with multiplication,
$$
qD_{\Phi_T,B_T}=(qD_{\Phi,B})_T.
$$
Since divisorial pullback agrees with ordinary
pullback for relative effective Cartier divisors,
we obtain
$$
qD_{\Phi_T,B_T}=g_X^*(qD_{\Phi,B}).
$$
This proves (5).
\end{proof}

\subsection{Cokernel functorial divisor rules}

We now apply the cokernel mechanism to produce functorial divisor rules in moduli settings.

\begin{thm}[Cokernel processes as functorial divisor rules]\label{thm-cokernel-functorial-div-rules}
Let
$$
\mathfrak F\subseteq
\mathfrak F_{\mathrm{klt}}(d,\Phi_c,\Gamma,\sigma),
\qquad d\geq 1,
$$
be a subfunctor. Suppose that a process $\Phi$ satisfies the following conditions:

\begin{itemize}
\item To every family
$$
p:(X,B),A\to S
\quad\text{in }\mathfrak F(S),
$$
it associates a morphism of locally free sheaves
$$
\Phi_U:\mathcal E_U\to\mathcal F_U
$$
on a relatively big open subset $U\subseteq X$,
satisfying the hypotheses of the preceding theorem
with fixed integers $a>0$ and $b\geq 0$.

\item The process is compatible with isomorphisms and 
arbitrary base change of families. More precisely,
let $h:X'\to X$ be either an isomorphism of families
or the morphism induced by a base change $T\to S$.
Let
$$
\Phi_{U'}:\mathcal E'_{U'}\to\mathcal F'_{U'}
$$
be the morphism on $X'$ given by $\Phi$.
Then on some relatively big open
subset $W\subseteq U'\cap h^{-1}(U)$, there are an
invertible sheaf $\mathcal L$ and isomorphisms
$$
\alpha:\mathcal E'_{U'}|_W
\simeq h^*\mathcal E_U|_W\otimes\mathcal L,
\qquad
\beta:\mathcal F'_{U'}|_W
\simeq h^*\mathcal F_U|_W\otimes\mathcal L,
$$
such that
$$
\beta\circ\Phi_{U'}|_W
=
u\bigl(h^*\Phi_U|_W\otimes
\mathrm{id}_{\mathcal L}\bigr)\circ\alpha
$$
for some $u\in H^0(W,\mathcal O_W^*)$.
\end{itemize}

Write $c=u_0/v_0$ in lowest terms, where
$u_0\in\Z_{\geq0}$ and $v_0\in\Z_{>0}$.
In particular, $v_0=1$ if $c=0$. Put
$$
c':=\frac1{v_0},
\qquad
\Gamma':=
\{a^e v\mid v\in\Gamma,\ 0\leq e\leq d\},
$$
$$
\sigma'(t):=
(1+bt)^d\sigma\left(\frac{at}{1+bt}\right),
\qquad
\Xi':=(d,\Phi_{c'},\Gamma',\sigma').
$$

Then the assignment
$$
(X,B),A\longmapsto
(X,B),D_{\Phi,B}
$$
defines a functorial divisor rule
$$
\mathfrak R_\Phi:
\mathfrak F\longrightarrow\mathfrak S_{\Xi'}.
$$
In particular, if $\mathfrak F$ has a coarse moduli
space $M_{\mathfrak F}$, the rule induces a morphism
$$
\rho_\Phi:M_{\mathfrak F}\longrightarrow M_{\Xi'},
$$
where $M_{\Xi'}$ is projective.
\end{thm}

\begin{proof}
All the assumptions of Theorem~\ref{thm-relative-cokernel-div-with-boundary}
are satisfied. Pick a family
$$
p:(X,B),A\to S
\quad\text{in }\mathfrak F(S).
$$ 
Consequently, the family has an associated effective
relative $\Q$-divisor
$$
D:=D_{\Phi,B}=D_\Phi+bB
$$
such that some positive multiple of $D$ is a relative
effective Cartier divisor and
$$
D\sim_{\Q,p}aA+b(K_{X/S}+B).
$$

We first verify the conditions on geometric fibres.
Assume $S=\Spec K$ for an algebraically closed field extension of $k$,  
and let $f:X\to Z$ be the contraction defined by
$K_X+B$. Since $A$ is ample over $Z$, $a>0$, and
$K_X+B\sim_{\Q,f}0$, the divisor $D$ is ample over $Z$.
Since $(X,B)$ is klt and
$D$ is effective and $\Q$-Cartier, $(X,B+tD)$ is
klt for sufficiently small $t>0$. Thus $(X,B),D$
is a stable minimal model.
Writing $B=cN$ with $N$ integral, we have
$$
v_0D=v_0D_\Phi+bu_0N.
$$
Thus $v_0D$ is an integral divisor,
and the coefficients of both $B$ and $D$ belong to
$\Phi_{c'}$. Moreover,
$$
K_X+B+tD
\sim_{\Q}
(1+bt)\left(K_X+B+\frac{at}{1+bt}A\right),
$$
hence every geometric fibre has the
fixed numerical data $\Xi'$, by the same calculations as in the proof of Proposition \ref{prop-rule-numerical-data}.

We next verify the conditions on families in general.
By \cite[Lemma 10.2]{Birkar-Moduli}, there is a
rational number $\tau>0$, depending only on $\Xi'$,
such that
$$
(X_{\bar s},B_{\bar s}+\tau D_{\bar s})
$$
is lc for every geometric fibre. The same holds
for every rational $0\leq t\leq\tau$.
Moreover, $K_{X/S}+B+tD$ is $\Q$-Cartier, and
$B+tD$ is a $\Q$-divisor obtained from
relative Mumford divisors. By
\cite[Definition--Theorem 4.7]{Kollar-Moduli},
applied locally on Noetherian affine opens of $S$,
the family
$$
(X,B+tD)\to S
$$
is locally stable. Consequently, $(X,B),D\to S$
belongs to $\mathfrak S_{\Xi'}(S)$.

Finally, we verify functoriality. Consider an
isomorphism of families or a base change, with
induced morphism $h:X'\to X$. By the compatibility
hypothesis, the corresponding morphisms $\Phi_U$
and $\Phi_{U'}$ are identified on a common relatively
big open subset $W$, up to a simultaneous line
bundle twist and multiplication by a unit. Taking
determinants shows that their zero divisors agree
on $W$ under pullback: the common twist cancels,
and multiplication by a unit does not change the
divisor.

By Theorem \ref{thm-relative-cokernel-div-with-boundary}, the corresponding relative Mumford
divisors $D_{\Phi}$ therefore agree under divisorial pullback.
Since $B$ is also compatible with divisorial
pullback, the same holds for $D_{\Phi,B}$.
Thus the assignment is compatible with isomorphisms
and arbitrary base change, and hence defines a
functorial divisor rule.

The last assertion of the theorem follows from Proposition \ref{prop-rule-moduli-morphism}
and \cite[Theorem 1.14]{Birkar-Moduli}.
\end{proof}

%%%%%%%%%%%%%
%%%%%%%%%%%%

\section{\bf Jet evaluation rules}
\label{sec-jet-evaluation-rules}

In this section we study functorial divisor rules induced by jet, more precisely, sheaves of principal parts.
For integers $d\geq1$ and $m\geq0$, we will use the following notation 
$$
r_{d,m}:=\binom{d+m}{d},
\qquad
c_{d,m}:=\binom{d+m}{d+1}
$$
throughout the section. In particular, $r_{d,0}=1$ and $c_{d,0}=0$.

\subsection{Relative principal parts and jet evaluation}
\label{subsec-relative-principal-parts-jet-evaluation}
We recall the definition of sheaves of principal parts and discuss their properties.
Let
$$
p:X\to S
$$
be a smooth separated morphism of relative dimension $d\geq1$ with geometrically integral fibres, where $S$ is a $k$-scheme, and let $\mathcal L$ be an invertible sheaf on $X$.
Since $p$ is separated, the diagonal
$$
\Delta=\Delta_{X/S}:X\to X\times_S X
$$
is a closed immersion. Let $\mathcal I_\Delta$ be its ideal sheaf and, for each integer $m\geq0$, let $\Delta^{(m)}$ be the closed subscheme defined by $\mathcal I_\Delta^{m+1}$. Let
$$
q_1,q_2:X\times_S X\to X
$$
be the projections, and write
$$
q_{i,m}:=q_i|_{\Delta^{(m)}}:\Delta^{(m)}\to X
\qquad(i=1,2).
$$
Define
$$
P_{X/S}^m(\mathcal L)
:=q_{1*}(q_2^*\mathcal L\otimes\mathcal O_{\Delta^{(m)}})
=q_{1,m*}q_{2,m}^*\mathcal L;
$$
see also \cite[(16.7.1)]{EGA}.

\emph{The construction is local on $X$.} Indeed, for any open subset $U\subseteq X$, the inverse image $q_{1,m}^{-1}(U)$ factors through the open subscheme $U\times_S U$ of $X\times_S X$, since $\Delta^{(m)}$ has the same underlying topological space as $\Delta$. The restriction of $\mathcal I_\Delta$ to $U\times_S U$ is the ideal of $\Delta_{U/S}$, and restriction commutes with taking powers. Hence, as schemes over $U$,
$$
q_{1,m}^{-1}(U)
=\Delta^{(m)}\cap(U\times_S U)
\simeq\Delta_{U/S}^{(m)}.
$$
Restricting the pushforward to $U$ therefore gives a canonical isomorphism
$$
P_{X/S}^m(\mathcal L)|_U
\simeq P_{U/S}^m(\mathcal L|_U).
$$

\emph{Local freeness of $P_{X/S}^m(\mathcal L)$.} Each quotient $\mathcal I_\Delta^i/\mathcal I_\Delta^{i+1}$ is annihilated by $\mathcal I_\Delta$, so we regard it as an $\mathcal O_X$-module via $\Delta$. The conormal sheaf of the diagonal is canonically
$$
\mathcal I_\Delta/\mathcal I_\Delta^2
\simeq
\Omega_{X/S}^1;
$$
see \cite[(16.3.1)]{EGA}. Since $p$ is smooth, the diagonal is a regular immersion by \cite[(17.12.1)]{EGA}, hence in particular quasi-regular. Therefore \cite[(16.9.8)]{EGA} shows that $\Omega_{X/S}^1$ is locally free and that the canonical homomorphism
$$
\operatorname{Sym}_{\mathcal O_X}^\bullet
\bigl(\mathcal I_\Delta/\mathcal I_\Delta^2\bigr)
\xrightarrow{\sim}
\bigoplus_{m\geq0}
\mathcal I_\Delta^m/\mathcal I_\Delta^{m+1}
$$
is an isomorphism. Consequently,
$$
\mathcal I_\Delta^m/\mathcal I_\Delta^{m+1}
\simeq
\operatorname{Sym}^m\Omega_{X/S}^1.
$$

We show that $q_{1,m}$ is finite, in fact finite locally free. 
Choose affine opens $V=\Spec R\subseteq S$ and $U=\Spec A\subseteq p^{-1}(V)$. Such opens $U$ cover $X$, and
$$
U\times_S U=U\times_V U=\Spec(A\otimes_RA).
$$
Writing
$$
I=\ker(A\otimes_RA\longrightarrow A),
\qquad
B_m=(A\otimes_RA)/I^{m+1},
$$
where the map defining $I$ is multiplication, the preceding locality statement gives
$$
q_{1,m}^{-1}(U)\simeq\Spec B_m.
$$
In particular, $q_{1,m}$ is affine. Regard $B_m$ as an $A$-module through the first tensor factor. Its $I$-adic filtration has graded pieces
$$
A,\quad I/I^2,\quad\ldots,\quad I^m/I^{m+1},
$$
and the preceding identifications give
$$
I^i/I^{i+1}\simeq\operatorname{Sym}^i\Omega_{A/R}^1,
\qquad i\geq1.
$$
Since $U\to V$ is smooth, $\Omega_{A/R}^1$ is a finitely generated projective $A$-module \cite[(17.2.3)]{EGA}. All the graded pieces are therefore finitely generated and projective. Using this projectivity, one shows that the successive short exact sequences of the filtration split as sequences of $A$-modules, so $B_m$ is finitely generated and projective as well. It follows that $q_{1,m}$ is finite and ${q_{1,m}}_*\mathcal{O}_{\Delta^{(m)}}$ is locally free.  By symmetry, the same holds for $q_{2,m}$.

We can then show that $P_{X/S}^m(\mathcal L)$ is locally free. Indeed, this may be
checked locally on $X$, and on an open subset $U$ on which
$\mathcal L$ is trivial we have
$$
P_{X/S}^m(\mathcal L)|_U
\simeq
P_{U/S}^m(\mathcal O_U)
=
q_{1,m*}\mathcal O_{\Delta_{U/S}^{(m)}},
$$
which is locally free by the preceding calculation.

\emph{The short exact sequence.}
For $m=0$ we have $\Delta^{(0)}=\Delta$, and both projections restrict to the identity under $\Delta\simeq X$. Hence
$$
P_{X/S}^0(\mathcal L)=\mathcal L.
$$
For $m\geq1$, the inclusion $\Delta^{(m-1)}\subseteq\Delta^{(m)}$ gives a short exact sequence
$$
0\to\mathcal I_\Delta^m/\mathcal I_\Delta^{m+1}
\to\mathcal O_{\Delta^{(m)}}
\to\mathcal O_{\Delta^{(m-1)}}\to0,
$$
where the end terms are regarded as sheaves on $\Delta^{(m)}$ by pushforward along the natural closed immersions. Tensoring by the invertible sheaf $q_{2,m}^*\mathcal L$ preserves exactness. Pushing forward by $q_{1,m}$ also preserves exactness, since $q_{1,m}$ is affine and the terms are quasi-coherent; see \cite[Tag 01XC]{Stacks}. Using the conormal identification and the fact that both projections restrict to the identity on $\Delta$, we obtain
$$
0\to\operatorname{Sym}^m\Omega_{X/S}^1\otimes\mathcal L
\to P_{X/S}^m(\mathcal L)
\to P_{X/S}^{m-1}(\mathcal L)\to0.
$$

\emph{Ranks.}
Since $P_{X/S}^m(\mathcal L)$ is locally free, the preceding exact sequence gives
$$
\operatorname{rank}P_{X/S}^m(\mathcal L)
=
\operatorname{rank}P_{X/S}^{m-1}(\mathcal L)
+
\operatorname{rank}\operatorname{Sym}^m\Omega_{X/S}^1.
$$
As $\Omega_{X/S}^1$ is locally free of rank $d$, induction on $m$ therefore gives
$$
\operatorname{rank}P_{X/S}^m(\mathcal L)
=
\sum_{i=0}^m\binom{d+i-1}{d-1}
=
\binom{d+m}{d}
=
r_{d,m}.
$$

\emph{Base change.}
The formation of the sheaves $P_{X/S}^m(\mathcal L)$ commutes with arbitrary base change. Indeed, let $g:T\to S$ be any morphism of schemes, put $X_T=X\times_S T$, and write
$$
g_X:X_T\to X,
\qquad
\mathcal L_T=g_X^*\mathcal L.
$$
Under the canonical identification
$$
(X\times_S X)\times_S T
\simeq X_T\times_T X_T,
$$
the base change of $\Delta_{X/S}$ is $\Delta_{X_T/T}$; see \cite[Tag 01KU]{Stacks}. The ideal of the latter is the extension of $\mathcal I_\Delta$, and extension of ideals commutes with taking powers. Consequently,
$$
\Delta_{X/S}^{(m)}\times_S T
\simeq\Delta_{X_T/T}^{(m)}.
$$
Thus the restricted projections for the base-changed family are the base changes of $q_{i,m}$ along $g_X$. Since pushforward of quasi-coherent sheaves under an affine morphism commutes with arbitrary base change, we obtain a canonical isomorphism
$$
g_X^*P_{X/S}^m(\mathcal L)
\simeq P_{X_T/T}^m(\mathcal L_T);
$$
see \cite[Tag 02KG]{Stacks}. Also see \cite[(16.4.5), (16.7.9)]{EGA}. 

\emph{The jet evaluation morphism.}
The usual evaluation morphism
$$
p^*p_*\mathcal L\to\mathcal L
$$
induces the relative jet-evaluation morphism. More precisely, since
$$
p\circ q_{1,m}=p\circ q_{2,m},
$$
pulling back the evaluation morphism along $q_{2,m}$ gives
$$
q_{1,m}^*(p^*p_*\mathcal L)
= q_{2,m}^*(p^*p_*\mathcal L)
\longrightarrow q_{2,m}^*\mathcal L.
$$
Taking pushdown by $q_{1,m}$ and applying adjunction then gives the jet evaluation morphism 
\begin{equation}\label{eq-relative-jet-evaluation}
j_{\mathcal L/S}^m:p^*p_*\mathcal L
\longrightarrow P_{X/S}^m(\mathcal L).
\end{equation}
Although formation of principal parts commutes with
arbitrary base change, the corresponding assertion for
the jet evaluation morphism requires compatibility of
$p_*\mathcal L$ with base change, as we will see below.

\medskip
\emph{Base change for jet evaluation.}
Assume that $p_*\mathcal L$ is quasi-coherent.
Let $g:T\to S$ be a morphism of schemes, and put
$$
p_T:X_T:=X\times_S T\to T,\qquad
\mathcal L_T:=g_X^*\mathcal L,
$$
where $g_X:X_T\to X$ is the induced morphism.
Pulling back the evaluation morphism
$p^*p_*\mathcal L\to\mathcal L$ via $g_X$ gives
$$
p_T^*g^*p_*\mathcal L
=g_X^*p^*p_*\mathcal L
\longrightarrow
g_X^*\mathcal L=\mathcal L_T.
$$
By adjunction, this corresponds to the natural
base-change morphism
$$
\beta:g^*p_*\mathcal L\longrightarrow p_{T*}\mathcal L_T.
$$
Consequently, the pulled-back evaluation morphism
factors as
$$
p_T^*g^*p_*\mathcal L
\xrightarrow{p_T^*\beta}
p_T^*p_{T*}\mathcal L_T
\longrightarrow\mathcal L_T.
$$

To simplify notation, put $q_i=q_{i,m}$ and let
$$
r_1,r_2:\Delta_{X_T/T}^{(m)}\to X_T
$$
be the two projections.

Recall that $j_{\mathcal L/S}^m$ is the composite
$$
p^*p_*\mathcal L
\longrightarrow q_{1*}q_1^*p^*p_*\mathcal L
= q_{1*}q_2^*p^*p_*\mathcal L
\longrightarrow q_{1*}q_2^*\mathcal L,
$$
where the first arrow is adjunction and the last
is induced by $p^*p_*\mathcal L\to\mathcal L$.

Let
$$
h:\Delta_{X_T/T}^{(m)}\to\Delta_{X/S}^{(m)}
$$
be the morphism induced by $g$. Since $q_1$ is affine,
for every quasi-coherent sheaf $\mathcal F$ on $\Delta_{X/S}^{(m)}$
we have
$$
g_X^*q_{1*}\mathcal F\simeq r_{1*}h^*\mathcal F.
$$ 
In particular,
$$
g_X^*q_{1*}q_1^*p^*p_*\mathcal L\simeq r_{1*}h^*q_1^*p^*p_*\mathcal L=
r_{1*}r_1^*p_T^*g^*p_*\mathcal L
$$
and
$$
g_X^*q_{1*}q_2^*\mathcal L
\simeq
r_{1*}h^*q_2^*\mathcal L=
r_{1*}r_2^*\mathcal L_T.
$$

Consequently, the pullback of $j_{\mathcal L/S}^m$ by $g_X$ 
is the composite
$$
g_X^*p^*p_*\mathcal L=p_T^*g^*p_*\mathcal L
\longrightarrow
r_{1*}r_1^*p_T^*g^*p_*\mathcal L=
r_{1*}r_2^*p_T^*g^*p_*\mathcal L
\longrightarrow
r_{1*}r_2^*\mathcal L_T
$$
where we use $p_T\circ r_1=p_T\circ r_2$.
By the factorisation of the pulled-back evaluation
morphism established above, the last arrow factors
through
$$
r_{1*}r_1^*p_T^*p_{T*}\mathcal L_T=r_{1*}r_2^*p_T^*p_{T*}\mathcal L_T.
$$

By naturality of adjunction and the factorisation of the
pulled-back evaluation morphism, we obtain the commutative
diagram
$$
\begin{CD}
p_T^*g^*p_*\mathcal L
@>{\eta}>>
r_{1*}r_1^*p_T^*g^*p_*\mathcal L
@>>>
r_{1*}r_2^*\mathcal L_T\\
@V{p_T^*\beta}VV
@V{r_{1*}r_1^*(p_T^*\beta)}VV
@|\\
p_T^*p_{T*}\mathcal L_T
@>{\eta}>>
r_{1*}r_1^*p_T^*p_{T*}\mathcal L_T
@>>>
r_{1*}r_2^*\mathcal L_T.
\end{CD}
$$
Here $\eta$ denotes the adjunction morphism for $r_1$.
The right horizontal arrows are induced by the evaluation
morphisms for $\mathcal L$ and $\mathcal{L}_T$, using the canonical identifications
$$
r_1^*p_T^*=r_2^*p_T^*.
$$
The left square commutes by naturality of adjunction,
while the right square commutes by the factorisation
of the pulled-back evaluation morphism.

Under the canonical base-change identification
$$
g_X^*P_{X/S}^m(\mathcal L)
\simeq P_{X_T/T}^m(\mathcal L_T),
$$
the upper composite is $g_X^*j_{\mathcal L/S}^m$,
while the lower composite is $j_{\mathcal L_T/T}^m$.
Consequently,
$$
g_X^*j_{\mathcal L/S}^m
=
j_{\mathcal L_T/T}^m\circ p_T^*\beta.
$$
In particular, if $\beta$ is an isomorphism,
then under the induced identifications of their
sources and targets, $g_X^*j_{\mathcal L/S}^m$
and $j_{\mathcal L_T/T}^m$ coincide.

%%%%%%%%%%%
\subsection{Jet divisors on smooth families}

We now use the above constructions to define jet divisors on smooth families.

\begin{prop}[Relative jet divisors]
\label{prop-relative-jet-divisors}
Let $p:X\to S$ be a smooth separated morphism of schemes of relative dimension $d$ with geometrically integral fibres, and let $\mathcal L$ be an invertible sheaf on $X$. Fix $m\geq0$ and assume that
\begin{itemize}
\item $p_*\mathcal L$ is locally free of rank $r_{d,m}$ and its formation commutes with arbitrary base change;
\item for every geometric point $\bar s\to S$, writing $\mathcal L_{\bar s}:=\mathcal L|_{X_{\bar s}}$, the jet evaluation morphism
$$
j_{\mathcal L_{\bar s}}^m:
H^0(X_{\bar s},\mathcal L_{\bar s})
\otimes_{k(\bar s)}\mathcal O_{X_{\bar s}}
\longrightarrow
P_{X_{\bar s}}^m(\mathcal L_{\bar s})
$$
is an isomorphism at the generic point of $X_{\bar s}$.
\end{itemize}
Then setting
$$
\mathcal M_m
:=
\det P_{X/S}^m(\mathcal L)
\otimes (\det p^*p_*\mathcal L)^{-1},
$$
the determinant of the relative jet evaluation morphism defines a section
$$
s_m:=\det j_{\mathcal L/S}^m
\in H^0(X,\mathcal M_m)
$$
with zero scheme
$$
R_m(X/S,\mathcal L):=Z(s_m)
$$
satisfying the following:
\begin{enumerate}
\item $R_m(X/S,\mathcal L)$ is a relative effective Cartier divisor on $X/S$; in particular, it is flat over $S$.

\item Its formation commutes with arbitrary base change: for any morphism $g:T\to S$, with induced morphism $g_X:X_{T}\to X$, one has
$$
R_m(X_{T}/T,g_X^*\mathcal L)
=
g_X^*R_m(X/S,\mathcal L).
$$
In particular, for every geometric point $\bar s\to S$,
$$
R_m(X/S,\mathcal L)|_{X_{\bar s}}
=
R_m(X_{\bar s},\mathcal L_{\bar s}),
$$
where the right-hand side is the divisor defined by the determinant of the fibrewise jet evaluation morphism.

\item There is an isomorphism
\begin{equation}\label{eq-relative-jet-divisor-line-bundle}
\mathcal O_X(R_m(X/S,\mathcal L))
\simeq
\mathcal L^{\otimes r_{d,m}}
\otimes
\omega_{X/S}^{\otimes c_{d,m}}
\otimes
(\det p^*p_*\mathcal L)^{-1},
\end{equation}
where $\omega_{X/S}:=\det\Omega_{X/S}^1$.

\item The construction is invariant under isomorphisms of families equipped with their line bundles.
\end{enumerate}
\end{prop}
\begin{proof}
By assumption and by \ref{subsec-relative-principal-parts-jet-evaluation}, the source and target of
$$
j^m_{\mathcal L/S}:
p^*p_*\mathcal L\longrightarrow
P^m_{X/S}(\mathcal L)
$$
are locally free of rank $r_{d,m}$, and the formation
of this morphism commutes with arbitrary base change.
By assumption, its restriction to every geometric
fibre is generically an isomorphism.

Proposition \ref{prop-determinantal-divisors-families} therefore shows that its determinant
defines a relative effective Cartier divisor
$R_m(X/S,\mathcal L)$, compatible with arbitrary base
change. This proves (1) and (2).
Moreover,
$$
\mathcal O_X(R_m(X/S,\mathcal L))
\simeq
\det P^m_{X/S}(\mathcal L)
\otimes
(\det p^*p_*\mathcal L)^{-1}.
$$

We prove that  
$$
\det P^l_{X/S}(\mathcal L)
\simeq
\mathcal L^{\otimes r_{d,l}}
\otimes\omega_{X/S}^{\otimes c_{d,l}}
$$
for any $l\ge 0$ by induction on $l$. 
For $l=0$, we have $P^0_{X/S}(\mathcal L)=\mathcal L$,
so the formula holds. For $l\ge 1$, the principal-parts
exact sequence
$$
0\to \operatorname{Sym}^l\Omega^1_{X/S}\otimes\mathcal L
\to P^l_{X/S}(\mathcal L)
\to P^{l-1}_{X/S}(\mathcal L)\to 0
$$
gives
$$
\det P^l_{X/S}(\mathcal L)
\simeq
\det P^{l-1}_{X/S}(\mathcal L)
\otimes \mathcal L^{\otimes \binom{d+l-1}{d-1}}
\otimes \omega_{X/S}^{\otimes \binom{d+l-1}{d}},
$$
where we use
$$
\det(\operatorname{Sym}^l\Omega^1_{X/S})
\simeq
\omega_{X/S}^{\otimes \binom{d+l-1}{d}}.
$$
The induction hypothesis and the identities
$$
r_{d,l}=r_{d,l-1}+\binom{d+l-1}{d-1},
\qquad
c_{d,l}=c_{d,l-1}+\binom{d+l-1}{d}
$$
now give
$$
\det P^l_{X/S}(\mathcal L)
\simeq
\mathcal L^{\otimes r_{d,l}}
\otimes\omega_{X/S}^{\otimes c_{d,l}}.
$$
Taking $l=m$ and tensoring by $(\det p^*p_*\mathcal L)^{-1}$ gives (3).

Finally, isomorphisms of families equipped with their
line bundles identify the relative diagonals,
principal-parts sheaves, and jet-evaluation morphisms.
They therefore identify the determinant divisors,
proving (4).
\end{proof}

\begin{rem}[The absolute case]\label{rem-absolute-jet-divisors}
Let $X$ be a smooth variety of dimension $d$ over $k$,
and let $A$ be a Cartier divisor. Taking $S=\Spec k$ and
$\mathcal L=\mathcal O_X(A)$ in the relative construction gives
the principal-parts sheaf $P_X^m(A)$ and the jet evaluation morphism
$$
j_A^m:H^0(X,A)\otimes_k\mathcal O_X\longrightarrow P_X^m(A).
$$
For any closed point $x\in X$, there is a natural identification
$$
P_X^m(A)\otimes k(x)\simeq
\mathcal O_X(A)_x/\mathfrak m_x^{m+1}\mathcal O_X(A)_x,
$$
under which $j_A^m(x)$ sends a global section to its germ modulo
$\mathfrak m_x^{m+1}$. Thus its kernel consists of sections vanishing
to order at least $m+1$ at $x$.

If $h^0(X,A)=r_{d,m}$ and $j_A^m$ is generically an isomorphism,
its determinant defines an effective Cartier divisor $R_m(X,A)$
satisfying
$$
R_m(X,A)\sim r_{d,m}A+c_{d,m}K_X.
$$
\end{rem}

\begin{rem}\label{rem-relative-jets-base-twist}
Under the hypotheses of Proposition~\ref{prop-relative-jet-divisors}, for any line bundle $\mathcal N$ on $S$, one has
$$
R_m(X/S,\mathcal L\otimes p^*\mathcal N)
=
R_m(X/S,\mathcal L).
$$
Indeed, the projection formula gives
$$
p_*(\mathcal L\otimes p^*\mathcal N)\simeq p_*\mathcal L\otimes\mathcal N,
$$
and the relative principal-parts construction gives
$$
P_{X/S}^m(\mathcal L\otimes p^*\mathcal N)
\simeq
P_{X/S}^m(\mathcal L)\otimes p^*\mathcal N.
$$
Under these identifications, the new jet evaluation morphism is
$$
j_{\mathcal L/S}^m\otimes\operatorname{id}_{p^*\mathcal N}.
$$
Thus tensoring both sides of the square morphism by the same line bundle does not change its determinantal divisor.

The cohomology-and-base-change hypothesis and fibrewise jet stability
are also unchanged by such a twist. Hence, for a relative Cartier class
$A\in\Pic(X/S)$ represented by $\mathcal L$, we may write
$$
R_m(X/S,A):=R_m(X/S,\mathcal L),
$$
independently of the representative.
\end{rem}

\subsection{Jet divisors on klt families}
\label{subsec-klt-jet-divisors}

We extend the preceding constructions to families of klt pairs.
Let
$$
p:(X,B)\to S
$$
be a separated locally stable morphism with geometrically integral klt fibres of
dimension $d\geq1$, with $K_{X/S}+B$ being $\Q$-Cartier as usual, and let $A\in \operatorname{MCl}(X/S)$ be a $\Q$-Cartier integral relative
Mumford class. Here $B=cN$ for some rational number $c\ge 0$ and relative effective Mumford divisor $N$.

Let $j:U\hookrightarrow X$ be an open subset of the smooth locus of $p$
whose complement has codimension at least two in every fibre, $A_U=A|_U$ is a
relative Cartier class and $N|_U$ is a relative effective Cartier divisor. Let $p_U:=p|_U$. 

If $g:T\to S$ is a morphism of base schemes,
$$
p_T:X_T:=X\times_S T\to T,\qquad g_X:X_T\to X,
$$
then putting
$$
U_T:=U\times_S T,\qquad j_T:U_T\hookrightarrow X_T,
$$
and letting $g_U:U_T\to U$ be the induced morphism,
we see that $U_T$ is contained in the smooth locus of $p_T$, and its
complement has codimension at least two in every fibre.

Choose a line bundle $\mathcal L_U$ representing
$A|_U$ and put
$$
\mathcal L:=j_*\mathcal L_U=\mathcal O_X(A).
$$
Since $p$ is flat with $S_2$ fibres, $\mathcal L$ is coherent and reflexive.
More generally, the pushforward by $j$ of a locally free sheaf on $U$
is coherent and reflexive on $X$. In particular, every locally free sheaf $\mathcal M$ on $X$ satisfies
$$
\mathcal M\simeq j_*(\mathcal M|_U).
$$
These statements follow from
\cite[Propositions~3.5--3.6 and Corollary~3.7]{Hassett-Kovacs}.

\medskip
\emph{Reflexive principal parts.}
For $m\geq0$, define the reflexive principal parts sheaf of order $m$ by
$$
P_{X/S}^{[m]}(A):=j_*P_{U/S}^m(\mathcal L_U).
$$
This is a coherent reflexive sheaf of rank
$
r_{d,m},
$
and
$$
P_{X/S}^{[0]}(A)=\mathcal L.
$$
Its determinant is understood reflexively:
$$
\det P_{X/S}^{[m]}(A)
:=j_*\det P_{U/S}^m(\mathcal L_U).
$$
The determinant formula from the smooth case gives
\begin{equation}\label{eq-klt-principal-parts-determinant}
\det P_{X/S}^{[m]}(A)
\simeq
\mathcal O_X(r_{d,m}A+c_{d,m}K_{X/S})
:=
j_*\mathcal O_U(r_{d,m}A|_U+c_{d,m}K_{U/S}).
\end{equation}

For a fixed representative $\mathcal L=\mathcal O_X(A)$, the principal parts sheaf and jet evaluation do not depend on $B$. They are independent of the choice of $U$: for two such open subsets,
the constructions agree on their intersection by locality of principal
parts, and hence on $X$ by uniqueness of reflexive extension.

\medskip
\emph{Base change.}
Let $g:T\to S$ be a morphism of base schemes, and let 
$p_T, g_X, U_T,j_T, g_U$ be the notation introduced above. 
For a coherent reflexive sheaf $\mathcal F$ on $X$ which is locally
free on $U$, define its reflexive pullback by
$$
g_X^{[*]}\mathcal F
:=j_{T_*}{g_U}^*(\mathcal F|_U).
$$
This construction is compatible with compositions of base changes.

Let $A_T$ denote the divisorial pullback of $A$. Then
$$
\mathcal L_T:=\mathcal O_{X_T}(A_T)
\simeq j_{T_*}{g_U}^*\mathcal L_U.
$$
Since smooth principal parts commute with arbitrary base change,
we obtain a canonical isomorphism
\begin{equation}\label{eq-klt-principal-parts-base-change}
g_X^{[*]}P_{X/S}^{[m]}(A)
\simeq
P_{X_T/T}^{[m]}(A_T).
\end{equation}
Here reflexive pullback is defined using the smooth locus; we do not
assert that ordinary pullback of the principal parts sheaf commutes
with base change.

\medskip
\emph{Jet evaluation.}
Recall the jet evaluation morphism
$$
j_{\mathcal L_U/S}^m:
{p_U}^*p_{U_*}\mathcal L_U\longrightarrow P_{U/S}^m(\mathcal L_U).
$$
Extending this to $X$ and using 
$$
\mathcal L=j_*\mathcal L_U, \quad p_*\mathcal L=p_{U_*}\mathcal L_U, \quad 
j_*{p_U}^*p_{U_*}\mathcal L_U=j_*j^*p^*p_*\mathcal{L},
$$
together with the adjunction 
$$
p^*p_*\mathcal{L}\to j_*j^*p^*p_*\mathcal{L}
$$
gives the reflexive jet-evaluation morphism
$$
j_{A/S}^{[m]}:
p^*p_*\mathcal O_X(A)\longrightarrow P_{X/S}^{[m]}(A).
$$

\medskip
\emph{Base change for $p_*\mathcal O_X(A)$ and jet evaluation.}
Put $p_{U_T}:=p_T|_{U_T}$.
We say that $p_*\mathcal O_X(A)$ commutes with the
base change $g:T\to S$ if the morphism
$$
g^*p_*\mathcal O_X(A)\longrightarrow
p_{T*}\mathcal O_{X_T}(A_T)
$$
induced by the natural base-change morphism
$$
g^*p_{U*}\mathcal L_U\longrightarrow
p_{U_T*}g_U^*\mathcal L_U
$$
and the identifications
$$
p_*\mathcal O_X(A)=p_{U*}\mathcal L_U,\qquad
p_{T*}\mathcal O_{X_T}(A_T)=p_{U_T*}g_U^*\mathcal L_U
$$
is an isomorphism.

Now suppose that $p_*\mathcal O_X(A)$ is locally free
and that its formation commutes with the base change
$g:T\to S$. Then
$$
g_X^{[*]}(p^*p_*\mathcal O_X(A))
\simeq p_T^*g^*p_*\mathcal O_X(A)
\simeq p_T^*p_{T*}\mathcal O_{X_T}(A_T),
$$
where the first isomorphism follows from the relative
$S_2$ extension property. Moreover,
\eqref{eq-klt-principal-parts-base-change} gives
$$
g_X^{[*]}P_{X/S}^{[m]}(A)
\simeq P_{X_T/T}^{[m]}(A_T).
$$
Under these identifications, the reflexive pullback
of $j_{A/S}^{[m]}$ agrees with $j_{A_T/T}^{[m]}$.
Indeed, by base change for jet evaluation established
in the end of \ref{subsec-relative-principal-parts-jet-evaluation}, the pullback via $g_U$ of
$j_{\mathcal L_U/S}^m$ is identified with
$j_{g_U^*\mathcal L_U/T}^m$. Applying $j_{T*}$
gives the desired assertion.

\begin{prop}[Jet divisors on klt families]
\label{prop-klt-relative-jet-divisors}
Let $p:(X,B)\to S$ and $A$ be as above. Fix $m\geq0$.
Assume that
\begin{itemize}
\item $p_*\mathcal O_X(A)$ is locally free of rank $r_{d,m}$ and its formation
commutes with arbitrary base change as defined above;
\item for every geometric point $\bar s\to S$, the reflexive jet
evaluation morphism
$$
j_{A_{\bar s}}^{[m]}:
H^0(X_{\bar s},A_{\bar s})\otimes_{k(\bar s)}\mathcal O_{X_{\bar s}}
\longrightarrow P_{X_{\bar s}}^{[m]}(A_{\bar s})
$$
is generically an isomorphism.
\end{itemize}
Then there is a canonically determined effective relative Mumford divisor
$$
R_m(X/S,A)
$$
and an effective relative $\Q$-divisor
$$
D_m(X/S,B,A):=R_m(X/S,A)+c_{d,m}B
$$
on $X$ satisfying the following properties:
\begin{enumerate}
\item  Some positive multiple of $D_m(X/S,B,A)$ is a
relative effective Cartier divisor.

\item There is an isomorphism of divisorial sheaves
\begin{equation}\label{eq-klt-relative-jet-divisor}
\mathcal O_X(R_m(X/S,A))
\simeq
\mathcal O_X(r_{d,m}A+c_{d,m}K_{X/S})
\otimes p^*(\det p_*\mathcal O_X(A))^{-1}.
\end{equation}
In particular,
$$
R_m(X/S,A)=r_{d,m}A+c_{d,m}K_{X/S}
\quad\text{in }\operatorname{MCl}(X/S),
$$
or equivalently,
$$
D_m(X/S,B,A)-c_{d,m}(K_{X/S}+B)=r_{d,m}A
\quad\text{in }\operatorname{MCl}(X/S).
$$

\item For every $g:T\to S$, base change holds for both divisors, that is,
$$
R_m(X_T/T,A_T)=R_m(X/S,A)_T,
\qquad
D_m(X_T/T,B_T,A_T)=D_m(X/S,B,A)_T.
$$
Moreover, if $qD_m(X/S,B,A)$ is Cartier, then
$$
qD_m(X_T/T,B_T,A_T)
=g_X^*(qD_m(X/S,B,A))
$$
as relative effective Cartier divisors.

\item The constructions depend only on the relative divisor class
$A$ and are invariant under isomorphisms of families preserving $B$
and $A$.
\end{enumerate}
\end{prop}

\begin{proof}
We use the notation introduced before the proposition,
in particular, $\mathcal L=\mathcal O_X(A)$. By assumption, the geometric fibres of $p$ are klt, hence normal, and $A$ is $\Q$-Cartier. Moreover, 
$$
p_{U*}\mathcal L_U=p_*\mathcal L,\qquad
p_{U_T*}g_U^*\mathcal L_U=p_{T*}\mathcal O_{X_T}(A_T).
$$
So $p_{U*}\mathcal L_U$ is locally free of rank $r_{d,m}$ and it commutes with base change by our assumptions.

Put $\mathcal E:=p_*\mathcal L$.
On $U$, the jet evaluation morphism
$$
\Phi_U:=j_{\mathcal L_U/S}^m:
p_U^*\mathcal E\longrightarrow P_{U/S}^m(\mathcal L_U)
$$
is a morphism of locally free sheaves of rank $r_{d,m}$.
By the base-change compatibility established above and by assumption,
its restriction to every geometric fibre of $p_U$
is generically an isomorphism.

By Proposition~\ref{prop-relative-jet-divisors} and its proof,
the determinant of $\Phi_U$ defines a relative
effective Cartier divisor
$$
R_U:=R_m(U/S,\mathcal L_U)
$$
satisfying
$$
\mathcal O_U(R_U)
\simeq
\mathcal L_U^{\otimes r_{d,m}}
\otimes\omega_{U/S}^{\otimes c_{d,m}}
\otimes (p_U^*\det\mathcal E)^{-1} \simeq \det P_{U/S}^m(\mathcal L_U) \otimes p_U^*(\det\mathcal E)^{-1}.
$$
In particular,
$$
R_U=[\det P_{U/S}^m(\mathcal L_U)]
-
[\det p_U^*\mathcal E]
=
r_{d,m}A_U+c_{d,m}K_{U/S}
$$
in $\Pic(U/S)$.

Thus the hypotheses of Theorem \ref{thm-relative-cokernel-div-with-boundary} are satisfied
with $a=r_{d,m}$ and $b=c_{d,m}$.
In particular, the schematic closure
$$
R_m(X/S,A):=\overline{R_U}
$$
is an effective relative Mumford divisor, and the divisor
$$
D_m(X/S,B,A):=R_m(X/S,A)+c_{d,m}B
$$
has a positive multiple which is a relative effective
Cartier divisor. This proves (1).

Moreover, pushing forward the above isomorphism for
$\mathcal O_U(R_U)$ by $j$ gives 
$$
\mathcal O_X(R_m(X/S,A))
\simeq
\mathcal O_X(r_{d,m}A+c_{d,m}K_{X/S})
\otimes p^*(\det\mathcal E)^{-1},
$$
while the remaining assertions of (2) follow from Theorem \ref{thm-relative-cokernel-div-with-boundary}.

By the base-change compatibility of reflexive jet
evaluation established above, the morphism on $U_T$
used to construct $R_m(X_T/T,A_T)$ is identified
with $g_U^*\Phi_U$.
Thus (3), including the assertion concerning Cartier
multiples, follows from Theorem~\ref{thm-relative-cokernel-div-with-boundary}(4)--(5).

Finally, the construction is independent of shrinking
$U$ by Theorem~\ref{thm-relative-cokernel-div-with-boundary}(3).
Replacing $\mathcal L$ by
$\mathcal L\otimes p^*\mathcal N$, where $\mathcal N$
is an invertible sheaf on $S$, does not change $R_U$
by Remark~\ref{rem-relative-jets-base-twist}, and hence does not change its schematic
closure in $X$.
Similarly, isomorphisms of families preserving $B$
and $A$ identify the determinant divisors on a common
relatively big open subset, by
Proposition~\ref{prop-relative-jet-divisors}(4)
and Remark~\ref{rem-relative-jets-base-twist}.
Taking schematic closures and adding the boundary
correction proves (4).
\end{proof}

\subsection{Jet stable families}
\label{subsec-jet-stable-families}

Fix $d\ge 1, m\geq0$. We say $(X,B),A$ is \emph{$m$-jet stable} if
\begin{itemize}
\item $(X,B)$ is a projective klt pair of dimension $d\geq1$;
\item $A$ is a $\Q$-Cartier integral Weil divisor class on $X$;
\item the reflexive jet evaluation morphism
$$
j_A^{[m]}:H^0(X,A)\otimes_k\mathcal O_X\to P_X^{[m]}(A)
$$
is generically an isomorphism.
\end{itemize}
In particular, $h^0(X,A)=r_{d,m}$. The last condition can equivalently
be checked on any dense open subset of $X_{\mathrm{reg}}$.

For families, we also require the spaces of sections to form a vector
bundle compatibly with base change. More precisely, we say that
$$
p:(X,B),A\to S
$$
is an \emph{$m$-jet stable family} if
\begin{itemize}
\item $p:(X,B)\to S$ is a projective locally stable morphism
with geometrically integral klt fibres of dimension $d$;
\item $A$ is a $\Q$-Cartier integral relative Mumford class;
\item $p_*\mathcal O_X(A)$ is locally free and its formation commutes
with arbitrary base change in the sense of \ref{subsec-klt-jet-divisors};
\item for every geometric point $\bar s\to S$, the fibre
$(X_{\bar s},B_{\bar s}),A_{\bar s}$ is $m$-jet stable.
\end{itemize}
Here $B_{\bar s},A_{\bar s}$ denote divisorial pullback as usual. When $B=0$,
we omit the boundary from the notation. 

Recall from \ref{subsec-klt-jet-divisors} that the base-change
condition in the definition means that
$$
g^*p_*\mathcal O_X(A) \longrightarrow p_{T_*}\mathcal O_{X_T}(A_T)
$$
is an isomorphism for every $g:T\to S$. The definition is independent
of the representative sheaf $\mathcal O_X(A)$: replacing it by
$O_X(A)\otimes p^*\mathcal N$, with $\mathcal N$ invertible on $S$,
preserves the local freeness and base change property of $p_*\mathcal O_X(A)$, and fibrewise jet stability.
Moreover, $m$-jet stability of families is preserved by base change.

The following lemma identifies divisorial pullback of
$\mathcal O_X(A)$ with ordinary pullback, allowing us to apply
the usual cohomology-and-base-change results.

\begin{lem}[Divisorial sheaves and base change]
\label{lem-klt-divisorial-sheaves-base-change}
Assume that 
\begin{itemize}
\item $p:(X,B)\to S$ is a projective locally stable morphism
with geometrically integral klt fibres; 
\item $A$ is a $\Q$-Cartier integral
relative Mumford class, and we have chosen $\mathcal L:=\mathcal O_X(A)$.
\end{itemize}
Then $\mathcal L$ is flat over $S$ with $S_2$ geometric fibres, and for
every base change $g:T\to S$ there is a canonical isomorphism
$$
g_X^*\mathcal L\simeq\mathcal O_{X_T}(A_T),
$$
where $g_X:X_T\to X$ is the induced morphism and $A_T$ is the
divisorial pullback of $A$.
\end{lem}

\begin{proof}
All assertions of the lemma are local on $S$, so we may assume that $S$ is affine
and Noetherian. We first show that $\mathcal L$ is flat over $S$ with $S_2$ geometric fibres.
Choose $j:U\hookrightarrow X$ as in \ref{subsec-klt-jet-divisors}
and a relatively very ample invertible sheaf $\mathcal H$ on $X$.
For $n\gg 0$, the sheaf
$\mathcal L\otimes\mathcal H^{\otimes n}$ is globally generated.
Fix a point $s\in S$ and choose a global section $\alpha$ of this sheaf
which is nonzero at some point of $U_s$.

Since $p|_U$ is smooth, hence open, after shrinking $S$ around $s$,
the section $\alpha$ is not identically zero on any fibre of $U\to S$. As these fibres are integral, by the fibrewise
Cartier criterion the zero divisor $D_U$ of $\alpha|_U$
is a relative effective Cartier divisor whose schematic
closure $D$ in $X$ is a relative Mumford divisor.

By the definition of the divisorial sheaf and the projection
formula for $j$, we have
$$
\mathcal O_X(D)\simeq
\mathcal L\otimes\mathcal H^{\otimes n}.
$$
Since $A$ is $\Q$-Cartier, the class of $D$ is $\Q$-Cartier,
hence $D$ is $\Q$-Cartier by Lemma \ref{lem-mumford-cartier-class}.

By \cite[Corollary 4.33, case (2.79.1)]{Kollar-Moduli}, $\mathcal O_X(D)$ is flat over $S$ with $S_2$ fibres.
Tensoring by $\mathcal H^{\otimes(-n)}$ shows that
$\mathcal L$ is flat over $S$ with $S_2$ fibres.
Since we are in characteristic zero, its geometric fibres
are also $S_2$.

Now we prove the base change property. Put $U_T:=U\times_S T$, and write $j_T:U_T\hookrightarrow X_T$ and
$g_U:U_T\to U$ for the induced maps. The sheaf $g_X^*\mathcal L$ is
flat over $T$ with $S_2$ fibres. Hence the extension property
\cite[Proposition~3.5]{Hassett-Kovacs} gives
$$
g_X^*\mathcal L
\simeq j_{T*}g_U^*(\mathcal L|_U)
=\mathcal O_{X_T}(A_T).
$$
\end{proof}

\begin{prop}[Cohomology locus]
\label{prop-cohomology-locus}
Assume that
\begin{itemize}
\item $p:X\to S$ is a proper morphism;
\item $\mathcal F$ is a coherent sheaf on $X$ that is flat over $S$.
\end{itemize}
Then for each integer $r\geq0$, there is a unique reduced locally closed
subscheme $S^{(r)}\subseteq S$ such that a morphism $g:T\to S$
factors through $S^{(r)}$ if and only if
$p_{T_*}g_X^*\mathcal F$ is locally free of rank $r$ and its formation
commutes with arbitrary base change over $T$.
Its underlying set is
$$
|S^{(r)}|=\{s\in S\mid h^0(X_s,\mathcal F_s)=r\}.
$$
Moreover, the corresponding locus after base change is
$$
T^{(r)}=(T\times_S S^{(r)})_{\mathrm{red}}.
$$
\end{prop}

\begin{proof}
Apply \cite[Proposition~3.21(1)]{Kollar-Moduli}
locally on $S$, and take the reduced structure on
the representing locus. Since the test schemes $T$
are reduced, the universal property is unchanged.
Uniqueness glues the local constructions.

Applying the universal property to $\Spec k(s)\to S$
gives
$$
|S^{(r)}|=\{s\in S\mid h^0(X_s,\mathcal F_s)=r\},
$$
since formation of global sections over a field
commutes with arbitrary base change.

For any base change $g:T\to S$, the universal property
shows that $(T\times_S S^{(r)})_{\rm red}$ represents
the corresponding condition for the pulled-back family
on reduced test schemes. Hence, by uniqueness,
$$
T^{(r)}=(T\times_S S^{(r)})_{\rm red}.
$$
\end{proof}

\begin{prop}[Openness of jet stability]
\label{prop-openness-jet-admissibility}
Assume that
\begin{itemize}
\item $p:(X,B)\to S$ is a projective locally stable morphism
with geometrically integral klt fibres of dimension $d$;
\item $A$ is a $\Q$-Cartier integral relative Mumford class;
\item $p_*\mathcal O_X(A)$ is locally free of rank $r_{d,m}$ and its
formation commutes with arbitrary base change as in \ref{subsec-klt-jet-divisors}.
\end{itemize}
Then
$$
S^{\mathrm{iso}}
:=\{s\in S\mid j_{A_{\bar s}}^{[m]}
\text{ is generically an isomorphism}\}
$$
is open in $S$, where $\bar s$ is any geometric point over $s$.
Moreover, formation of this open subscheme commutes with arbitrary
base change.
\end{prop}
\begin{proof}
Choose $j:U\hookrightarrow X$ as in
\ref{subsec-klt-jet-divisors} and use the usual notation
$
p_U:=p|_U.
$
Since $p_*\mathcal O_X(A)$ is locally free and its
formation commutes with arbitrary base change as in \ref{subsec-klt-jet-divisors}, 
$$
p_{U_*}\mathcal O_U(A|_U)=p_*\mathcal O_X(A)
$$ 
is locally free and its formation commutes with arbitrary base change.

The restriction of the reflexive jet evaluation $j^{[m]}_{A/S}$ to $U$ is a morphism
of locally free sheaves of rank $r_{d,m}$, which is just 
$$
j^m_{A|_U/S}:p_U^*p_{U_*}\mathcal O_U(A|_U)
\to P^m_{U/S}(A|_U).
$$
For a base change $g:T\to S$, put 
$$
U_T:=U\times_S T
$$
and let $g_U:U_T\to U$ be the induced morphism.
Then 
$$
j^{[m]}_{A_T/T}|_{U_T}
=j^m_{g_U^*A|_U/T}
=g_U^*j^m_{A|_U/S},
$$
where the first equality follows from the definitions of divisorial pullback and reflexive jet evaluation and the last equality follows from the assumption on
$p_*\mathcal O_X(A)$ and the base-change property
of jet evaluation for smooth morphisms established in \ref{subsec-relative-principal-parts-jet-evaluation}.
In particular, for every geometric point $\bar s\to S$,
we have
$$
j^{[m]}_{A_{\bar s}}|_{U_{\bar s}}
=j^m_{A|_U/S}|_{U_{\bar s}}.
$$

Now let $W\subseteq U$ be the isomorphism locus of $j^m_{A|_U/S}$,
equivalently the nonvanishing locus of $\det j^m_{A|_U/S}$.
It is open, and its formation commutes with base change.
Since $U_{\bar s}$ is dense in the integral variety
$X_{\bar s}$, we have
$$
s\in S^{\mathrm{iso}}
\quad\Longleftrightarrow\quad
W_{\bar s}\neq\varnothing
\quad\Longleftrightarrow\quad
W_{s}\neq\varnothing.
$$
Thus $|S^{\mathrm{iso}}|=p_U(W)$. The morphism $p_U$ is smooth,
hence open, so $p_U(W)$ is open, hence $S^{\mathrm{iso}}$ is open.

For a base change $g:T\to S$, the compatibility of jet
evaluation established above identifies the corresponding
isomorphism locus with $W\times_S T$. For $t\in T$
and $s=g(t)$, its fibre over $t$ is
$$
(W\times_S T)_t
\simeq W_s\times_{\Spec k(s)}\Spec k(t).
$$
This fibre is nonempty if and only if $W_s$ is nonempty.
Consequently, the generic-isomorphism open subscheme of $T$
is $T\times_S S^{\mathrm{iso}}$.
\end{proof}

\begin{rem}
\label{rem-jet-locus-openness}
Without the hypothesis on $p_*\mathcal O_X(A)$ in the preceding proposition,
the jet-stable locus need not be open. Jet stability forces
$$
h^0(X_{\bar s},A_{\bar s})=r_{d,m},
$$
and this rank condition in general defines only a locally closed locus.

A useful sufficient condition for local freeness of
$p_*\mathcal O_X(A)$ and compatibility of its formation
with arbitrary base change is
$$
H^i(X_{\bar s},A_{\bar s})=0
\qquad
\text{for every geometric point $\bar s\to S$ and every $i>0$}.
$$
Indeed, by Lemma~\ref{lem-klt-divisorial-sheaves-base-change},
$\mathcal O_X(A)$ is flat over $S$ and for every base change
$g:T\to S$ we have
$$
g_X^*\mathcal O_X(A)\simeq\mathcal O_{X_T}(A_T).
$$
Thus we can apply the usual cohomology-and-base-change results
to $\mathcal O_X(A)$.
The vanishing implies that $p_*\mathcal O_X(A)$ is locally free and its
formation commutes with usual arbitrary base change; see
\cite[(7.7.5), (7.9.9)]{EGAIII-2}.
Its rank is
$$
h^0(X_s,A_s)=\chi(X_s,A_s),
$$
which is locally constant by \cite[(7.9.4)]{EGAIII-2}.
Thus the locus where the rank equals $r_{d,m}$ is open and closed,
and jet stability is open on that locus.
\end{rem}

\begin{thm}[Jet-stable locus]
\label{thm-jet-stable-locus}
Assume that
\begin{itemize}
\item $p:(X,B)\to S$ is a projective locally stable morphism
with geometrically integral klt fibres of dimension $d$;
\item $A$ is a $\Q$-Cartier integral relative Mumford class.
\end{itemize}
Then there is a unique reduced locally closed subscheme
$$
S^{\mathrm{jet}}\subseteq S
$$
satisfying the following properties:
\begin{enumerate}

\item The underlying set of $S^{\mathrm{jet}}$ consists precisely of the points $s\in S$ for which
$(X_{\bar s},B_{\bar s}),A_{\bar s}$ is $m$-jet stable.
\item A morphism $g:T\to S$ factors through
$S^{\mathrm{jet}}$ if and only if
$$
p_T:(X_T,B_T),A_T\to T
$$
is an $m$-jet stable family, where $B_T,A_T$ are the divisorial
pullbacks of $B,A$.
\item Formation of $S^{\mathrm{jet}}$ commutes with base change: the corresponding locus in $T$ is
$$
T^{\mathrm{jet}}=(T\times_S S^{\mathrm{jet}})_{\mathrm{red}}.
$$
\end{enumerate}
\end{thm}
\begin{proof}
Choose a representative $\mathcal O_X(A)$.
By Lemma~\ref{lem-klt-divisorial-sheaves-base-change},
it is flat over $S$ and its ordinary pullbacks are the
divisorial sheaves of the pulled-back classes.
Put $r:=r_{d,m}$ and let
$$
S^{(r)}\subseteq S
$$
be the reduced locally closed subscheme given by
Proposition~\ref{prop-cohomology-locus}.
Then a morphism $g:T\to S$ factors through $S^{(r)}$
if and only if $p_{T_*}\mathcal O_{X_T}(A_T)$ is locally free
of rank $r$ and its formation commutes with arbitrary base change.

Over $S^{(r)}$, the base-changed family satisfies the hypotheses of
Proposition~\ref{prop-openness-jet-admissibility}. We thus obtain
an open subscheme
$$
S^{\mathrm{jet}}\subseteq S^{(r)}
$$
consisting of the points over which the geometric fibres
are $m$-jet stable. In particular, $S^{\mathrm{jet}}$
is reduced and locally closed in $S$.

A morphism $g:T\to S$ factors through $S^{(r)}$
exactly when the pulled-back family satisfies the cohomological
condition with rank $r$; it then factors through
$S^{\mathrm{jet}}$ exactly when every geometric fibre
is $m$-jet stable, by
Proposition~\ref{prop-openness-jet-admissibility}.
Since the sheaf of sections of an $m$-jet stable family
necessarily has rank $r$, this proves (2).
Uniqueness also follows from (2).

Applying (2) to geometric points gives (1), since
formation of global sections over a field commutes
with arbitrary base change.

For a base change $g:T\to S$, the universal property in (2)
shows that $(T\times_S S^{\mathrm{jet}})_{\mathrm{red}}$
represents the $m$-jet stability condition for the pulled-back
family on reduced bases. Hence, by uniqueness,
$$
T^{\mathrm{jet}}=(T\times_S S^{\mathrm{jet}})_{\mathrm{red}},
$$
proving (3).
\end{proof}

\subsection{Reconstruction}
\label{subsec-jet-reconstruction-invariants}

Fix integers $d\geq1$ and $m\geq0$. To simplify notation we use 
$$
r:=r_{d,m}, \quad c:=c_{d,m}
$$
throughout this subsection. 
For a normal variety $X$, write $\operatorname{Cl}(X)$ for its Weil
class group which coincides with $\operatorname{MCl}(X)$, and write $\operatorname{Cl}(X)[r]$ for its $r$-torsion subgroup.

\begin{prop}[Reconstruction]
\label{prop-jet-reconstruction}
Let $(X,B),A$ be $m$-jet stable, with $\dim X=d$. Then:
\begin{enumerate}
\item We have
\begin{equation}\label{eq-jet-reconstruction}
rA\sim D_m(X,B,A)-c(K_X+B),
\end{equation}
hence
$$
[A]=\frac{1}{r}\bigl([D_m(X,B,A)]-c[K_X+B]\bigr)
\quad\text{in }N^1(X)_{\Q}.
$$
\item There are only finitely many $\Q$-Cartier integral Weil divisor
classes $A'$, up to linear equivalence, such that $(X,B),A'$ is $m$-jet
stable and
$$
D_m(X,B,A')=D_m(X,B,A).
$$
\item If
$$
\operatorname{Cl}(X)[r]=0,
$$
then $A$ is the unique divisor class satisfying the
conditions in $(2)$.
\end{enumerate}
\end{prop}

\begin{proof}
By Proposition~\ref{prop-klt-relative-jet-divisors}(2),
applied over $\Spec k$, we have
$$
D_m(X,B,A)-c(K_X+B)\sim rA.
$$
Since $A$, $K_X+B$ and $D_m(X,B,A)$ are $\Q$-Cartier,
passing to numerical classes gives the expression
for the numerical class $[A]$.

Now let $A'$ be another $\Q$-Cartier integral Weil divisor class such
that $(X,B),A'$ is $m$-jet stable and
$$
D_m(X,B,A')=D_m(X,B,A).
$$
Applying (1) to $A$ and $A'$ gives
$$
r(A'-A)\sim0.
$$
Thus all such classes $A'$ lie in the single coset
$$
[A]+\operatorname{Cl}(X)[r]
$$
of $\operatorname{Cl}(X)$.

We argue that $\operatorname{Cl}(X)[r]$ is finite. Choose a projective
resolution of singularities $f:Y\to X$, and let $G\subseteq\Pic(Y)$ be the subgroup
generated by the classes of the $f$-exceptional prime divisors.
Pushforward of Weil divisors gives an exact sequence
$$
0\to G\to\Pic(Y)\to\operatorname{Cl}(X)\to0.
$$
Indeed, every Weil divisor on $X$ is the pushforward of its strict
transform on $Y$, which is Cartier. Moreover, if a divisor on $Y$ has linearly
trivial pushforward, subtracting the divisor of the corresponding
rational function leaves an exceptional divisor. Applying the snake lemma to multiplication by $r$
on this exact sequence gives an exact sequence
$$
\Pic(Y)[r]\longrightarrow\operatorname{Cl}(X)[r]
\longrightarrow G/rG.
$$
More precisely, for a class $D\in \operatorname{Cl}(X)[r]$, choose a lift $F\in \Pic(Y)$. Then $rF$ necessarily belongs to $G$ and we take the class of $rF$ in $G/rG$ be the image of $D$. This is independent of the choice of $F$. 

The group $G/rG$ is finite because $G$ is finitely generated, hence it is enough to show that $\Pic(Y)[r]$ is finite.
Consider the Neron-Severi group
$$
{\rm NS}(Y)=\Pic(Y)/\Pic^0(Y).
$$
The exact sequence defining ${\rm NS}(Y)$ gives
$$
0\to\Pic^0(Y)[r]\to\Pic(Y)[r]\to{\rm NS}(Y)[r].
$$
Since $Y$ is smooth and projective, $\Pic^0(Y)$ is an abelian variety
\cite[Theorem~5.4 and Remark~5.25]{Kleiman-Picard}, and its $r$-torsion
is finite \cite[Theorem 8.2]{Milne-AV}.
Moreover, ${\rm NS}(Y)$ is finitely generated by the N\'eron--Severi
theorem \cite[Expos\'e~XIII, Th\'eor\`eme~5.1]{SGA6}.
Thus $\Pic(Y)[r]$ is finite, and consequently so is
$\operatorname{Cl}(X)[r]$. This proves (2), and the coset description
gives (3).
\end{proof}

\begin{cor}[Reconstruction in families]
\label{cor-jet-reconstruction-families}
Let $p:(X,B),A\to S$ be an $m$-jet stable family.
Suppose that $A'$ is another $\Q$-Cartier integral relative
Mumford class such that $p:(X,B),A'\to S$ is $m$-jet stable and
$$
D_m(X/S,B,A')=D_m(X/S,B,A).
$$
Then
$$
r(A'-A)=0\quad\text{in }\operatorname{MCl}(X/S).
$$
In particular, $A'=A$ if either
\begin{itemize}
\item $\operatorname{MCl}(X/S)[r]=0$, or
\item $\operatorname{Cl}(X_{\bar s})[r]=0$ for every geometric
point $\bar s\to S$.
\end{itemize}
\end{cor}

\begin{proof}
Applying Proposition~\ref{prop-klt-relative-jet-divisors}(2)
to $A$ and $A'$ gives
$$
\begin{aligned}
rA'
&=D_m(X/S,B,A')-c(K_{X/S}+B)\\
&=D_m(X/S,B,A)-c(K_{X/S}+B)\\
&=rA
\end{aligned}
$$
in $\operatorname{MCl}(X/S)$. Thus $r(A'-A)=0$,
so in particular $A'=A$ if
$\operatorname{MCl}(X/S)[r]=0$.

Now assume that $\operatorname{Cl}(X_{\bar s})[r]=0$
for every geometric point $\bar s\to S$.
Put $C:=A'-A$ and choose a representative divisorial
sheaf $\mathcal L:=\mathcal O_X(C)$.
Since $C$ is $\Q$-Cartier, by
Lemma~\ref{lem-klt-divisorial-sheaves-base-change},
$\mathcal L$ is flat over $S$ and
$$
\mathcal L|_{X_{\bar s}}
\simeq\mathcal O_{X_{\bar s}}(C_{\bar s}).
$$
Moreover, $rC=0$ implies $rC_{\bar s}\sim 0$.
By assumption, $C_{\bar s}\sim 0$, hence
$$
\mathcal L|_{X_{\bar s}}\simeq\mathcal O_{X_{\bar s}}.
$$
In particular,
$$
h^0(X_{\bar s},\mathcal L|_{X_{\bar s}})=1.
$$
Since $S$ is reduced, the cohomology locus $S^{(1)}$
given by Proposition~\ref{prop-cohomology-locus}
is equal to $S$. Consequently,
$p_*\mathcal L$ is invertible and its formation
commutes with arbitrary base change.

The evaluation morphism
$$
p^*p_*\mathcal L\to\mathcal L
$$
is an isomorphism on every geometric fibre.
Since $\mathcal L$ is flat over $S$, Nakayama's lemma
applied first to the cokernel and then to the kernel
shows that it is an isomorphism.
Thus $\mathcal L$ is the pullback of an invertible
sheaf on $S$, so $C=0$ in $\operatorname{MCl}(X/S)$,
that is, $A'=A$.
\end{proof}

\subsection{Jet rules and moduli morphisms}
\label{subsec-jet-rules-moduli}

We now apply the preceding constructions to klt polarised
minimal models. Fix integers $d\geq1$ and $m\geq0$.
We use the conventions for families and polarisation classes of
\ref{subsec-divisor-classes} and
\ref{subsec-families-polarised-pairs}.
Fix $c\in\Q_{\ge 0}$, write $c=c_1/c_2$ in lowest terms, where $c_1\in\Z_{\geq0}$ and $c_2\in\Z_{>0}$,
and put
$$
c':=1/c_2.
$$
If $c=0$, then $c_1=0$ and $c_2=1$, so $c'=1$.

\begin{thm}[Jet rules and moduli morphisms]
\label{thm-jet-rules-moduli}
Let
$$
\mathfrak F\subseteq
\mathfrak F_{\rm klt}(d,\Phi_c,\Gamma,\sigma)
$$
be a subfunctor, and let $\mathfrak F^{\rm jet}$ be the
subfunctor consisting of $m$-jet stable families.
Then the following hold:
\begin{enumerate}
\item $\mathfrak F^{\rm jet}$ is a locally closed subfunctor of
$\mathfrak F$. Moreover, if for every family
$$
p:(X,B),A\to S
$$
in $\mathfrak F$, the sheaf $p_*\mathcal O_X(A)$ is locally
free and its formation commutes with arbitrary base change,
then $\mathfrak F^{\rm jet}$ is an open subfunctor of
$\mathfrak F$.

\item For every geometric object
$(X,B),A\in\mathfrak F^{\rm jet}$,
$$
(X,B),D_m(X,B,A)
$$
is a stable minimal model.

\item The relative jet construction defines a functorial divisor rule
$$
\mathfrak R_m:\mathfrak F^{\rm jet}\longrightarrow
\mathfrak S_{\Xi'},
$$
where
$$
\Xi':=(d,\Phi_{c'},\Gamma',\sigma'),
$$
with
$$
\Gamma':=\{r_{d,m}^e v\mid v\in\Gamma,\ 0\leq e\leq d\},
\qquad
\sigma'(t):=(1+c_{d,m}t)^d
\sigma\left(\frac{r_{d,m}t}{1+c_{d,m}t}\right).
$$

\item If $\mathfrak F^{\rm jet}$ has a coarse moduli space
$M_{\mathfrak F^{\rm jet}}$, then $\mathfrak R_m$ induces a natural
morphism
$$
\rho_m:M_{\mathfrak F^{\rm jet}}\longrightarrow M_{\Xi'},
$$
where $M_{\Xi'}$ is the projective coarse moduli space of
$\mathfrak S_{\Xi'}$. Moreover, if $M_{\mathfrak F^{\rm jet}}$ is of finite type over $k$,
then $\rho_m$ is quasi-finite.

\item If
$$
\operatorname{Cl}(X)[r_{d,m}]=0
$$
for every geometric object $(X,B),A\in\mathfrak F^{\rm jet}$,
then the rule $\mathfrak R_m$ is reconstructible.
In particular, in the setting of $(4)$, the morphism $\rho_m$
is injective on geometric points.
\end{enumerate}
\end{thm}

\begin{proof}
By Theorem~\ref{thm-jet-stable-locus},
$\mathfrak F^{\rm jet}$ is a locally closed subfunctor of
$\mathfrak F$. Now suppose that the cohomological condition
in $(1)$ holds. Consider a family 
$$
p:(X,B),A\to S \quad \in \mathfrak F(S).
$$ 
Since $p_*\mathcal O_X(A)$ is locally free
and its formation commutes with arbitrary base change, the locus
$$
S^{(r_{d,m})}:=
\{s\in S\mid h^0(X_{\bar s},A_{\bar s})=r_{d,m}\}
$$
is open and closed in $S$, being the locus where
$p_*\mathcal O_X(A)$ has rank $r_{d,m}$.
By Proposition~\ref{prop-openness-jet-admissibility},
$S^{\rm jet}$ is open in $S^{(r_{d,m})}$, hence open in $S$.
This proves $(1)$.

For each family $p:(X,B),A\to S$ in $\mathfrak F^{\rm jet}$,
choose $j:U\hookrightarrow X$ as in
\ref{subsec-klt-jet-divisors} and consider the jet evaluation
morphism
$$
\Phi_U:=j^m_{A|_U/S}.
$$
By the definition of an $m$-jet stable family, the hypotheses of
Proposition~\ref{prop-klt-relative-jet-divisors} are satisfied.
As shown in its proof, $\Phi_U$ satisfies the hypotheses of
Theorem~\ref{thm-relative-cokernel-div-with-boundary}
with $a=r_{d,m}$ and $b=c_{d,m}$, and the associated
boundary-corrected cokernel divisor is
$$
D_{\Phi,B}=D_m(X/S,B,A).
$$
Moreover, by the constructions in \ref{subsec-klt-jet-divisors}
and the calculation in Remark~\ref{rem-relative-jets-base-twist},
the process assigning $\Phi_U$ is compatible with isomorphisms
and arbitrary base change in the sense of
Theorem~\ref{thm-cokernel-functorial-div-rules}.
Thus Theorem~\ref{thm-cokernel-functorial-div-rules} applies to
$\mathfrak F^{\rm jet}$ with $a=r_{d,m}$ and $b=c_{d,m}$,
giving $(2)$, $(3)$ and the first assertion of $(4)$,
including the formulas for the target numerical data.

Alternatively, since Proposition~\ref{prop-klt-relative-jet-divisors}
already establishes the compatibility of $D_m(X/S,B,A)$
with isomorphisms and divisorial base change, one can verify
directly that the jet construction defines a functorial divisor
rule by the same numerical and local stability arguments as in
the proof of Theorem~\ref{thm-cokernel-functorial-div-rules}.

Assume in addition that $M_{\mathfrak F^{\rm jet}}$ is of finite
type over $k$. Fix a geometric point of $M_{\Xi'}$ in the image
of $\rho_m$, represented by $(X,B),D$.
After transporting polarisation classes along isomorphisms
of the associated stable minimal models, every geometric point
of the fibre is represented by $(X,B),A$ with
$$
D_m(X,B,A)=D.
$$
By Proposition~\ref{prop-jet-reconstruction}(2), there are
only finitely many such divisor classes $A$.
Hence $\rho_m$ has finite geometric fibres and, being of
finite type, is quasi-finite.
This completes the proof of $(4)$.

Finally, under the torsion-vanishing assumption in $(5)$,
Corollary~\ref{cor-jet-reconstruction-families} shows that
for any fixed family $(X,B)\to S$ and any two relative
polarisation classes $A,A'$ defining objects of
$\mathfrak F^{\rm jet}(S)$, we have
$$
D_m(X/S,B,A)=D_m(X/S,B,A')
\implies A=A'.
$$
Therefore $\mathfrak R_m$ is reconstructible by
Proposition~\ref{prop-reconstruction-criterion}. The last assertion follows from
Proposition~\ref{prop-rule-moduli-morphism-reconstructible}.

Note that the quasi-finiteness and reconstructibility assertions
are independent of the choice of target data for the jet rule.
\end{proof}

\subsection{Jet compactifications}
\label{subsec-jet-compactifications}

We apply the jet rule to the compactification constructions of
Subsection~\ref{subsec-rule-compactification}.
Fix integers $d\geq1$ and $m\geq0$.

\begin{cor}[Jet compactifications]
\label{cor-jet-compactifications}
Assume that 
\begin{itemize}
\item $\mathfrak F$ is a subfunctor 
$$
\mathfrak F\subseteq
\mathfrak F_{\rm klt}(d,\Phi_c,\Gamma,\sigma)
$$
and 
$\mathfrak F^{\rm jet}$ is its subfunctor of $m$-jet stable
families;
\item $\mathfrak F^{\rm jet}$ has a nonempty
reduced separated coarse moduli space $M:=M_{\mathfrak F^{\rm jet}}$ of finite type;

\item $\Xi'$ is fixed target data for the jet rule
$\mathfrak R_m$ on $\mathfrak F^{\rm jet}$, for example
the data supplied by Theorem~\ref{thm-jet-rules-moduli},
and 
$$
\rho_m:M\longrightarrow M_{\Xi'}
$$
is the induced jet morphism.
\end{itemize}
Then $\rho_m$ is quasi-finite, and the following hold:
\begin{enumerate}
\item If $\rho_m$ is a locally closed immersion, then
$$
\overline M^{\,m}
:=\overline{\rho_m(M)}_{\rm red}
\subseteq M_{\Xi'}
$$
is a projective compactification of $M$.

\item If $M$ is normal, then the normalised compactification
$$
\overline M^{\,m,\nu}
:=\overline M^{\,\mathfrak R_m,\nu}
$$
defined in Subsection~\ref{subsec-rule-compactification}
is a normal projective compactification of $M$.

\item If $M$ is normal and $\rho_m$ is injective on geometric
points, then each irreducible component of
$\overline M^{\,m,\nu}$ maps finitely and birationally onto
its image in $M_{\Xi'}$.
In this case, $\overline M^{\,m,\nu}$ is the disjoint union
of the ordinary normalisations of the reduced image closures
of the components of $M$. The injectivity hypothesis holds,
in particular, if
$$
\operatorname{Cl}(X)[r_{d,m}]=0
$$
for every geometric object $(X,B),A\in\mathfrak F^{\rm jet}$.
\end{enumerate}
These compactifications are canonically determined by the
jet rule and the chosen target data. They have the
stable-minimal-model modular interpretations described in
Subsection~\ref{subsec-rule-compactification}.
\end{cor}

\begin{proof}
The quasi-finiteness of $\rho_m$ follows from
Theorem~\ref{thm-jet-rules-moduli}(4).
Now $(1)$ follows from
Theorem~\ref{thm-compactification-by-divisor-rule},
$(2)$ follows from
Theorem~\ref{thm-normalised-rule-compactification}
and the construction preceding it, and $(3)$ follows from
Corollary~\ref{cor-normalised-rule-injective}.
The last assertion follows from
Theorem~\ref{thm-jet-rules-moduli}(5).
\end{proof}

\begin{rem}
The klt condition is imposed on the source families, not on the
compactification boundary. The limiting objects are stable minimal
models in the ambient target moduli problem and need not be klt.
Neither the source polarisation nor the jet construction is required
to extend to the limiting fibre; see
Subsection~\ref{subsec-rule-compactification}.
\end{rem} 

\subsection{Log Calabi--Yau pairs}
\label{subsec-cy-jet}

For klt log Calabi--Yau pairs, the cohomological condition
in Theorem~\ref{thm-jet-rules-moduli}(1) is automatic,
and the target numerical data simplify considerably.
As usual, log Calabi--Yau means $K_X+B\sim_{\Q}0$.
Again fix integers $d\geq1$ and $m\geq0$.

\begin{prop}[Log Calabi--Yau jet morphisms]
\label{prop-cy-jet-moduli}
Let
$$
\mathfrak F\subseteq
\mathfrak F_{\rm klt}(d,\Phi_c,\Gamma,\sigma)
$$
be a subfunctor such that
$$
K_X+B\sim_{\Q}0
$$
for every geometric object $(X,B),A\in\mathfrak F$.
Then the following hold:
\begin{enumerate}
\item The $m$-jet stable families form an open subfunctor
$$
\mathfrak F^{\rm jet}\subseteq\mathfrak F.
$$
The jet construction defines a functorial divisor rule
$$
\mathfrak R_m:\mathfrak F^{\rm jet}\longrightarrow
\mathfrak S_{\Xi'},
$$
where
$$
\Xi':=(d,\Phi_{c'},\Gamma',\sigma'),
$$
with $c'$ as in Theorem~\ref{thm-jet-rules-moduli} and
$$
\Gamma':=\{r_{d,m}^d v\mid v\in\Gamma\},
\qquad
\sigma'(t):=r_{d,m}^d\sigma(t).
$$

\item If $\mathfrak F^{\rm jet}$ has a coarse moduli space
$M_{\mathfrak F^{\rm jet}}$ of finite type, then the induced morphism
$$
\rho_m:M_{\mathfrak F^{\rm jet}}\longrightarrow M_{\Xi'}
$$
is quasi-finite.

\item If
$$
\operatorname{Cl}(X)[r_{d,m}]=0
$$
for every geometric object $(X,B),A\in\mathfrak F^{\rm jet}$,
then the jet rule is reconstructible. In particular,
in the setting of $(2)$, $\rho_m$ is injective on
geometric points.
\end{enumerate}
\end{prop}
\begin{proof}
Let $p:(X,B),A\to S$ be a family in $\mathfrak F$.
For every geometric point $\bar s\to S$, we have
$$
K_{X_{\bar s}}+B_{\bar s}\sim_{\Q}0.
$$
Thus the contraction defined by
$K_{X_{\bar s}}+B_{\bar s}$ is constant, so
$A_{\bar s}$ is ample. In particular,
$$
A_{\bar s}-(K_{X_{\bar s}}+B_{\bar s})
$$
is ample. By Kawamata-Viehweg vanishing,
we have
$$
H^i(X_{\bar s},A_{\bar s})=0
\qquad\text{for every }i>0.
$$
Hence, by Remark~\ref{rem-jet-locus-openness},
$p_*\mathcal O_X(A)$ is locally free and its formation
commutes with arbitrary base change.
Theorem~\ref{thm-jet-rules-moduli} therefore shows that
$\mathfrak F^{\rm jet}$ is an open subfunctor of
$\mathfrak F$ and that the relative jet construction
defines a functorial divisor rule.

Since the contraction defined by $K_X+B$ is constant
for every geometric object $(X,B),A\in\mathfrak F$,
we can take the target fibre-volume set to be
$$
\Gamma'=\{r_{d,m}^d v\mid v\in\Gamma\}.
$$
Moreover, since $\sigma(t)=\vol(A)t^d$, the formula in
Theorem~\ref{thm-jet-rules-moduli}(3) gives
$$
\sigma'(t)
=(1+c_{d,m}t)^d
\sigma\left(\frac{r_{d,m}t}{1+c_{d,m}t}\right)
=r_{d,m}^d\sigma(t).
$$
Thus the jet rule takes values in $\mathfrak S_{\Xi'}$
with the numerical data in the statement, proving $(1)$.

Assertions $(2)$ and $(3)$ follow from
Theorem~\ref{thm-jet-rules-moduli}(4)--(5).
\end{proof}

\begin{cor}[Log Calabi--Yau jet compactifications]
\label{cor-cy-jet-compactifications}
In the setting of Proposition~\ref{prop-cy-jet-moduli},
assume that $\mathfrak F^{\rm jet}$ has a nonempty reduced
separated coarse moduli space $M_{\mathfrak F^{\rm jet}}$ of finite type.
Then the conclusions of Corollary~\ref{cor-jet-compactifications}
hold for the jet morphism
$$
\rho_m:M_{\mathfrak F^{\rm jet}}\longrightarrow M_{\Xi'},
$$
with target data $\Xi'$ as in
Proposition~\ref{prop-cy-jet-moduli}.

In particular, if $M_{\mathfrak F^{\rm jet}}$ is normal, then
$\overline M_{\mathfrak F^{\rm jet}}^{\,m,\nu}$ is a normal projective
compactification of $M_{\mathfrak F^{\rm jet}}$.
If, in addition,
$$
\operatorname{Cl}(X)[r_{d,m}]=0
$$
for every geometric object $(X,B),A\in\mathfrak F^{\rm jet}$,
then $\overline M_{\mathfrak F^{\rm jet}}^{\,m,\nu}$ is the disjoint union of the
ordinary normalisations of the reduced image closures of
the components of $M_{\mathfrak F^{\rm jet}}$ in $M_{\Xi'}$.
\end{cor}

\begin{proof}
Apply Corollary~\ref{cor-jet-compactifications}
to the jet rule with target data $\Xi'$ supplied by
Proposition~\ref{prop-cy-jet-moduli}.
\end{proof}

%%%%%%%%%%%%%%%%%%%%%%%%
%%%%%%%%%%%%%%%%%%%%%%%%

\section{\bf Examples and applications}

The purpose of this section is to illustrate the scope and
versatility of the machinery developed in Sections 3--5.
We show how functorial divisor rules arise in a wide range
of geometric settings, encompassing varieties of different
dimensions, singularities and Kodaira dimensions.
Although much of the section is devoted to jet rules,
we also consider other geometric mechanisms for constructing distinguished divisors and the associated moduli morphisms.
We emphasise general constructions and infinite series of
examples, as well as geometric phenomena that arise in
particular cases.

\subsection{Projective space, homogeneous varieties and products}
\label{subsec-projective-homogeneous}

We begin with projective space, which provides the basic homogeneous
model for the jet construction.

\begin{prop}
\label{prop-projective-space-jets}
Let $H$ be a hyperplane divisor on $\PP^d$ with $d\geq1$,
and let $a,m\geq0$ be integers. Then:
\begin{enumerate}
\item If $a\geq m$, the jet evaluation morphism
$$
j_{aH}^m:
H^0(\PP^d,aH)\otimes_k\mathcal O_{\PP^d}
\to \mathcal P_{\PP^d}^m(aH)
$$
is surjective.
\item The polarised variety $\PP^d,aH$ is $m$-jet stable
if and only if $a=m$.
\item For every $m\geq0$, the morphism $j_{mH}^m$ is an
isomorphism, and hence the jet divisor
$$
R_m(\PP^d,mH)=0.
$$
\end{enumerate}
\end{prop}

\begin{proof}
Fix a closed point $x\in\PP^d$ and choose homogeneous coordinates
with
$$
x=(1:0:\cdots:0).
$$
Recall from Remark \ref{rem-absolute-jet-divisors} that the fibre of $j_{aH}^m$ at $x$ is the natural map
$$
H^0(\PP^d,aH)\to
\mathcal O_{\PP^d}(aH)_x/
\mathfrak m_x^{m+1}\mathcal O_{\PP^d}(aH)_x.
$$
Put $S=k[x_0,\ldots,x_d]$ and $U=D_+(x_0)$.
Trivialising $\mathcal O_{\PP^d}(aH)$ on $U$ amounts to
the isomorphism
$$
S(a)_{(x_0)}\xrightarrow{\sim}S_{(x_0)},
\qquad
\frac{f}{x_0^n}\mapsto\frac{f}{x_0^{n+a}},
$$
where the two modules are the spaces of sections of
$\mathcal O_{\PP^d}(aH)$ and $\mathcal O_{\PP^d}$ on $U$,
respectively.

Assume $a\geq m$. Under this isomorphism, the global sections
$$
x_0^{a-\sum_{i=1}^d\alpha_i}x_1^{\alpha_1}\cdots x_d^{\alpha_d},
\qquad \sum_{i=1}^d\alpha_i\leq m,
$$
of $\mathcal O_{\PP^d}(aH)$ are identified with
the monomials $z_1^{\alpha_1}\cdots z_d^{\alpha_d}$ in the local parameters $z_i=x_i/x_0$.
Their classes form a basis of
$\mathcal O_{\PP^d,x}/\mathfrak m_x^{m+1}$.
Thus $j_{aH}^m$ is surjective, proving (1).

Moreover,
$$
h^0(\PP^d,aH)=\binom{d+a}{d},
\qquad
\rk\mathcal P_{\PP^d}^m(aH)=\binom{d+m}{d}.
$$
These ranks coincide precisely when $a=m$, in which case
the surjective morphism is an isomorphism, proving (2) and (3).
\end{proof}

The following is a more general result which in particular applies to homogeneous varieties.

\begin{prop}[Vanishing of jet divisors]
\label{prop-homogeneous-jets}
Let $X,A$ be $m$-jet stable where $X$ is a smooth projective 
variety of dimension $d\geq1$. Then:
\begin{enumerate}
\item If $X$ has no nonempty proper closed subset invariant
under $\Aut(X,A)$, then
$$
R_m(X,A)=0.
$$
\item If $A$ is ample and $m\geq1$, then
$$
R_m(X,A)=0
\quad\Longleftrightarrow\quad
(X,A)\simeq(\PP^d,mH),
$$
where $H$ is a hyperplane divisor class on $\PP^d$.
\end{enumerate}
\end{prop}

\begin{proof}
By the functoriality of the jet construction,
$\Supp R_m(X,A)$ is a proper closed subset of $X$ invariant
under $\Aut(X,A)$. By assumption it is empty, proving (1).

Now assume that $A$ is ample and $m\geq1$.
If $R_m(X,A)=0$, then the jet evaluation morphism
$j_A^m$ is an isomorphism, so
$$
\mathcal P_X^m(A)\simeq\mathcal O_X^{\oplus r_{d,m}}.
$$
The forward implication follows from
\cite[Theorem 3.1]{BDRS-jets}.
Although the cited result is stated over $\C$, it extends
to any algebraically closed field of characteristic zero
by spreading out.
The converse follows from
Proposition~\ref{prop-projective-space-jets}.
\end{proof}

Products provide obstruction to jet stability,
arising from the restriction of jets to the factors.

\begin{prop}[Products]
\label{prop-product-jets}
Let $X_1,X_2$ be smooth projective varieties of positive
dimensions $d_1,d_2$, respectively, and let $A_i$ be a
Cartier divisor on $X_i$. Put
$$
X=X_1\times X_2,
\qquad
A=p_1^*A_1+p_2^*A_2,
$$
where $p_i:X\to X_i$ are the projections.
Then $X,A$ is not $m$-jet stable for any $m\geq1$.
\end{prop}

\begin{proof}
Suppose that $X,A$ is $m$-jet stable. Then the jet evaluation
morphism $j_A^m$ is surjective at some closed point
$(x_1,x_2)\in X$.
By the description of the fibres of the jet evaluation
morphism in Remark \ref{rem-absolute-jet-divisors}, restricting sections to the slices
$X_1\times\{x_2\}$ and $\{x_1\}\times X_2$ and using
the induced surjections of the truncated local rings
shows that $j_{A_i}^m$ is surjective at $x_i$.
In particular,
$$
h^0(X_i,A_i)\geq r_{d_i,m}.
$$

By the K\"unneth formula,
$$
h^0(X,A)
=h^0(X_1,A_1)h^0(X_2,A_2)
\geq r_{d_1,m}r_{d_2,m}.
$$
On the other hand, one can check
$$
r_{d_1,m}r_{d_2,m}>r_{d_1+d_2,m}.
$$
This contradicts the rank equality
required for $m$-jet stability.
\end{proof}

%%%%%%%%%%%%%%%%%%%%%

\subsection{Jet and Jacobian divisors}
\label{subsec-jet-jacobian-divisors}

We relate jet divisors to Jacobian divisors of generically finite
maps. Throughout this subsection we work with normal varieties.

Let $X$ be a normal variety of dimension $d\geq1$, let $A$ be
an integral Weil divisor, and let $V\subseteq H^0(X,A)$ be a
subspace of dimension $r_{d,m}$. When the restricted jet evaluation
morphism
$$
j_{V,A}^{[m]}:V\otimes_k\mathcal O_X\to\mathcal P_X^{[m]}(A)
$$
is generically an isomorphism, denote its cokernel divisor by
$R_m(X,A;V)$. As in \ref{subsec-klt-jet-divisors}, this is the closure of the determinant
divisor on $X_{\rm reg}$, and
$$
R_m(X,A;V)\sim r_{d,m}A+c_{d,m}K_X.
$$
When $V=H^0(X,A)$, $j_{V,A}^{[m]}$ is just $j_{A}^{[m]}$ so we omit $V$ from the notation.

If $F\ge 0$ is an integral Weil divisor, viewing $V$
as a subspace of $H^0(X,A+F)$ via the natural inclusion $\mathcal O_X(A)\to\mathcal O_X(A+F)$ we see that $j_{V,A+F}^{[m]}$ is generically an isomorphism. Moreover, 
\begin{equation}\label{eq-jet-divisor-fixed-part}
R_m(X,A+F;V)=R_m(X,A;V)+r_{d,m}F.
\end{equation}
Indeed, locally on $X_{\rm reg}$, choose an open subset $U$
on which we can trivialise the invertible sheaves so that
the inclusion fits into the exact sequence
$$
0\to\mathcal O_U(A)\to\mathcal O_U(A+F)
\to\mathcal O_{F|_U}\to0.
$$
Since the second projection from the $m$-th infinitesimal
neighbourhood of the diagonal is flat and the first
projection is finite, applying the principal-parts
functor gives an exact sequence
$$
0\to\mathcal P_U^m(A)\to\mathcal P_U^m(A+F)
\to\mathcal P_U^m(\mathcal O_{F|_U})\to0.
$$
The length of
$\mathcal P_U^m(\mathcal O_{F|_U})$ at any codimension-one
point of $U$ is $r_{d,m}$ times that of $\mathcal O_{F|_U}$ because 
pullback by the second projection multiplies the
length by $r_{d,m}$, whereas pushforward by the first
projection preserves the length, since the corresponding
residue fields are isomorphic.
Thus the cokernel divisor of
$\mathcal P_U^m(A)\to\mathcal P_U^m(A+F)$
is $r_{d,m}F|_U$. By compatibility with jet evaluation,
this gives the claimed equality.

\begin{lem}[Functoriality of principal parts]
\label{lem-first-jets-functoriality}
Let $f:X\to Z$ be a morphism of smooth varieties of dimension
$d\geq1$, and let $\mathcal L$ be a line bundle on $Z$.
For every $m\geq0$, there is a natural morphism
$$
\theta_f^m:f^*\mathcal P_Z^m(\mathcal L)
\to\mathcal P_X^m(f^*\mathcal L)
$$
compatible with jet evaluation. Moreover, for $m\geq1$,
we have a commutative diagram with exact rows
$$
\begin{CD}
0 @>>> f^*\Sym^m\Omega_Z^1\otimes f^*\mathcal L
@>>> f^*\mathcal P_Z^m(\mathcal L)
@>>> f^*\mathcal P_Z^{m-1}(\mathcal L) @>>> 0\\
@. @V{\Sym^m(df)\otimes\operatorname{id}}VV
@V{\theta_f^m}VV
@V{\theta_f^{m-1}}VV @.\\
0 @>>> \Sym^m\Omega_X^1\otimes f^*\mathcal L
@>>> \mathcal P_X^m(f^*\mathcal L)
@>>> \mathcal P_X^{m-1}(f^*\mathcal L) @>>> 0,
\end{CD}
$$
where $df:f^*\Omega_Z^1\to\Omega_X^1$ is the morphism
on differentials.

Under the determinant identifications of Proposition~\ref{prop-relative-jet-divisors},
we have
$$
\det\theta_f^m=(\det df)^{\otimes c_{d,m}}.
$$
In particular, for $m\geq1$, the morphism $\theta_f^m$
is an isomorphism at a point if and only if $df$ is an
isomorphism at that point, and $\theta_f^m$ is generically
an isomorphism if and only if $f$ is dominant.
\end{lem}

\begin{proof}
The inverse image of the ideal of $\Delta_Z$ under $f\times f$
is contained in the ideal of $\Delta_X$,  hence $f\times f$
induces morphisms
$$
g_m:\Delta_X^{(m)}\to\Delta_Z^{(m)}.
$$
Writing $p_i$ and $q_i$ for the projections from
$\Delta_X^{(m)}$ and $\Delta_Z^{(m)}$, respectively,
we have $q_i\circ g_m=f\circ p_i$.
Pulling back the adjunction morphism
$$
q_1^*q_{1*}q_2^*\mathcal L\to q_2^*\mathcal L
$$
by $g_m$ and applying adjunction for $p_1$ gives
$$
f^*q_{1*}q_2^*\mathcal L\to
p_{1*}p_2^*f^*\mathcal L,
$$
which is $\theta_f^m$ by the construction in 5.1.
Compatibility with jet evaluation follows from
$g_m^*q_2^*=p_2^*f^*$.

Compatibility of the morphisms $g_m$ with the natural
inclusions of the infinitesimal neighbourhoods of the
diagonals gives the commutativity of the right square
in the diagram. The induced morphism on the conormal
sheaves of the diagonals is $df$, which gives the
left vertical morphism and the commutativity of the
left square. The upper row is exact since the
principal-parts exact sequences on $Z$ are locally split.

Taking determinants in the diagram and using the natural
determinant identification for symmetric powers as in
the proof of Proposition~\ref{prop-relative-jet-divisors}, we have
$$
\det\Sym^i(df)
=(\det df)^{\otimes\binom{d+i-1}{d}}
$$
and the identity
$$
\sum_{i=1}^m\binom{d+i-1}{d}=c_{d,m},
$$
we obtain the claimed determinant formula $\det\theta_f^m=(\det df)^{\otimes c_{d,m}}$ by induction
on $m$, as $\theta_f^0$ is the identity. The last assertion follows from this determinant formula.
\end{proof}

Let $f:X\to Z$ be a generically finite morphism of
normal varieties of the same dimension. Assume that either $f$ is finite or $K_Z$
is $\Q$-Cartier. In the former case we use the pullback of
Weil divisors defined by ramification indices, and in the
latter case the usual pullback of $\Q$-Cartier divisors.
Choosing compatible canonical divisors
$$
K_Z=\divi_Z(\eta),\qquad K_X=\divi_X(f^*\eta)
$$
for a nonzero rational top form $\eta$ on $Z$, define the
\emph{Jacobian divisor}
$$
J_f:=K_X-f^*K_Z.
$$
It is independent of $\eta$ and on
$X_{\rm reg}\cap f^{-1}Z_{\rm reg}$ it is the determinant
divisor of the morphism on differentials.
If $f$ is finite, then
$$
J_f=\sum_P(e_P-1)P
$$
is the ramification divisor, where $e_P$ is the ramification
index at the prime divisor $P$ on $X$.
If $f$ is birational, $J_f$ is the discrepancy divisor.
In general, $J_f$ need not be effective.

\begin{prop}[Higher-jet Jacobian formula]
\label{prop-higher-jets-jacobian}
Assume that
\begin{itemize}
\item $f:X\to Z$ is a generically finite morphism of normal varieties of dimension $d\geq1$;
\item either $f$ is finite or $Z$ is smooth;
\item $L$ is an integral Weil divisor on $Z$ and $A=f^*L$;
\item $m\geq1$ and $V\subseteq H^0(Z,L)$, with $j_{V,L}^{[m]}$ generically an isomorphism.
\end{itemize}
Then $j_{f^*V,A}^{[m]}$ is generically an isomorphism and
\begin{equation}\label{eq-higher-jets-jacobian}
R_m(X,A;f^*V)=f^*R_m(Z,L;V)+c_{d,m}J_f.
\end{equation}
In particular, if $Z,L$ is $m$-jet stable, $X$ is projective
and klt, and $h^0(X,A)=r_{d,m}$, then $X,A$ is $m$-jet stable and
$$
R_m(X,A)=f^*R_m(Z,L)+c_{d,m}J_f.
$$
\end{prop}

\begin{proof}
Put 
$$
W=Z_{\rm reg}, \quad U=X_{\rm reg}\cap f^{-1}W, \quad f_U=f|_U:U\to W.
$$
Pullback identifies $V$ with a subspace of $H^0(X,A)$.
By Lemma~\ref{lem-first-jets-functoriality},
the restriction of $j_{f^*V,A}^{[m]}$ to $U$ is the composite
$$
f^*V\otimes_k\mathcal O_U
\xrightarrow{f_U^*(j_{V,L}^{[m]}|_W)}
f_U^*\mathcal P_W^m(L|_W)
\xrightarrow{\theta_{f_U}^m}
\mathcal P_U^m(A|_U)
$$
and both morphisms are generically isomorphisms, hence so is
$j_{f^*V,A}^{[m]}$.

The cokernel divisor of the composite is the sum of the
cokernel divisors of the two morphisms. The first has
cokernel divisor
$$
f_U^*(R_m(Z,L;V)|_W),
$$
and by Lemma~\ref{lem-first-jets-functoriality}, the second
has cokernel divisor
$$
c_{d,m}J_f|_U.
$$
This gives \eqref{eq-higher-jets-jacobian} on $U$, hence
on $X$ since $X\setminus U$ has codimension at least two.

The last assertion of the proposition follows by taking $V=H^0(Z,L)$,
as in this case $A$ is $\Q$-Cartier and
$f^*V=H^0(X,A)$ as both sides have the same dimension.
\end{proof}

The proposition can be extended to the case where $f$
is not necessarily finite and $Z$ is normal, provided
$L$ and $K_Z$ are $\Q$-Cartier and $f^*L$ is integral.

\begin{cor}
\label{cor-jets-projective-space-covers}
Let $f:X\to\PP^d$ be a generically finite morphism
from a normal variety of dimension $d\geq1$, and let $H$
be a hyperplane divisor on $\PP^d$.
If $A=f^*(mH)$ for some $m\geq1$ and
$h^0(X,A)=r_{d,m}$, then $j_A^{[m]}$ is generically an
isomorphism and
$$
R_m(X,A)=c_{d,m}J_f.
$$
In particular, if $(X,B)$ is a projective klt pair,
then $(X,B),A$ is $m$-jet stable.
\end{cor}

\begin{proof}
Apply Propositions~\ref{prop-projective-space-jets}
and \ref{prop-higher-jets-jacobian}.
\end{proof}

\begin{prop}[Jet divisors of rational linear systems]
\label{prop-first-jets-ramification}
Let $X$ be a normal variety of dimension $d\geq1$, let $A$
be an integral Weil divisor, and let $V\subseteq H^0(X,A)$
be a subspace of dimension $d+1$. Let $f:X\dashrightarrow\PP^d$
be the rational map defined by $V$ and let $F$ be the divisorial
fixed part of the corresponding linear system. Then:
\begin{enumerate}
\item The morphism $j_{V,A}^{[1]}$ is generically an isomorphism
if and only if $f$ is dominant.
\item When the conditions in (1) hold, for each $m\geq1$,
identifying $\Sym^m V$ with its image in $H^0(X,mA)$,
the corresponding $m$-jet evaluation morphism is
generically an isomorphism and
$$
R_m(X,mA;\Sym^m V)
=c_{d,m}J_f+mr_{d,m}F
=c_{d,m}R_1(X,A;V),
$$
where $J_f$ is the closure of the Jacobian divisor on the domain of $f$.
\end{enumerate}
\end{prop}

\begin{proof}
View $V$ as a subspace of $H^0(X,A-F)$. On a big open subset
$U\subseteq X_{\rm reg}$, the corresponding linear system is
base-point free, defining a morphism $f|_U:U\to\PP^d$ with
$$
(A-F)|_U\sim(f|_U)^*H,
$$
where $H$ is a hyperplane divisor. Under the corresponding
identification of invertible sheaves, $V$ restricts to the
pullback of $H^0(\PP^d,H)$. Since removing the fixed part
does not affect generic invertibility of jet evaluation,
(1) follows from Proposition~\ref{prop-projective-space-jets}
and Lemma~\ref{lem-first-jets-functoriality}.

Assume that $f$ is dominant. Then the natural morphism
$\Sym^m V\to H^0(X,mA)$ is injective, since otherwise
the image of $f$ would be contained in a hypersurface
of $\PP^d$. Viewing $\Sym^m V$ as a subspace of
$H^0(X,m(A-F))$, its restriction to $U$ identifies
with the pullback of $H^0(\PP^d,mH)$.
Applying Proposition~\ref{prop-higher-jets-jacobian}
on $U$ and taking closures gives
$$
R_m(X,m(A-F);\Sym^m V)=c_{d,m}J_f.
$$
By \eqref{eq-jet-divisor-fixed-part}, we obtain
$$
R_m(X,mA;\Sym^m V)=c_{d,m}J_f+mr_{d,m}F.
$$
In particular, taking $m=1$ gives
$$
R_1(X,A;V)=J_f+(d+1)F.
$$
Thus (2) follows from the identity
$mr_{d,m}=(d+1)c_{d,m}$.
\end{proof}

\begin{rem}
Let $(X,B)$ be a projective klt pair of dimension $d$
and let $A$ be a $\Q$-Cartier integral Weil divisor with
$h^0(X,A)=d+1$. Then $(X,B),A$ is $1$-jet stable if and
only if the rational map defined by $|A|$ is dominant.

Suppose these equivalent conditions hold. If
$h^0(X,mA)=r_{d,m}$ for some integer $m\geq1$, then
$(X,B),mA$ is $m$-jet stable and
$$
R_m(X,mA)=c_{d,m}R_1(X,A).
$$
Moreover,
$$
D_m(X,B,mA)=c_{d,m}D_1(X,B,A).
$$
\end{rem}

\medskip
%%%%%%%%%%%%%%%%%

\subsection{K3 surfaces}
\label{subsec-k3-jets}

Let $X,A$ be a polarised K3 surface. Riemann--Roch and
Kodaira vanishing give
$$
h^0(X,A)=2+\frac{A^2}{2}.
$$
Thus a necessary condition for $m$-jet stability is
\begin{equation}\label{eq-k3-jet-degree}
A^2=m^2+3m-2.
\end{equation}

\begin{thm}[Jet stability of K3 surfaces]
\label{thm-k3-generic-jet-stability}
For each $m\geq1$ we have:
\begin{enumerate}
\item For every $m$-jet stable polarised K3 surface $X,A$, we have
$$
R_m(X,A)\in|r_{2,m}A|,\qquad R_m(X,A)^2=r_{2,m}^2A^2,
$$
and the jet divisor determines $A$ uniquely up to
linear equivalence.
\item The $m$-jet stable $X,A$ form a nonempty dense open
subset of the moduli space of primitively polarised K3
surfaces of degree $v_m:=m^2+3m-2$.
\end{enumerate}
\end{thm}

\begin{proof}
The first assertion follows from the determinant formula
in Remark~\ref{rem-absolute-jet-divisors}, the fact that
$K_X\sim0$, and Proposition~\ref{prop-jet-reconstruction}(3),
since $\Pic(X)$ is torsion-free.

Over $\C$, let $X,A$ be a very general primitively polarised
K3 surface of degree $v_m$. For a general closed point
$x\in X$, we have
$$
h^0(X,A)=\binom{m+2}{2}
=\dim_k\mathcal O_{X,x}/\mathfrak m_x^{m+1}.
$$
Applying Zahariuc's
interpolation theorem \cite[Theorem~1.1(1)]{Zahariuc2024}
to general $x\in X$ with multiplicity $m+1$ gives
$$
h^0(X,\mathcal O_X(A)\otimes\mathfrak m_x^{m+1})
=\max\left\{0,h^0(X,A)-\binom{m+2}{2}\right\}=0.
$$
Since the source and target of the fibre of the jet
evaluation morphism at $x$ have the same dimension,
this vanishing and Remark~\ref{rem-absolute-jet-divisors}
show that the fibre morphism is an isomorphism.
Thus $X,A$ is $m$-jet stable.

By Proposition~\ref{prop-cy-jet-moduli}(1), jet stability
is open. The moduli space is irreducible by
\cite[Chapter~6, Section~4]{Huybrechts-K3}.
Thus the jet-stable locus is nonempty, open and dense.
The assertion over any algebraically closed field of
characteristic zero follows by base change, since the
moduli stack and its jet-stable open substack are defined
over $\Q$, and nonemptiness and geometric irreducibility
can be checked after extension to $\C$.
\end{proof}

Write $M_{v_m}^{\rm jet}$ for the jet-stable open subset
of the moduli space of primitively polarised K3 surfaces
of degree $v_m$. By Proposition~\ref{prop-cy-jet-moduli},
the jet rule is reconstructible and induces a morphism,
injective on geometric points,
$$
\rho_m:M_{v_m}^{\rm jet}\to M_{\Xi'},
\qquad
\Xi'=(2,\Phi_1,\{r_{2,m}^2v_m\},r_{2,m}^2v_mt^2).
$$
Since the moduli stack of primitively polarised K3
surfaces is a smooth Deligne--Mumford stack
\cite[Chapter~5, Section~4]{Huybrechts-K3},
its coarse moduli space is normal.
Thus the normalisation of the reduced closure of the
image of $\rho_m$ gives a normal projective compactification
of $M_{v_m}^{\rm jet}$ by
Corollary~\ref{cor-cy-jet-compactifications}.

\medskip
\emph{Diagonal complete intersections.}
Let $X,A$ be a polarised K3 surface. If $A^2=2$,
then $h^0(X,A)=3$ and the linear system $|A|$ defines a double
cover of $\PP^2$, so $X,A$ is $1$-jet stable by
Corollary~\ref{cor-jets-projective-space-covers}.
In degree $A^2=8$ there are non-jet-stable examples even
among very ample primitive polarisations.

Choose six lines $\ell_i=0$ in $\PP^2$, with no three
concurrent, defining a linear embedding
$$
\iota:\PP^2\to\PP^5,\qquad
z\mapsto(\ell_0(z):\cdots:\ell_5(z)).
$$
Let
$$
\tau:\PP^5\to\PP^5,\qquad
(x_0:\cdots:x_5)\mapsto(x_0^2:\cdots:x_5^2),
$$
and put
$$
X=\tau^{-1}(\iota(\PP^2)),\qquad
C_i=X\cap(x_i=0).
$$
Let $A$ be the hyperplane divisor class on $X$.
Thus $X$ is the complete intersection of three diagonal
quadrics obtained from the linear relations among the
$\ell_i$.

\begin{prop}[Second jets of diagonal K3 surfaces]
\label{prop-diagonal-k3-jets}
With the notation above, the following hold:
\begin{enumerate}
\item $X$ is a smooth K3 surface and $A$ is a very ample
primitive polarisation with $A^2=8$.
\item The following are equivalent:
\begin{itemize}
\item $X,A$ is $2$-jet stable;
\item $X$ contains no line;
\item the six dual points $[\ell_i]\in(\PP^2)^\vee$
do not lie on a conic.
\end{itemize}
If these conditions fail, the generic rank of $j_A^2$
is five.
\item In the jet-stable case,
$$
R_2(X,A)=\sum_{i=0}^5C_i,
$$
which is a reduced divisor with simple normal crossings.
\end{enumerate}
\end{prop}

\begin{proof}
Choose a point of $\PP^2$ and a chart $\ell_j\neq0$
containing it. Over this chart the cover $X\to\PP^2$
is given by the equations
$$
t_i^2=\frac{\ell_i}{\ell_j},\qquad
t_i=\frac{x_i}{x_j},\quad i\neq j.
$$
Since no three lines are concurrent, up to \'etale
localisation the cover is given in local coordinates by
$$
(u,v)\mapsto(u,v),\quad
(u,v)\mapsto(u^2,v),\quad\text{or}\quad
(u,v)\mapsto(u^2,v^2),
$$
depending on whether zero, one or two lines pass through
the point. Thus $X$ is smooth and $\sum C_i$ is a reduced
divisor with simple normal crossings.

Since $X$ is a complete intersection of three quadrics
in $\PP^5$, adjunction and inductive cohomology vanishing
for complete intersections give
$$
K_X\sim0,\qquad H^0(X,\mathcal O_X)=k,\qquad
H^1(X,\mathcal O_X)=0.
$$
Thus $X$ is a K3 surface with $A^2=8$.
If $A$ were not primitive, then $A\sim nL$ for some
ample Cartier divisor $L$ and integer $n>1$.
Since $8=A^2=n^2L^2$, we have $n=2$ and $L^2=2$.
As noted above, $|L|$ defines a double cover
$f:X\to\PP^2$ with $L\sim f^*H$.
Since
$$
h^0(X,2L)=6=h^0(\PP^2,2H),
$$
every section of $2L$ is pulled back from $\PP^2$.
Thus the morphism defined by $|2L|$ factors through $f$,
contradicting the very ampleness of $A$.
This proves (1).

To prove (2), we first make an observation valid for any
smooth complete intersection of three quadrics in $\PP^5$.
Let $N$ be the three-dimensional vector space of
quadratic forms defining $X$, and let $\mathbb T_xX$
be the embedded tangent plane at a closed point $x\in X$.
Then
\begin{equation}\label{eq-quadric-tangent-plane-jets}
\dim_k\ker j_A^2(x)
=\dim_k\{Q\in N\mid Q|_{\mathbb T_xX}=0\}.
\end{equation}
Indeed, identifying $H^0(X,A)$ with the space of linear
forms on $\PP^5$, the kernel of $j_A^1(x)$ consists of
the linear forms vanishing on $\mathbb T_xX$.
Choose affine coordinates centred at $x$ and write each
$Q\in N$ in these coordinates as
$$
Q=h_Q+q_Q,
$$
where $h_Q,q_Q$ are homogeneous of degrees one and two,
respectively. By smoothness, the linear parts of a basis of $N$
are linearly independent and define the affine tangent
plane. Thus, after homogenising $h_Q$ and restricting
to $X$, the map
$$
N\to\ker j_A^1(x),\qquad Q\mapsto h_Q,
$$
is injective. Since $\mathbb T_xX$ has codimension three
in $\PP^5$, both spaces have dimension three, so the map
is an isomorphism.

Since $h_Q=-q_Q$ on $X$, the section represented by
$h_Q$ belongs to the kernel of $j_A^2(x)$ if and only
if the class of $q_Q$ in $\mathfrak m_x^2/\mathfrak m_x^3$
is zero. Under the natural isomorphism
$$
\mathfrak m_x^2/\mathfrak m_x^3
\simeq \Sym^2(\mathfrak m_x/\mathfrak m_x^2),
$$
this class corresponds to the restriction of $q_Q$
to the affine tangent plane.
Since $h_Q$ vanishes on this plane, the restriction
of $q_Q$ is zero if and only if $Q$ vanishes on
$\mathbb T_xX$. This proves
\eqref{eq-quadric-tangent-plane-jets}. 

Returning to the diagonal case, each $Q\in N$ is of
the form
$$
Q=\sum_{i=0}^5c_ix_i^2,\qquad
\sum_{i=0}^5c_i\ell_i=0.
$$
Choose a closed point $x=(a_0:\cdots:a_5)\in X$ outside
$\bigcup_i C_i$ and choose a representative $z\in k^3$
of its image in $\PP^2$ such that $a_i^2=\ell_i(z)$.
Differentiating the equations of $X$ shows that
$\mathbb T_xX$ is parametrised by
$$
x_i=\frac{\ell_i(w)}{a_i},
\qquad w\in k^3\setminus\{0\}.
$$
Thus $Q$ vanishes on $\mathbb T_xX$ if and only if
$$
\sum_{i=0}^5\frac{c_i}{a_i^2}\ell_i^2=0.
$$
Conversely, given a relation $\sum d_i\ell_i^2=0$,
polarising and evaluating at $z$ gives
$$
\sum_{i=0}^5d_i\ell_i(z)\ell_i=0.
$$
Hence putting $c_i=d_ia_i^2$ gives a quadratic form
in $N$ vanishing on $\mathbb T_xX$.
Therefore by \eqref{eq-quadric-tangent-plane-jets},
$$
\dim_k\ker j_A^2(x)
=6-\dim_k\langle\ell_0^2,\ldots,\ell_5^2\rangle.
$$

Writing the coefficients of the $\ell_i^2$ in a monomial
basis of quadratic forms, we see that they are linearly
dependent if and only if the six dual points $[\ell_i]$
lie on a conic. Such a conic is smooth since no three
of these points are collinear, and unique by B\'ezout's
theorem. Thus in this case the generic rank of $j_A^2$
is five.

We next relate this condition to the existence of lines
on $X$. Suppose that $X$ contains a line parametrised by
$$
x_i=p_is+q_it,\qquad 0\leq i\leq5.
$$
Since no point of $X$ has three vanishing coordinates,
there are at least three pairwise nonproportional nonzero
linear forms among the $p_is+q_it$. Their squares span
the space of binary quadratic forms.
Thus the image of the line under $\tau$ is a smooth
conic in $\iota(\PP^2)$. Choosing coordinates on $\PP^2$
so that this conic is parametrised by $(s^2:st:t^2)$,
we can write
$$
\ell_i=p_i^2z_0+2p_iq_iz_1+q_i^2z_2.
$$
In particular, the six dual points lie on a conic.

Conversely, if the six dual points lie on a conic,
then after choosing coordinates we can write the $\ell_i$
in the above form. But then
$$
(s:t)\mapsto(p_0s+q_0t:\cdots:p_5s+q_5t)
$$
parametrises a line contained in $X$. This proves (2).

Now assume that $X,A$ is $2$-jet stable and let
$x\in C_i$ be a general closed point of any component.
Since the defining quadrics are diagonal and $x_i=0$
at $x$, the embedded tangent plane $\mathbb T_xX$
contains the coordinate point $e_i$ corresponding to $x_i$.
Choose vector representatives $a,e_i,b$ forming a basis
of the vector space defining $\mathbb T_xX$, where $a$
represents $x$ and $b_i=0$.

For each $Q\in N$, the vector $a$ belongs to the radical
of the restriction of $Q$ to this vector space.
Moreover, since $Q$ is diagonal and $b_i=0$, we have
$$
Q(ra+se_i+tb)=s^2Q(e_i)+t^2Q(b).
$$
Thus the restrictions of the quadratic forms in $N$
to $\mathbb T_xX$ span a space of dimension at most two.
Since $\dim_k N=3$, some nonzero quadratic form in $N$
vanishes on $\mathbb T_xX$.
By \eqref{eq-quadric-tangent-plane-jets}, the second-jet
evaluation is not an isomorphism at $x$.
Since $i$ and the component were arbitrary, we get
$$
R_2(X,A)\geq\sum_{i=0}^5C_i.
$$
On the other hand,
$$
R_2(X,A)\sim6A\sim\sum_{i=0}^5C_i.
$$
Since $A$ is ample, equality holds, proving (3).
\end{proof}

\begin{exa}[Kummer surfaces]
\label{exa-kummer-non-jet-stable}
Choose pairwise distinct $\lambda_0,\ldots,\lambda_5\in k$
and consider the classical smooth degree-eight Kummer surfaces
$$
X=\left(\sum_{i=0}^5x_i^2
=\sum_{i=0}^5\lambda_i x_i^2
=\sum_{i=0}^5\lambda_i^2x_i^2=0\right)\subset\PP^5,
$$
with hyperplane divisor class $A$.
These surfaces contain $32$ lines; see
\cite[Section~2]{Edge-Kummer} and
\cite[Theorem~2.1]{Mezzetti-Kummer}.
Thus by Proposition~\ref{prop-diagonal-k3-jets},
$X,A$ is not $2$-jet stable and the generic rank
of $j_A^2$ is five.
\end{exa}

%%%%%%%%%%%%%%%%%

\subsection{Rational klt Calabi--Yau surfaces}
\label{subsec-rational-klt-cy-surfaces}

Let $L_1,\ldots,L_6\subset\PP^2$ be six distinct lines with no three
concurrent, and let
$$
\mu:Y\longrightarrow\PP^2
$$
be the blowup of their $15$ intersection points. Write $H$ for the
pullback of a general line, $E_{ij}$ for the exceptional curve over
$L_i\cap L_j$, and $C_i$ for the birational transform of $L_i$.
Then the $C_i$ are disjoint $(-4)$-curves and
$$
\sum_{i=1}^6C_i\sim6H-2\sum_{i<j}E_{ij}\sim-2K_Y.
$$

The divisor
$$
M:=5H-\sum_{i<j}E_{ij}
$$
is base-point free: the products of five of the six line equations
have no common zero after blowing up the intersection points.
Moreover,
$$
M^2=10,\qquad M\cdot C_i=0,
$$
and $M$ has positive intersection with every other irreducible curve:
indeed, $M\cdot E_{ij}=1$, while
$$
M\sim_{\Q}2H+\frac12\sum_iC_i
$$
has positive intersection with every curve other than the $C_i$ and
the $E_{ij}$. 

The Stein factorisation of the morphism defined by $|M|$
therefore gives a projective birational contraction
$$
f:Y\longrightarrow X
$$
whose exceptional curves are precisely the $C_i$.

The surface $X$ has six singularities $p_i:=f(C_i)$ of type
$\frac14(1,1)$. Moreover,
$$
K_Y+\frac12\sum_iC_i=f^*K_X.
$$
Pushing forward $2K_Y+\sum_iC_i\sim 0$ gives $2K_X\sim0$, so $X$ is
a klt Calabi--Yau surface. On the other hand, $X$ is rational.

Put
$$
A:=f_*H.
$$
Then $A$ is a $\Q$-Cartier integral Weil divisor. Since
$H\cdot C_i=1$, its pullback is
$$
f^*A=H+\frac14\sum_iC_i
\sim_{\Q} \frac12M.
$$
Since $f:Y\to X$ is defined by $|M|$, the divisor
$A$ is ample. The fractional coefficients in $f^*A$ show that $A$ is
non-Cartier at every singular point; in fact, its local Cartier index
is four. Moreover,
$$
A^2=(f^*A)^2=\frac52.
$$

Since $H$ is integral, we have
$\lfloor f^*A\rfloor=H$. Consequently,
$$
H^0(X,A)
=
H^0\bigl(Y,\lfloor f^*A\rfloor\bigr)
=
H^0(Y,H)
\simeq H^0(\PP^2,\mathcal O_{\PP^2}(1)).
$$
In particular, $h^0(X,A)=3$, and the rational map defined by $|A|$ is
$$
f_A:=\mu\circ f^{-1}:X\dashrightarrow\PP^2.
$$
This map is birational, so $X,A$ is $1$-jet stable by
Proposition~\ref{prop-first-jets-ramification}. Thus the reflexive
first-jet morphism
$$
j_A^{[1]}:
H^0(X,A)\otimes_k\mathcal O_X\longrightarrow P_X^{[1]}(A)
$$
is generically an isomorphism.

On $Y\setminus\bigcup_iC_i$, the morphism $f$ is an isomorphism onto
$X_{\mathrm{reg}}$, and the jet evaluation identifies with that of
$H=\mu^*\mathcal O_{\PP^2}(1)$. Since
$$
J_\mu=\sum_{i<j}E_{ij},
$$
the jet and Jacobian formula gives
$$
R:=R_1(X,A)=\sum_{i<j}f(E_{ij}).
$$
Hence $R$ is the reduced union of the $15$ distinguished rational
curves, with $f(E_{ij})$ joining $p_i$ and $p_j$. Its divisor class
and self-intersection are
$$
R\sim3A+K_X\sim_{\Q}3A,\qquad R^2=\frac{45}{2}.
$$

The jet divisor $R$ determines the polarisation $A$ uniquely. Indeed,
let $L$ be an integral Weil divisor on $X$ with $3L\sim0$.
Writing
$$
f^*L=L_Y+\sum_{i=1}^6 a_iC_i,
$$
where $L_Y$ is the birational transform of $L$, we have
$3a_i\in\Z$ since $3f^*L=f^*(3L)$ is integral.
On the other hand, intersecting with $C_i$ gives
$$
0=f^*L\cdot C_i=L_Y\cdot C_i-4a_i,
$$
so $4a_i\in\Z$. Thus $a_i\in\Z$ and $f^*L$ is integral.
Since $3f^*L\sim0$ and $\Pic(Y)$ is torsion-free, we get
$f^*L\sim0$, hence $L\sim0$ by pushing down to $X$.
Therefore ${\rm Cl}(X)[3]=0$, and the assertion follows
from Proposition~\ref{prop-jet-reconstruction}(3).

The jet divisor $R$ also recovers the six-line configuration geometrically.
Resolve the six singular points, take the birational transforms of
the $15$ components of $R$, and contract these disjoint $(-1)$-curves.
This recovers $\PP^2$ and the unordered configuration of the six lines
as the images of the $C_i$. Consequently, varying the lines modulo
projective equivalence and permutation gives a family of polarised
surfaces of dimension
$$
6\cdot2-\dim{\rm PGL}_3=4.
$$
This provides a four-dimensional family of rationally connected klt
Calabi--Yau surfaces with non-Cartier ample polarisations and explicit
canonical jet divisor, to which the reconstruction results of
Section~3 apply.

\subsection{Weighted Calabi--Yau hypersurfaces}
\label{subsec-weighted-cy-jet-examples}

The klt extension of the jet construction gives numerous examples
among weighted Calabi--Yau hypersurfaces, including examples where
the polarisation is not Cartier. Here we give a sample.

For a vector $\mathbf w=(w_0,\ldots,w_4)$ of positive integers, put
$$
\PP(\mathbf w):=\PP(w_0,\ldots,w_4),\qquad
e:=\sum_{i=0}^4w_i.
$$
Assume that $X=X_e\subset\PP(\mathbf w)$ is a well-formed
quasismooth hypersurface of degree $e$ and $A$ is the ample integral Weil
divisor class with $\mathcal O_X(A)\simeq\mathcal O_X(a)$,
where $a>0$ is an integer.
By weighted adjunction, $K_X\sim0$, and since $X$ has
quotient singularities, it is a klt Calabi--Yau threefold.
By the Hilbert series formula
\cite[Theorem 3.4.4]{Dolgachev-WPS}, we have
$$
h^0(X,A)=[t^a]\frac{1-t^e}{\prod_{i=0}^4(1-t^{w_i})}.
$$
Here $[t^a]$ denotes the coefficient of $t^a$ in the
formal power series expansion. Moreover, using the
quotient morphism $\PP^4\to\PP(w)$, we obtain
$$
A^3=\frac{ea^3}{w_0w_1w_2w_3w_4}.
$$

\begin{prop}[Higher-jet-stable weighted Calabi--Yau threefolds]
\label{prop-weighted-cy-jet-examples}
With the notation above, assume that $w_0=1$ and
$$
m\max\{w_1,w_2,w_3\}
\leq a<
\min\{(m+1)\min\{w_1,w_2,w_3\},w_4\}
$$
for some integer $m\geq1$.
Then $X,A$ is $m$-jet stable.

In particular, for each of the weight systems and choices of
$a,m$ marked with an asterisk in the table below, a nonempty
open subset of the family of degree-$e$ hypersurfaces consists
of $m$-jet-stable polarised klt Calabi--Yau threefolds.
\end{prop}

\begin{proof}
Since $a<w_4<e$, by \cite[Lemma 3.4.3]{Dolgachev-WPS},
a basis of $H^0(X,A)$ is given by the weighted monomials
$$
x_0^{a-w_1b_1-w_2b_2-w_3b_3}
x_1^{b_1}x_2^{b_2}x_3^{b_3},
$$
where the $b_i$ are nonnegative integers satisfying
$$
w_1b_1+w_2b_2+w_3b_3\leq a.
$$
By our assumptions, the latter inequality is equivalent to
$b_1+b_2+b_3\leq m$. In particular,
$$
h^0(X,A)=\binom{m+3}{3}.
$$

Since $w_0=1$, the chart $(x_0\neq0)$ of $\PP(w)$
is isomorphic to $\A^4$ with coordinates
$$
y_i=\frac{x_i}{x_0^{w_i}},\qquad i=1,\ldots,4.
$$
Trivialising $\mathcal O_X(A)$ by $x_0^a$, the above
basis consists precisely of the monomials in
$y_1,y_2,y_3$ of ordinary degree at most $m$.

The defining equation $f$ of $X$ necessarily involves $x_4$,
since otherwise, noting that $e>w_i$ for every $i$,
the affine cone over $X$ would be singular along the
$x_4$-axis, contradicting quasi-smoothness of $X$.
Thus the equation $f(1,y_1,y_2,y_3,y_4)=0$ defining
$X$ on this chart involves $y_4$, so the projection
$$
X\cap(x_0\neq0)\to\A^3,\qquad
(y_1,y_2,y_3,y_4)\mapsto(y_1,y_2,y_3)
$$
is generically finite and dominant, hence \'etale on a
nonempty open subset of its domain.

At any closed point $x$ of this subset, the functions
$y_i-y_i(x)$, $i=1,2,3$, form a regular system of local
parameters.
Consequently, the monomials in $y_1,y_2,y_3$ of degree
at most $m$ form a basis of
$\mathcal O_{X,x}/\mathfrak m_x^{m+1}$.
Thus $X,A$ is $m$-jet stable.

It remains to establish the existence of well-formed
quasismooth hypersurfaces for the indicated weight systems.
For rows $2,3,4,6$, each weight divides $e$, so we can take
the Fermat hypersurface defined by
$$
\sum_{i=0}^4x_i^{e/w_i}=0.
$$
For rows $10,12,13,19$, we can take
$$
\sum_{i=0}^3x_i^{e/w_i}+x_jx_4^2=0,
$$
where $j=1$ in the first three cases and $j=0$ in the last
case. For rows $20,23$, respectively, we can take the
hypersurfaces defined by
$$
x_0^{29}+x_0x_4^2+x_4x_3^3+x_1x_2^5+x_2x_1^6=0
$$
and
$$
x_0^{31}+x_0x_2^5+x_2x_1^5+x_1x_4^2+x_4x_3^3=0.
$$

In each case, direct differentiation shows that the
corresponding affine cone is smooth outside the origin.
Moreover, the ambient weighted projective space is well
formed, and the defining polynomial restricts nontrivially
to every coordinate plane whose three weights have a
common factor greater than one.
Thus the hypersurface is well formed.
By openness of well-formedness and quasismoothness,
the assertion follows from the first part of the proposition.
\end{proof}

We list below some weight systems and choices of $a,m$
for which
$$
h^0(X,A)=\binom{m+3}{3}.
$$
The cases marked with an asterisk are covered by
Proposition~\ref{prop-weighted-cy-jet-examples}.
For the remaining cases, AI-assisted computations indicate
that a general hypersurface is $m$-jet stable.
We include these as candidates for further examples, leaving
their rigorous verification to the reader.

\begin{center}
\small
\begin{tabular}{r|l|r|r|r|l}
No. & $\mathbf w$ & $e$ & $a$ & $m$ & $A^3$ \\
\hline
1 & $(1,2,2,3,4)$ & 12 & 5 & 2 & $125/4$ \\
$2^*$ & $(1,2,2,2,7)$ & 14 & 5 & 2 & $125/4$ \\
$3^*$ & $(1,1,1,1,4)$ & 8 & 2 & 2 & $16$ \\
$4^*$ & $(1,3,4,4,12)$ & 24 & 8 & 2 & $64/3$ \\
5 & $(2,3,5,5,15)$ & 30 & 19 & 3 & $6859/75$ \\
$6^*$ & $(1,6,7,7,21)$ & 42 & 14 & 2 & $56/3$ \\
7 & $(1,12,12,15,20)$ & 60 & 28 & 2 & $1372/45$ \\
8 & $(1,10,10,14,35)$ & 70 & 48 & 4 & $27648/175$ \\
9 & $(2,5,14,14,35)$ & 70 & 33 & 2 & $35937/980$ \\
$10^*$ & $(1,2,2,2,5)$ & 12 & 4 & 2 & $96/5$ \\
11 & $(2,5,12,12,29)$ & 60 & 24 & 2 & $576/29$ \\
$12^*$ & $(1,10,12,12,25)$ & 60 & 24 & 2 & $576/25$ \\
$13^*$ & $(1,5,7,7,15)$ & 35 & 14 & 2 & $392/15$ \\
14 & $(1,4,4,6,9)$ & 24 & 10 & 2 & $250/9$ \\
15 & $(1,8,8,10,13)$ & 40 & 18 & 2 & $729/26$ \\
16 & $(1,20,24,30,45)$ & 120 & 54 & 2 & $729/25$ \\
17 & $(3,4,9,9,11)$ & 36 & 21 & 2 & $343/11$ \\
18 & $(1,6,6,10,13)$ & 36 & 16 & 2 & $2048/65$ \\
$19^*$ & $(1,5,5,7,17)$ & 35 & 14 & 2 & $2744/85$ \\
$20^*$ & $(1,4,5,5,14)$ & 29 & 10 & 2 & $145/7$ \\
21 & $(2,5,8,10,23)$ & 48 & 20 & 2 & $480/23$ \\
22 & $(2,3,8,8,19)$ & 40 & 16 & 2 & $1280/57$ \\
$23^*$ & $(1,5,6,6,13)$ & 31 & 12 & 2 & $1488/65$ \\
\end{tabular}
\end{center}

\subsection{Enriques surfaces}
\label{subsec-enriques-jets}

Assume that $X$ is an Enriques surface and $A$ is an ample
Fano polarisation, that is, an ample Cartier divisor class
with $A^2=10$ and $A\cdot E\geq3$ for every nonzero
nef effective divisor $E$ with $E^2=0$.
The linear system $|A|$ embeds $X$ into $\PP^5$
as a surface of degree ten
(see \cite[Section 2.3]{Dolgachev-Markushevich}).
Riemann--Roch and vanishing give
$$
h^0(X,A)=6=r_{2,2},\qquad h^0(X,2A)=21=r_{2,5}.
$$
Thus both $X,A$ and $X,2A$ satisfy the numerical conditions for
$2$-jet and $5$-jet stability, respectively. We verify both conditions
for general Fano-polarised Enriques surfaces.

\begin{thm}[Higher jets on Enriques surfaces]
\label{thm-enriques-fano-higher-jets}
Let $X,A$ be a general Fano-polarised Enriques surface of degree ten.
Then $X,2A$ is $5$-jet stable. Consequently, $X,A$ is $2$-jet stable.
The corresponding jet divisors satisfy
$$
R_2(X,A)\in|6A|,\qquad R_5(X,2A)\in|42A+K_X|.
$$
Moreover, $R_5(X,2A)$ uniquely determines the divisor class $2A$.
\end{thm}

\begin{proof}
We use the classical Cayley Fano model of an Enriques
surface; see \cite[Sections 4.2 and 4.4]{Dolgachev-Markushevich}.
Let $V$ be a vector space of dimension four and let
$$
\PP(\Sym^2 V)\simeq\PP^9
$$
be the projective space of quadratic forms on $V$, and
$$
\Sigma_2\subset\PP(\Sym^2 V)
$$
be the variety of quadratic forms of rank at most two,
or equivalently, products of two (possibly equal)
linear forms. The multiplication morphism
$$
\pi:\PP(V)\times\PP(V)\to\Sigma_2,\qquad
([\ell_1],[\ell_2])\mapsto[\ell_1\ell_2]
$$
identifies $\Sigma_2$ with the quotient of the product
by the involution interchanging the two factors.
The singular locus of $\Sigma_2$ is precisely the
subvariety $\Sigma_1\subset\Sigma_2$ parametrising
quadratic forms of rank one, that is, squares of nonzero
linear forms. Since $\Sigma_1$ is the image of the
diagonal $\PP(V)$, it has dimension three.

A general linear subspace $\PP^5\subset\PP^9$ intersects
$\Sigma_2$ in a smooth surface
$$
X=\Sigma_2\cap\PP^5
$$
disjoint from $\Sigma_1$.
The inverse image of $X$ under $\pi$
is a smooth complete intersection of four divisors of
bidegree $(1,1)$ in $\PP^3\times\PP^3$, hence a K3 surface.
The involution interchanging the two factors acts freely
on this K3 surface, and its quotient is $X$.
Thus $X$ is an Enriques surface, and its hyperplane class
$A$ satisfies $A^2=10$.
Moreover, $A$ is a Fano polarisation by
\cite[Section~4.4]{Dolgachev-Markushevich}.

Since $h^0(X,2A)=21$, to establish $5$-jet stability of
$X,2A$ it is enough to show that the composite map
$$
H^0(\PP^5,\mathcal O_{\PP^5}(2))
\to H^0(X,2A)
\to \mathcal O_X(2A)_x/
\mathfrak m_x^6\mathcal O_X(2A)_x
$$
is an isomorphism at some closed point $x\in X$.

We first carry out the local calculation on a particular
linear section of $\Sigma_2$. Consider the linear subspace
$\Lambda_0\simeq\PP^5$ of $\PP^9$ parametrising quadratic
forms represented by the symmetric matrix
$$
M=
\begin{pmatrix}
x_0-x_2&0&-x_1+x_4&x_5\\
0&x_0&-x_1-x_2-x_4&x_2-x_3\\
-x_1+x_4&-x_1-x_2-x_4&x_3&x_4\\
x_5&x_2-x_3&x_4&x_5
\end{pmatrix},
$$
where $(x_0:\cdots:x_5)$ are homogeneous coordinates
on $\Lambda_0$. Put
$$
X_0:=\Sigma_2\cap\Lambda_0.
$$
Thus $X_0$ is defined inside $\Lambda_0$ by the condition
$\rk M\leq2$.

At $p=(1:0:\cdots:0)$, the matrix $M$ has rank two, so
$p\in X_0$. On the affine chart $x_0=1$, put
$$
(x_1,x_2,x_3,x_4,x_5)=(s,t,u,v,w).
$$
Writing $M$ in block form
$$
M=
\begin{pmatrix}
P&N\\
N^t&Q
\end{pmatrix},
$$
we have
$$
P=
\begin{pmatrix}
1-t&0\\
0&1
\end{pmatrix},
\qquad
N=
\begin{pmatrix}
v-s&w\\
-s-t-v&t-u
\end{pmatrix},
\qquad
Q=
\begin{pmatrix}
u&v\\
v&w
\end{pmatrix}.
$$
Since $P$ is invertible near $p$, elementary block matrix
operations give
$$
\rk M=2+\rk(Q-N^tP^{-1}N).
$$
Thus the condition $\rk M\leq2$ defining $X_0$ near $p$
is equivalent to
$$
Q=N^tP^{-1}N,
$$
or explicitly,
$$
\begin{aligned}
u&=\frac{(v-s)^2}{1-t}+(s+t+v)^2,\\
v&=\frac{(v-s)w}{1-t}-(s+t+v)(t-u),\\
w&=\frac{w^2}{1-t}+(t-u)^2.
\end{aligned}
$$
From these we can see that the linear parts of the three defining equations of $X_0$
are $u,v,w$. Hence $X_0$ is smooth at $p$ of dimension two. Moreover, $u,v,w\in \mathfrak m_p^2$, so $s,t$ are local parameters at $p$.

The above equations determine unique power series
$u,v,w\in(s,t)^2k[[s,t]]$. We calculate these series
modulo $(s,t)^6$ by successively determining their
homogeneous terms of degrees two to five, using
$$
(1-t)^{-1}\equiv 1+t+t^2+t^3+t^4+t^5
\mod (s,t)^6.
$$

Trivialising $\mathcal O_{X_0}(2)$ by $x_0^2$, the
restrictions of the standard basis of
$H^0(\Lambda_0,\mathcal O_{\Lambda_0}(2))$
are represented by the $21$ products $x_ix_j$,
$0\leq i\leq j\leq5$, where
$$
(x_0,x_1,x_2,x_3,x_4,x_5)=(1,s,t,u,v,w).
$$
Substituting the truncated power series for $u,v,w$,
we express each product $x_ix_j$, $0\leq i\leq j\leq5$,
as a polynomial in $s,t$ modulo $(s,t)^6$.
Let $J$ be the $21\times21$ matrix representing the map
$$
H^0(\Lambda_0,\mathcal O_{\Lambda_0}(2))
\longrightarrow k[[s,t]]/(s,t)^6
$$
with respect to the basis consisting of the products
$x_ix_j$ in the source and the basis consisting of the
monomials $s^\alpha t^\beta$, $\alpha+\beta\leq5$,
in the target.
Thus the entry of $J$ in row $(\alpha,\beta)$ and column
$(i,j)$ is the coefficient of $s^\alpha t^\beta$ in the
resulting expansion of $x_ix_j$.

Direct computer calculation gives
$$
\det J\neq0.
$$
Thus the composite map
$$
H^0(\Lambda_0,\mathcal O_{\Lambda_0}(2))
\to H^0(X_0,\mathcal O_{X_0}(2))
\to \mathcal O_{X_0}(2)_p/
\mathfrak m_p^6\mathcal O_{X_0}(2)_p
$$
is an isomorphism.

We now pass from $X_0$ to a general linear section of
$\Sigma_2$. Consider the incidence variety parametrising
pairs $(q,\Lambda)$ where $q\in\Sigma_2\setminus\Sigma_1$
and $\Lambda\simeq\PP^5$ is a linear subspace of $\PP^9$
containing $q$. This incidence variety is irreducible,
being a Grassmannian bundle over $\Sigma_2\setminus\Sigma_1$.
The conditions that $\Sigma_2\cap\Lambda$ be smooth
of dimension two at $q$ and that the restrictions of
the sections of $\mathcal O_\Lambda(2)$ have linearly
independent fifth jets at $q$ are open conditions.
By the above calculation, these conditions hold at
$(p,\Lambda_0)$.

On the other hand, for general $\Lambda$, the linear
section $X=\Sigma_2\cap\Lambda$ is a smooth Enriques
surface whose hyperplane class $A$ is a Fano polarisation.
By irreducibility of the incidence variety, we deduce
that there exists such a surface $X$ for which the
fifth-jet evaluation of $2A$ is an isomorphism at some
closed point. Thus $X,2A$ is $5$-jet stable.

Since jet stability is open in families and the Hilbert
scheme of Fano-polarised Enriques surfaces is irreducible
by \cite[Proposition~3.5]{Dolgachev-Markushevich},
a general Fano-polarised Enriques surface $X,A$ has the
property that $X,2A$ is $5$-jet stable.
The assertion over an arbitrary algebraically closed
field of characteristic zero follows by spreading out
from $\C$.

If a nonzero section of $A$ vanished to order at least
three at a general point of $X$, its square would give
a nonzero section of $2A$ vanishing to order at least
six, contradicting the $5$-jet stability of $X,2A$.
Since $h^0(X,A)=6=r_{2,2}$, we deduce that $X,A$ is
$2$-jet stable.

Finally, since $2K_X\sim0$, the determinant formula gives
$$
R_2(X,A)\sim 6A+4K_X\sim6A
$$
and
$$
R_5(X,2A)\sim42A+35K_X\sim42A+K_X.
$$
Moreover, the torsion subgroup of $\Pic(X)$ is generated
by $K_X$ and has order two. Thus $\Pic(X)[21]=0$,
so $R_5(X,2A)$ uniquely determines the divisor class
$2A$ by Proposition~5.15.
\end{proof}

\medskip
\emph{The associated moduli morphism.}
Consider the moduli functor of Enriques surfaces $X,A$
polarised by ample Cartier classes $A$.
Since $A$ is a Fano polarisation if and only if $A^2=10$
and $A$ is very ample, the condition of being a Fano
polarisation is open in families.
We denote the corresponding open subfunctor by
$\mathfrak E_F$.
By \cite[Propositions~3.4--3.5]{Dolgachev-Markushevich},
the coarse moduli space $M_F$ of $\mathfrak E_F$
is a separated algebraic space given as the quotient
of a smooth irreducible variety of dimension $45$
by $\operatorname{PGL}(6)$ acting with finite stabilisers.
In particular, $M_F$ is normal, irreducible, of finite
type and of dimension ten.

Let $\mathfrak E_F^{\rm jet}$ be the open subfunctor
of $\mathfrak E_F$ consisting of $2$-jet stable families,
and let $M_F^{\rm jet}$ be the corresponding open subset
of $M_F$.
By Theorem~\ref{thm-enriques-fano-higher-jets},
this locus is nonempty.

\begin{cor}[The second-jet Enriques moduli morphism]
\label{cor-enriques-second-jet-moduli}
Put
$$
\Xi_2':=\left(2,\Phi_1,\{360\},360t^2\right).
$$
Then the following hold:
\begin{enumerate}
\item The assignment
$$
X,A\longmapsto X,R_2(X,A)
$$
defines a functorial divisor rule on
$\mathfrak E_F^{\rm jet}$, and hence a morphism
$$
\rho_2:M_F^{\rm jet}\longrightarrow M_{\Xi_2'}
$$
to the projective moduli space of stable minimal models.

\item The morphism $\rho_2$ is quasi-finite and its
geometric fibres contain at most two points.

\item The normalisation of the reduced image closure
$$
\overline{\rho_2(M_F^{\rm jet})}_{\rm red}
$$
in the function field of $M_F^{\rm jet}$ is a normal
projective compactification of $M_F^{\rm jet}$.
\end{enumerate}
\end{cor}

\begin{proof}
By Remark~\ref{rem-absolute-jet-divisors}, since $A^2=10$ and $2K_X\sim0$, we have
$$
R_2(X,A)\sim6A+4K_X\sim6A,
\qquad
R_2(X,A)^2=360.
$$
Thus Proposition~\ref{prop-cy-jet-moduli} gives the
functorial divisor rule with target numerical data
$\Xi_2'$ and the induced quasi-finite moduli morphism
$\rho_2$.

Suppose that $A'$ is another Fano polarisation on $X$
such that $X,A'$ is $2$-jet stable and
$$
R_2(X,A')=R_2(X,A).
$$
By the linear equivalence formula above, we have
$$
6(A'-A)\sim0.
$$
Since the torsion subgroup of $\Pic(X)$ is generated
by $K_X$ and has order two, either
$$
A'\sim A\qquad\text{or}\qquad A'\sim A+K_X.
$$
Thus the geometric fibres of $\rho_2$ contain at most
two points, proving (2).

Since $M_F^{\rm jet}$ is normal, separated and of
finite type, the last assertion follows from Corollary \ref{cor-jet-compactifications}.
\end{proof}

Similarly, on the nonempty open locus where $X,2A$
is $5$-jet stable, the assignment
$X,A\mapsto X,R_5(X,2A)$ gives a quasi-finite moduli
morphism and an associated normal projective
compactification, with the additional property that
the doubled polarisation $2A$ is uniquely determined
by the jet divisor.

\subsection{Abelian surfaces}
\label{subsec-abelian-jets}

Let $X,A$ be an abelian variety polarised by an ample
Cartier divisor class. When $h^0(X,A)=1$, the unique
effective divisor in $|A|$ is the theta divisor
associated to $A$. In this case we already have a
canonically determined divisor which we can use to
compactify moduli spaces.

We now consider higher-jet constructions on abelian
surfaces. Let $X,A$ be a polarised abelian surface.
Since $K_X\sim0$, Riemann--Roch and vanishing give
$$
h^0(X,A)=\frac{A^2}{2}.
$$
Thus a necessary condition for $m$-jet stability is
$$
A^2=2r_{2,m}=(m+1)(m+2).
$$

Recall that for an abelian variety $X$ and an ample
invertible sheaf $\mathcal L$ on $X$, the polarisation
isogeny
$$
\lambda_{\mathcal L}:X\longrightarrow\Pic^0(X),
\qquad
x\longmapsto t_x^*\mathcal L\otimes\mathcal L^{-1},
$$
where $t_x$ denotes translation by $x$, is a finite
\'etale surjective morphism (see \cite{Milne-AV}).
In particular, two numerically equivalent ample
Cartier divisor classes on $X$ differ by a translation.

For a positive even integer $v$, let $\mathfrak A_v$
be the moduli functor of abelian surfaces $X,A$
polarised by ample Cartier divisor classes $A$ which
are primitive in the N\'eron--Severi group and satisfy
$A^2=v$.
Primitivity of the polarisation is locally constant
in families, as follows from the Kummer sequence
(see \cite[Section~16, p.~133]{Milne-AV})
and smooth proper base change.
Thus, by \cite[Theorem~1.13 and the subsequent discussion]
{Viehweg-Moduli}, $\mathfrak A_v$ admits a
quasi-projective coarse moduli space $M_v$.

\begin{thm}[Jet stability of general abelian surfaces]
\label{thm-abelian-surface-jet-stability}
Fix $m\geq1$ and put $v=2r_{2,m}$.
The $m$-jet stable objects form a nonempty dense open
subset of $M_v$.
For every such $m$-jet stable surface $X,A$,
$$
R_m(X,A)\in|r_{2,m}A|,
\qquad
R_m(X,A)^2=2r_{2,m}^3.
$$
\end{thm}

\begin{proof}
We have
$$
h^0(X,A)=\frac{A^2}{2}=r_{2,m}.
$$
Over $\C$, Zahariuc's interpolation theorem
\cite[Theorem~1.1(2)]{Zahariuc2024} implies that for
a very general primitively polarised abelian surface
$X,A$ of degree $2r_{2,m}$ and a general point $x\in X$,
$$
H^0(X,\mathcal O_X(A)\otimes\mathfrak m_x^{m+1})=0.
$$
Since the source and target of the $m$-jet evaluation
at $x$ both have dimension $r_{2,m}$, the map is an
isomorphism.
By Proposition~\ref{prop-cy-jet-moduli}, the $m$-jet
stable locus is open.
Since $M_v$ is irreducible, this nonempty open locus
is dense.
As in the K3 case, the statement extends to
algebraically closed fields of characteristic zero
by base change.

Finally, since $K_X\sim0$, the determinant formula
gives
$$
R_m(X,A)\sim r_{2,m}A,
\qquad
R_m(X,A)^2=r_{2,m}^2A^2=2r_{2,m}^3.
$$
\end{proof}

Fix $m\geq1$ and put $v=2r_{2,m}$.
Let $\mathfrak A_v^{\rm jet}$ be the open subfunctor
of $\mathfrak A_v$ consisting of $m$-jet stable
families, and let $M_v^{\rm jet}$ be the corresponding
open subset of $M_v$.
By Theorem~\ref{thm-abelian-surface-jet-stability},
this locus is nonempty.

\begin{cor}[Abelian-surface jet moduli morphisms]
\label{cor-abelian-surface-jet-moduli}
Put
$$
\Xi_m':=\left(2,\Phi_1,\{2r_{2,m}^3\},
2r_{2,m}^3t^2\right).
$$
Then:
\begin{enumerate}
\item The jet rule induces a quasi-finite morphism,
injective on geometric points,
$$
\rho_m:M_v^{\rm jet}\longrightarrow M_{\Xi_m'}.
$$

\item The normalisation of the reduced closure of
its image in $M_{\Xi_m'}$ is a normal projective
compactification of $M_v^{\rm jet}$.
\end{enumerate}
\end{cor}

\begin{proof}
Since $K_X\sim0$ and $R_m(X,A)^2=2r_{2,m}^3$,
Proposition~\ref{prop-cy-jet-moduli} gives the
functorial divisor rule with target numerical data
$\Xi_m'$ and the induced quasi-finite moduli morphism
$\rho_m$.

Suppose that two geometric points have the same image
under $\rho_m$. After identifying the underlying
abelian surfaces via an isomorphism of the associated
stable minimal models, we obtain two polarisation
classes $A,A'$ on $X$ satisfying
$$
R_m(X,A)=R_m(X,A').
$$
Then
$$
r_{2,m}(A'-A)\sim0.
$$
In particular, $A$ and $A'$ are numerically equivalent.
Thus, by surjectivity of the polarisation isogeny
associated to $\mathcal L:=\mathcal O_X(A)$, there is
some $x\in X$ such that
$$
\mathcal O_X(A')\simeq t_x^*\mathcal L.
$$
Hence $X,A$ and $X,A'$ are isomorphic as polarised
varieties. This proves (1).

Finally, since $M_v^{\rm jet}$ is normal, separated
and of finite type, (2) follows from
Corollary~\ref{cor-jet-compactifications}.
\end{proof}

\subsection{Hyperk\"ahler varieties}
\label{subsec-hyperkahler-jets}

We use hyperk\"ahler terminology and cohomological results
via complex models, after descent to finitely generated
subfields. The algebraic assertions below extend to
arbitrary algebraically closed fields of characteristic zero
by base change.

Let $X$ be a projective irreducible holomorphic symplectic
variety of dimension $2n$, and let $A$ be an ample Cartier
divisor. Write $q_X$ for the Beauville--Bogomolov quadratic
form and $\operatorname{RR}_X\in\Q[t]$ for the Riemann--Roch
polynomial of $X$, characterised by
$$
\chi(X,L)=\operatorname{RR}_X(q_X(L))
$$
for every line bundle $L$ on $X$; see
\cite[Section 2]{RiosOrtiz2024}.
Since $K_X\sim 0$, Kodaira vanishing gives
$$
h^0(X,A)=\chi(X,A)=\operatorname{RR}_X(q_X(A)).
$$
Thus a necessary condition for $m$-jet stability is
\begin{equation}\label{eq-hk-jet-square}
\operatorname{RR}_X(q_X(A))=\binom{2n+m}{2n}.
\end{equation}
For varieties of $K3^{[n]}$-type, the Riemann--Roch polynomial is
$$
\operatorname{RR}_{K3^{[n]}}(t)=\binom{t/2+n+1}{n};
$$
see \cite[Example 2.4]{RiosOrtiz2024}.
In particular, for every $n\geq2$, the numerical data
$$
m=n,\qquad q_X(A)=4n-2
$$
satisfy \eqref{eq-hk-jet-square}, since both sides equal
$\binom{3n}{n}$. The case $n=2$, corresponding to $m=2$
and $q_X(A)=6$, is realised by Pl\"ucker-polarised Fano
varieties of lines on smooth cubic fourfolds. We show below
that these are $2$-jet stable for general cubic fourfolds.

\begin{thm}[Second jets on Fano varieties of lines]
\label{thm-cubic-fourfold-fano-jets}
Let $Y\subset\PP^5$ be a general smooth cubic fourfold, let
$$
X=F(Y)\subset G(2,6)\subset\PP^{14}
$$
be its Fano variety of lines, and let $A$ be the Pl\"ucker
polarisation. Then $X,A$ is $2$-jet stable. More precisely,
$$
q_X(A)=6,\qquad h^0(X,A)=15=r_{4,2},
$$
and the jet divisor is the second osculating degeneracy divisor,
$$
R_2(X,A)=D_{\det\mathrm{II}}\in|15A|,
$$
where
$$
\mathrm{II}_x:\Sym^2T_{X,x}\longrightarrow N_{X/\PP^{14},x}
$$
is the second fundamental form and
$D_{\det\mathrm{II}}$ is its determinant divisor. Moreover,
$$
A^4=108,\qquad R_2(X,A)^4=5\,467\,500.
$$
\end{thm}

\begin{proof}
By Beauville--Donagi \cite{BeauvilleDonagi1985},
$X=F(Y)$ is a hyperk\"ahler fourfold of $K3^{[2]}$-type.
To calculate $q_X(A)$, we may by deformation invariance
assume that $Y$ is a general Pfaffian cubic fourfold.
In this case $X\simeq S^{[2]}$ for a polarised K3 surface
$S,H$ of degree $14$, and the Pl\"ucker class corresponds
to $2H-5\delta$, where we also denote by $H$ the induced
class on $S^{[2]}$ and $2\delta$ is the exceptional divisor
of the Hilbert--Chow morphism (see
\cite[Proposition 5 and the proof of Proposition 6]
{BeauvilleDonagi1985}). Thus
$$
q_X(A)=4H^2-2\cdot 5^2=56-50=6.
$$
The $K3^{[2]}$ Riemann--Roch formula therefore gives
$$
h^0(X,A)=\binom{6}{2}=15=\binom{6}{4}=r_{4,2}.
$$
It remains to show that the second-jet evaluation is
generically an isomorphism. By openness, it suffices to
exhibit one smooth cubic fourfold and one point of its
Fano variety at which this holds.

Choose coordinates $z_0,\ldots,z_5$ on $\PP^5$, and consider
$$
\begin{aligned}
F={}&z_0^2z_2+z_0z_1z_3+z_1^2z_4
  +z_0z_4z_5+z_1z_5^2+G(z_2,z_3,z_4,z_5),
\end{aligned}
$$
where $G$ is a general cubic. The hypersurface $Y=(F=0)$
contains
$$
L=(z_2=z_3=z_4=z_5=0).
$$
It is smooth along $L$: the derivatives of $F$ with respect
to $z_2,z_3,z_4$ restrict to $z_0^2,z_0z_1,z_1^2$, which
do not vanish simultaneously there.
The linear system spanned by $F-G$ and the cubics in
$z_2,\ldots,z_5$ has base locus $L$. Thus by Bertini,
$Y$ is also smooth away from $L$ for general $G$.

We compute the second jets on $X=F(Y)$ at $[L]$.
Let $e_0,\ldots,e_5$ be the standard basis of $k^6$
corresponding to the coordinates $z_0,\ldots,z_5$.
Thus $L$ corresponds to the two-dimensional subspace
spanned by $e_0,e_1$.
On the standard affine chart of $G(2,6)$ containing $[L]$,
a line corresponds to the subspace spanned by
$$
e_0+\sum_{i=2}^5u_i e_i,
\qquad
e_1+\sum_{i=2}^5v_i e_i,
$$
where $u_2,\ldots,u_5,v_2,\ldots,v_5$ are affine
coordinates and $[L]$ corresponds to the origin.
The corresponding line in $\PP^5$ is parametrised by
$$
(s:t)\mapsto
(s:t:su_2+tv_2:\cdots:su_5+tv_5).
$$
Substituting this parametrisation into $F$ and setting
the coefficients of $s^3,s^2t,st^2,t^3$ equal to zero
gives four equations defining $X$ on this affine chart:
$$
\begin{aligned}
f_0&=u_2+u_4u_5+g_0=0,\\
f_1&=v_2+u_3+u_4v_5+v_4u_5+u_5^2+g_1=0,\\
f_2&=v_3+u_4+v_4v_5+2u_5v_5+g_2=0,\\
f_3&=v_4+v_5^2+g_3=0
\end{aligned}
$$
where the $g_i$ are homogeneous cubic polynomials
in the variables $u_j,v_j$.
The linear parts of these equations are
$$
u_2,\qquad v_2+u_3,\qquad v_3+u_4,\qquad v_4.
$$
Since these are linearly independent, $X$ is smooth
of dimension four at $[L]$. Moreover,
$$
a=u_3,\qquad b=u_4,\qquad c=u_5,\qquad d=v_5
$$
form a regular system of parameters at $[L]$.

Let $\mathfrak m=(a,b,c,d)$ be the maximal ideal of
$\mathcal O_{X,[L]}$.
The cubic polynomials $g_i$ belong to $\mathfrak m^3$.
Solving the four equations modulo $\mathfrak m^3$ gives
$$
\begin{aligned}
u_2&=-bc, &v_2&=-a-bd-c^2,\\
v_3&=-b-2cd, &v_4&=-d^2.
\end{aligned}
$$

On the Grassmannian chart under consideration, trivialising
the Pl\"ucker line bundle by the section $p_{01}$, the
Pl\"ucker coordinates are
$$
p_{01}=1,\qquad
p_{0i}=v_i,\qquad p_{1i}=-u_i
\quad(2\leq i\leq5),
$$
and
$$
p_{ij}=u_iv_j-u_jv_i
\quad(2\leq i<j\leq5).
$$
Their expansions modulo $\mathfrak m^3$ are
$$
\begin{array}{lll}
p_{01}=1, & p_{02}=-a-bd-c^2, & p_{03}=-b-2cd,\\
p_{04}=-d^2, & p_{05}=d, & p_{12}=bc,\\
p_{13}=-a, & p_{14}=-b, & p_{15}=-c,\\
p_{23}=a^2, & p_{24}=ab, & p_{25}=ac,\\
p_{34}=b^2, & p_{35}=ad+bc, & p_{45}=bd.
\end{array}
$$
A quick check shows that these $15$ expressions span
$\mathcal O_{X,[L]}/\mathfrak m^3$, with monomial basis
$$
1,a,b,c,d,a^2,ab,ac,ad,b^2,bc,bd,c^2,cd,d^2.
$$
Hence their second jets are linearly independent.
Since $h^0(X,A)=15$, the complete second-jet evaluation
is an isomorphism at $[L]$, hence generically an
isomorphism. Thus $X,A$ is $2$-jet stable.

The relative Fano scheme of lines over the parameter space
of smooth cubic fourfolds is a smooth projective family:
it is the zero scheme of a section of a rank-four vector
bundle on the relative Grassmannian, with smooth fibres
of codimension four.
By Proposition~\ref{prop-cy-jet-moduli},
$2$-jet stability is open in this family equipped with
the relative Pl\"ucker polarisation. Since the parameter
space is irreducible, we deduce that $X,A$ is $2$-jet stable
for general smooth cubic fourfolds.

The above computation also shows that the fifteen Pl\"ucker
sections form a basis of $H^0(X,A)$ for the exhibited example.
Since $h^0(X,A)=15$ throughout the family, by cohomology and
base change this remains true for general $Y$.

Put $P=\PP^{14}$ and $\mathcal L=\mathcal O_X(A)$.
Since the embedding is given by the complete linear system
$|A|$, the restriction of the Euler sequence to $X$
and the first principal-parts exact sequence give a
commutative diagram with exact rows
$$
\begin{array}{ccccccccc}
0&\to&\Omega_P^1|_X\otimes\mathcal L
&\to&H^0(X,A)\otimes_k\mathcal O_X
&\to&\mathcal L&\to&0\\
&&\downarrow&&\downarrow{j_A^1}
&&\downarrow{\mathrm{id}}\\
0&\to&\Omega_X^1\otimes\mathcal L
&\to&P_X^1(A)
&\to&\mathcal L&\to&0.
\end{array}
$$
By the conormal sequence and the snake lemma, $j_A^1$
is surjective and
$$
\ker j_A^1\simeq N_{X/P}^\vee\otimes\mathcal L.
$$
Thus the second-jet evaluation induces a commutative
diagram with exact rows
$$
\begin{array}{ccccccccc}
0&\to&N_{X/P}^\vee\otimes\mathcal L
&\to&H^0(X,A)\otimes_k\mathcal O_X
&\to&P_X^1(A)&\to&0\\
&&\downarrow{\psi}
&&\downarrow{j_A^2}
&&\downarrow{\mathrm{id}}\\
0&\to&\Sym^2\Omega_X^1\otimes\mathcal L
&\to&P_X^2(A)
&\to&P_X^1(A)&\to&0.
\end{array}
$$
At a closed point $x\in X$, the morphism $\psi_x$ sends
a hyperplane section containing the embedded tangent
space at $x$ to its quadratic term at $x$, that is,
its class in
$$
\mathfrak m_x^2/\mathfrak m_x^3
\simeq\Sym^2(\mathfrak m_x/\mathfrak m_x^2)
\simeq\Sym^2 T_{X,x}^\vee
$$
after trivialising $\mathcal L$ near $x$.
Thus $\psi$ is the dual of the second fundamental form
$$
\mathrm{II}:\Sym^2T_X\to N_{X/P}
$$
tensored by $\mathcal L$, up to a nonzero scalar
depending on the normalisation of $\mathrm{II}$.
Both bundles in the latter morphism have rank ten.
Locally splitting the exact sequences in the diagram
and taking determinants, we obtain
$$
R_2(X,A)=\operatorname{div}(\det\psi)
=\operatorname{div}(\det\mathrm{II}).
$$

The determinant formula gives $R_2(X,A)\sim15A$. Finally,
Fujiki's relation for $K3^{[2]}$-type
(see \cite[Section 2]{RiosOrtiz2024}) gives
$$
A^4=3q_X(A)^2=108,
\qquad
R_2(X,A)^4=15^4\cdot108=5\,467\,500.
$$
\end{proof}

\begin{cor}[Jet moduli morphism for cubic fourfolds]
\label{cor-cubic-fourfold-jet-moduli}
Let $M_{\rm cub}$ be the coarse moduli space of smooth cubic
fourfolds and let $M_{\rm cub}^{\rm jet}$ be the open locus on which
the associated Pl\"ucker-polarised Fano variety is $2$-jet stable.
Then $M_{\rm cub}^{\rm jet}$ is nonempty and dense, of dimension
$20$, and the jet rule gives a morphism
$$
\rho_2:M_{\rm cub}^{\rm jet}\longrightarrow M_{\Xi'},
\qquad
\Xi'=\bigl(4,\Phi_1,\{5\,467\,500\},5\,467\,500t^4\bigr).
$$
This morphism is injective on geometric points and quasi-finite.
Consequently, the normalisation of its reduced image closure is
a normal projective compactification of $M_{\rm cub}^{\rm jet}$.
\end{cor}

\begin{proof}
Let $T\subseteq\PP^{55}$ be the parameter space of smooth
cubic fourfolds. The coarse moduli space $M_{\rm cub}$ is
the geometric GIT quotient of $T$ by $\operatorname{PGL}_6$,
acting with finite stabilisers. In particular, it is normal,
irreducible, separated and of finite type, of dimension
$55-35=20$.

As in the proof of Theorem~\ref{thm-cubic-fourfold-fano-jets},
$2$-jet stability of the Pl\"ucker-polarised Fano variety
defines a nonempty open subset $T^{\rm jet}\subseteq T$.
Since the condition is invariant under projective equivalence,
this descends to a nonempty dense open subset
$M_{\rm cub}^{\rm jet}$ of $M_{\rm cub}$.
By Proposition~\ref{prop-cy-jet-moduli}, the relative jet
construction over $T^{\rm jet}$ gives a family of stable
minimal models with numerical data $\Xi'$.
Its classifying morphism is invariant under projective
equivalence, hence descends to the morphism $\rho_2$.

Since hyperk\"ahler varieties are simply connected, the
Kummer sequence (see \cite[Tag 03PK]{Stacks}) implies that
$\Pic(X)$ is torsion-free. Thus $15A\sim R_2$ uniquely
determines $A$ as a class on a fixed $X$; in particular,
the polarised Fano variety $X,A$ is determined by the marked
variety $X,R_2$. The original cubic fourfold is determined
by its polarised Fano variety, by the Beauville--Donagi
correspondence and the global Torelli theorem for cubic
fourfolds \cite{BeauvilleDonagi1985,Voisin1986}.
Therefore $\rho_2$ is injective on geometric points,
hence quasi-finite.

Since $M_{\rm cub}^{\rm jet}$ is normal and we work in
characteristic zero, the normalisation construction of
Subsection~3.11 gives the asserted normal projective
compactification.
\end{proof}

\subsection{Fano varieties}

Suppose that $X$ is a smooth Fano variety of dimension $d$
and that $X,-K_X$ is $m$-jet-stable. Then
$$
R_m(X,-K_X)\in |-q_{d,m}K_X|,
$$
where
$$
q_{d,m}
=
r_{d,m}-c_{d,m}
=
\frac{d+1-m}{d+1}\binom{d+m}{d}.
$$
Thus the jet construction produces an intrinsic anticanonical marking. Notice that
$q_{d,m}>0$ for $m\leq d$, while $q_{d,d+1}=0$. In the latter case the jet
divisor vanishes, hence the jet evaluation morphism is an isomorphism everywhere.
The model example is
$$
X=\PP^d,\qquad -K_X=(d+1)H,
$$
for which the $(d+1)$-jet map is an isomorphism (\ref{prop-projective-space-jets}), where $H$ is a hyperplane.

More generally, suppose that some canonically determined process produces an
effective divisor
$$
D_X\sim -qK_X,\qquad q>0.
$$
Then
$$
K_X+tD_X\sim (1-qt)K_X.
$$
Consequently, the log canonical divisor $K_X+tD_X$ is
anti-ample for $t<1/q$, $\Q$-linearly trivial for
$t=1/q$, and ample for $t>1/q$. Subject to the appropriate
singularity conditions, these correspond to the log Fano,
log Calabi--Yau and log general type settings, respectively.
In particular, if $(X,tD_X)$ is lc for some $t>1/q$, then $(X,\frac{1}{q}D), D$ is a stable Calabi-Yau pair,
and one can try to use the corresponding moduli of stable Calabi-Yau pairs to compactify the
original Fano moduli problem. On the other side of the wall, the same marking may
interact with K-moduli. 

\begin{exa}[Del Pezzo surfaces]
Already for del Pezzo surfaces the jet construction gives instructive
examples. If $S$ is a smooth del Pezzo surface of degree
$$
e=K_S^2,
$$
then by Riemann-Roch
$$
h^0(S,-K_S)=e+1.
$$
Since
$$
r_{2,m}=\binom{m+2}{2},
$$
the equality $h^0(S,-K_S)=r_{2,m}$ occurs precisely in the following three cases:
$$
(e,m)=(2,1),(5,2),(9,3).
$$
For a del Pezzo surface of degree $2$, then $|-K_S|$ is base point free and its associated morphism
$$
S\longrightarrow\PP^2
$$
is a double cover branched over a plane quartic, and the first jet divisor is its
ramification divisor
$$
R_1(S,-K_S)\in |-2K_S|;
$$
see \ref{cor-jets-projective-space-covers}.

Now let $S$ be a del Pezzo surface of degree $5$.
Then $S$ is the blow-up of $\PP^2$ at four points
$p_1,\ldots,p_4$ in general position, and $-K_S$ is
very ample. We show that $S,-K_S$ is $2$-jet stable.
Otherwise, since $h^0(S,-K_S)=6=r_{2,2}$, there is
an anticanonical divisor of multiplicity at least
three at a general point of $S$. Its pushforward
to $\PP^2$ is a cubic passing through the four points
$p_i$ and having multiplicity three at a general
point $q$. Such a cubic is a union of three lines,
counting multiplicities, passing through $q$.
But the four lines joining $q$ to the $p_i$ are
distinct, a contradiction.

Moreover, every $(-1)$-curve $C$ is contained in
the support of the second jet divisor: indeed,
since $(-K_S)\cdot C=1$, the second-jet evaluation
on $C$ is not surjective, hence neither is the
second-jet evaluation on $S$ at any point of $C$.
On the other hand, the sum of the ten $(-1)$-curves
is linearly equivalent to $-2K_S$, and the
determinant formula gives
$$
R_2(S,-K_S)\in |-2K_S|.
$$
Thus $R_2(S,-K_S)$ is precisely the reduced union
of the ten $(-1)$-curves on $S$.

Finally, for the degree $9$ surface $S=\PP^2$ one has
$$
R_3(\PP^2,-K_{\PP^2})=0.
$$
Thus even this elementary sequence ranges from a ramification divisor, through a
distinguished configuration of exceptional curves, to the maximally homogeneous
case where the marking disappears.
\end{exa}

\begin{exa}[Smooth Fano threefolds]
Smooth Fano threefolds provide a richer testing ground.
By the classification of smooth Fano threefolds
(see \cite[Section 12.2]{Iskovskikh-Prokhorov}),
for $\rho(X)=1$ there are $17$ deformation families:
$\PP^3$, the smooth quadric $Q^3$, the five index-two
del Pezzo threefolds
$$
-K_X\sim2H,\qquad H^3=1,\ldots,5,
$$
and the ten index-one families of genus
$$
g=2,3,4,5,6,7,8,9,10,12,
$$
where $(-K_X)^3=2g-2$.

The classification supplies many natural divisor rules besides jets. For a general
index-one threefold, the Hilbert scheme of anticanonical lines
$$
-K_X\cdot L=1
$$
is a curve; see \cite[4.2.2, 4.4.13, 4.2.8, 4.5.10]
{Iskovskikh-Prokhorov} when $-K_X$ is very ample and \cite[Sections 3--4]{Markushevich1983} otherwise. The universal family of the lines sweeps out a canonically determined surface
$D_{\rm lines}(X)$. Since $\Pic(X)=\Z[-K_X]$, one has
$$
D_{\rm lines}(X)\sim -qK_X
$$
for some $q>0$. Thus the geometry of minimal rational curves itself produces an
intrinsic marking.

The index-two families give other elementary examples. If
$X=(F=0)\subset\PP^4$ is a smooth cubic threefold, then $-K_X=2H$ and the
Hessian of the cubic gives a canonically determined divisor
$$
D_{\rm Hess}(X)
=
X\cap
\left\{
\det\left(\frac{\partial^2F}{\partial x_i\partial x_j}\right)=0
\right\}
\in |5H|
=
\left|-\frac52K_X\right|;
$$
one can check that the Hessian does not identically vanish on $X$.

If $f:X\to\PP^3$ is a smooth quartic double solid with
branch surface $B$, and $H$ is the pullback of a hyperplane,
then $-K_X\sim2H$. The ramification divisor $R$ is
canonically determined by $X$ and satisfies
$$
R\in|-K_X|,\qquad
f^*B=2R\in|-2K_X|.
$$

For the quintic del Pezzo threefold
$V_5=G(2,5)\cap\PP^6\subset\PP^9$, the special lines,
that is, those with normal bundle
$\mathcal O_L(-1)\oplus\mathcal O_L(1)$, form a canonical
one-dimensional subfamily of its Hilbert scheme of lines,
parametrised by a smooth conic. The special lines are precisely the tangent lines to a
rational normal sextic curve in $V_5$, and their reduced
union is a quadric section of $V_5\subset\PP^6$, hence
an anticanonical surface
$$
D_{\rm sp}\in|-K_{V_5}|;
$$
see \cite[Sections 1.1.2 and 1.2]{Dubouloz-Kishimoto}.
This example lies on the numerical log Calabi--Yau wall:
$K_{V_5}+D_{\rm sp}\sim0$.

At the opposite extreme, $\PP^3$ and $Q^3$ admit no
nonzero effective divisor determined functorially by
the variety alone: their automorphism groups act
transitively (see \cite[Section 2.1]{Coskun2011}
for quadrics), while a functorially assigned divisor
would have to be invariant under every automorphism.

These threefold examples also suggest a new moduli
application. Suppose that
$$
D_X\sim_\Q-qK_X,\qquad q>1,
$$
and that $(X,tD_X)$ is lc for some $t>1/q$.
Then the assignment
$$
X\longmapsto \left(X,\frac1qD_X\right),D_X
$$
associates a stable Calabi--Yau pair to $X$.
If this construction is compatible with families and
gives a morphism to a fixed moduli space of stable
Calabi--Yau pairs, the induced morphism of coarse moduli
spaces is injective on geometric points, since the
underlying variety $X$ is recovered from the marked object.
Thus, assuming that the source coarse moduli space is
normal, separated and of finite type, the normalisation
construction of Subsection~\ref{subsec-rule-compactification} gives a normal projective
compactification.

Different divisor rules may produce different
compactifications of the same open moduli space.
There is no reason for these compactifications to coincide
with K-moduli. Comparing these compactifications provides
another natural direction.

There are many further variants. Replacing $-K_X$ by $-aK_X$ gives
$$
R_m(X,-aK_X)
\in
|-(ar_{d,m}-c_{d,m})K_X|
$$
whenever the corresponding jet map is square and generically invertible. Thus
higher anticanonical systems may produce markings even when $|-K_X|$ does not
satisfy the required rank condition.
\end{exa}

\subsection{Evaluation bundles}
\label{subsec-evaluation}

Assume in this subsection that $X$ is smooth projective and $A$ is a
globally generated Cartier divisor. Its evaluation bundle
$M_A$ is defined by the top row of the following
commutative diagram with exact rows:
\begin{equation}\label{eq-evaluation-bundle}
\begin{array}{ccccccccc}
0&\to&M_A
&\to&H^0(X,A)\otimes_k\mathcal O_X
&\to&\mathcal O_X(A)&\to&0\\
&&\downarrow{\gamma_A}
&&\downarrow{j_A^1}
&&\downarrow{\mathrm{id}}\\
0&\to&\Omega_X^1\otimes\mathcal O_X(A)
&\to&P_X^1(A)
&\to&\mathcal O_X(A)&\to&0.
\end{array}
\end{equation}
The evaluation bundle $M_A$ is locally free of rank
$h^0(X,A)-1$. The bottom row is the first principal-parts
exact sequence, and the natural morphism
\begin{equation}\label{eq-sheaf-gaussian-map}
\gamma_A:M_A\to\Omega_X^1\otimes\mathcal O_X(A)
\end{equation}
is induced by restricting $j_A^1$ to $M_A$.
Explicitly, choose a basis $s_i$ of $H^0(X,A)$ and a
local generator $e$ of $\mathcal O_X(A)$, and write
$s_i=a_i e$. For a local relation $\sum_i f_i s_i=0$,
we have
$$
\gamma_A\left(\sum_i s_i\otimes f_i\right)
=
\left(\sum_i f_i\,da_i\right)\otimes e.
$$
The relation $\sum_i f_i a_i=0$ shows that this
expression is independent of the choice of $e$.

Let
$$
f_A:X\to P:=\PP(H^0(X,A))
$$
be the morphism defined by $|A|$. Pulling back the Euler
sequence identifies
$$
M_A\simeq f_A^*\Omega_P^1(1),
$$
under which $\gamma_A$ is the twisted differential
$$
df_A\otimes\operatorname{id}_{\mathcal O_X(A)}:
f_A^*\Omega_P^1\otimes\mathcal O_X(A)
\to\Omega_X^1\otimes\mathcal O_X(A).
$$
Moreover, by the snake lemma applied to
\eqref{eq-evaluation-bundle}, we have
$$
\ker\gamma_A\simeq\ker j_A^1,\qquad
\operatorname{coker}\gamma_A\simeq
\operatorname{coker}j_A^1.
$$
Thus when $X,A$ is $1$-jet stable, we have
$$
D_{\gamma_A}=R_1(X,A).
$$

\subsection{Wronskians}
\label{subsec-relative-jets-wronskians}

For curves, the rank condition alone implies generic invertibility of the jet evaluation map. We recall the classical calculation; see, for example, \cite[Proposition~3.1]{Deopurkar-Patel}.

\begin{lem}
\label{lem-wronskian}
Let $X,A$ be a smooth projective polarised curve of genus $g$
such that
$$
h^0(X,A)=m+1.
$$
Then $X,A$ is $m$-jet stable. Its jet divisor $R_m(X,A)$
is the \emph{Wronskian divisor} of $|A|$, and
$$
\deg R_m(X,A)
=(m+1)\bigl(\deg A+m(g-1)\bigr).
$$
At a closed point $x\in X$, choose a basis
$s_0,\ldots,s_m$ of $H^0(X,A)$ with strictly increasing
vanishing orders
$$
a_0(x)<\cdots<a_m(x),
\qquad a_i(x)=\operatorname{ord}_x(s_i).
$$
These integers are independent of the choice of such
a basis and form the \emph{vanishing sequence} of $|A|$
at $x$. Then
\begin{equation}\label{eq-wronskian-multiplicity}
\operatorname{mult}_x R_m(X,A)
=
\sum_{i=0}^m(a_i(x)-i).
\end{equation}
\end{lem}

\begin{proof}
The existence of a basis as above and the independence
of the vanishing sequence follow from the filtration
$$
H^0(X,A)\supseteq H^0(X,A-x)\supseteq
H^0(X,A-2x)\supseteq\cdots,
$$
whose successive quotients have dimension at most one.

Choose a basis $s_0,\ldots,s_m$ adapted to the vanishing
sequence at $x$, a local parameter $z$ at $x$, and a
local generator $e$ of $\mathcal O_X(A)$.
In the completed local ring $\widehat{\mathcal O}_{X,x}
\simeq k[[z]]$, write $s_j=f_j(z)e$, where
$$
f_j(z)=b_jz^{a_j}+\text{higher-order terms},
\qquad b_j\in k^*,
$$
and $a_j=a_j(x)$.

Let $p_1,p_2:X\times X\to X$ be the two projections,
and put $z_i=p_i^*z$ for $i=1,2$ and $u=z_2-z_1$.
The completed local ring of $X\times X$ at $(x,x)$
is identified with $k[[z_1,z_2]]$, in which the ideal
of the diagonal is generated by $u$.
Thus, using the trivialisation of $p_2^*\mathcal O_X(A)$
given by $p_2^*e$, the completed principal-parts module
at $x$ is identified with
$$
\frac{k[[z_1,z_2]]}{(z_2-z_1)^{m+1}}
\simeq
\frac{k[[z_1]][u]}{(u^{m+1})}
$$
as a module over $k[[z_1]]$ via the first projection.
Under this identification, the jet evaluation sends
$s_j$ to
$$
f_j(z_2)=f_j(z_1+u)
\equiv
\sum_{i=0}^m\frac{1}{i!}
\frac{d^if_j}{dz^i}(z_1)u^i
\pmod{u^{m+1}}.
$$
Hence, with respect to the basis $1,u,\ldots,u^m$
and identifying $z_1$ with $z$, the completed jet
evaluation matrix is
$$
\left(
\frac{1}{i!}\frac{d^if_j}{dz^i}
\right)_{0\leq i,j\leq m}.
$$

By the expression for $f_j(z)$ above, we have
$$
\frac{1}{i!}\frac{d^if_j}{dz^i}
=
z^{a_j-i}\left(b_j\binom{a_j}{i}+O(z)\right).
$$
Factoring $z^{a_j}$ from the $j$-th column and $z^{-i}$
from the $i$-th row over $k((z))$, and using the
Vandermonde identity
$$
\det\left(\binom{a_j}{i}\right)_{0\leq i,j\leq m}
=
\frac{\prod_{0\leq i<j\leq m}(a_j-a_i)}
{\prod_{i=0}^m i!},
$$
we see that the determinant of the jet evaluation matrix
has initial term
$$
\frac{
\left(\prod_{j=0}^m b_j\right)
\left(\prod_{0\leq i<j\leq m}(a_j-a_i)\right)
}{
\prod_{i=0}^m i!
}
z^{\sum_{i=0}^m(a_i-i)}.
$$
Since the $a_i$ are strictly increasing and $k$ has
characteristic zero, the coefficient is nonzero.
This proves generic invertibility and
\eqref{eq-wronskian-multiplicity}.
Moreover, the determinant of the jet evaluation matrix
differs from the classical Wronskian determinant
$$
\det\left(\frac{d^if_j}{dz^i}\right)_{0\leq i,j\leq m}
$$
only by a nonzero constant, so the two constructions
give the same divisor.

Finally, applying Proposition~\ref{prop-relative-jet-divisors}
over $\Spec k$, we have
$$
R_m(X,A)\sim r_{1,m}A+c_{1,m}K_X,
$$
which gives the degree formula since
$$
r_{1,m}=m+1,\qquad
c_{1,m}=\frac{m(m+1)}2,\qquad
\deg K_X=2g-2.
$$
\end{proof}

\begin{cor}[Relative Wronskians]
\label{cor-relative-wronskians}
Let
$$
p:\mathcal X,\mathcal A\to T
$$
be a smooth projective family of relative dimension one with geometrically integral fibres. Suppose that
$$
\mathcal H:=p_*\mathcal O_{\mathcal X}(\mathcal A)
$$
is locally free of rank $m+1$ and its formation commutes with arbitrary base change. Then $p:\mathcal X,\mathcal A\to T$ is an $m$-jet stable family.

The relative Wronskian divisor
$$
R_m(\mathcal X/T,\mathcal A)
$$
is finite and flat over $T$. If the fibres have genus $g$ and
$$
\deg\mathcal A_t=\ell,
$$
then its degree over $T$ is
$$
(m+1)\bigl(\ell+m(g-1)\bigr).
$$
In particular, for genus-one fibres and $\ell>0$, one has $m=\ell-1$ and the relative Wronskian has degree $\ell^2$ over $T$.
\end{cor}

\begin{proof}
Lemma~\ref{lem-wronskian} gives $m$-jet stability on every geometric fibre. Hence Proposition~\ref{prop-relative-jet-divisors} applies and gives a relative effective Cartier divisor
$$
R_m(\mathcal X/T,\mathcal A)
$$
flat over $T$. Since $p$ is projective and its restriction to this divisor has zero-dimensional fibres, the divisor is finite over $T$. Its fibrewise degree is given by Lemma~\ref{lem-wronskian}.

If the fibres have genus one and $\ell>0$, then Riemann--Roch gives
$$
h^0(\mathcal X_t,\mathcal A_t)=\ell.
$$
Since this dimension is $m+1$, we obtain $m=\ell-1$, and the degree formula becomes $\ell^2$.
\end{proof}

\subsection{Toric varieties}
\label{subsec-toric-jets}

For toric varieties, jet stability and jet divisors admit an explicit
combinatorial description. Let $X=X_\Sigma$ be a normal projective toric
variety of dimension $d$, with character lattice $M$ and dense torus
$T$. Assume that $K_X$ is $\Q$-Cartier, so that $X$ is klt.
We impose this assumption for consistency with the
definition of $m$-jet stability; it is not otherwise
needed in the arguments below. 

Let
$$
A=\sum_{\rho\in\Sigma(1)}a_\rho D_\rho
$$
be an ample torus-invariant integral $\Q$-Cartier divisor, and let
$$
P_A=\{u\in M_\R\mid\langle u,v_\rho\rangle\geq-a_\rho
\text{ for all }\rho\in\Sigma(1)\},\qquad S=P_A\cap M,
$$
where $v_\rho$ is the primitive generator of $\rho$.
The characters $\chi^u$, $u\in S$, form a basis of $H^0(X,A)$.

\begin{prop}[Toric jet stability and jet divisors]
\label{prop-toric-jet-criterion}
For $m\geq1$, the following hold.
\begin{enumerate}
\item $X,A$ is $m$-jet stable if and only if $|S|=r_{d,m}$ and the
matrix
$$
V_m(S):=\bigl(u^\alpha\bigr)_{|\alpha|\leq m,\,u\in S}
$$
has nonzero determinant, after choosing a basis of $M\simeq\Z^d$, where 
$$\quad 
\alpha=(\alpha_1,\dots,\alpha_d), \qquad \alpha_i\ge 0, 
 \quad 
|\alpha|=\alpha_1+\cdots+\alpha_d.
$$
\item If $X,A$ is $m$-jet stable, then 
$$
R_m(X,A)=\sum_{\rho\in\Sigma(1)}b_\rho D_\rho,
\qquad
b_\rho=\sum_{u\in S}\bigl(\langle u,v_\rho\rangle+a_\rho\bigr)-c_{d,m}.
$$
In particular, $b_\rho\geq0$. More precisely, if $U_S:=\sum_{u\in S}u$,
then, with the invariant representative $K_X=-\sum_\rho D_\rho$,
$$
R_m(X,A)=r_{d,m}A+c_{d,m}K_X+\operatorname{div}(\chi^{U_S}).
$$
\end{enumerate}
\end{prop}

\begin{proof}
Since the characters $\chi^u$, $u\in S$, form a basis
of $H^0(X,A)$, the rank condition for $m$-jet stability
is $|S|=r_{d,m}$. Assume this condition holds.
Fix $\rho\in\Sigma(1)$ and let
$$
U=X\setminus\bigcup_{\rho'\neq\rho}D_{\rho'}.
$$
Since $v_\rho$ is primitive, we can choose a basis
$e_1,\ldots,e_d$ of $M$ such that
$$
\langle e_1,v_\rho\rangle=1,\qquad
\langle e_i,v_\rho\rangle=0\quad (i\geq2).
$$
Putting $z_i=\chi^{e_i}$, we have
$$
U=\Spec k[z_1,z_2^{\pm1},\ldots,z_d^{\pm1}]
\subseteq\A^d,
$$
where $D_\rho|_U$ is defined by $z_1=0$.

Choose $b=(b_1,\ldots,b_d)\in M$ such that
$b_1=a_\rho$ and $u_i+b_i\geq0$ for every $u\in S$
and every $i$. This is possible since
$$
u_1+a_\rho=\langle u,v_\rho\rangle+a_\rho\geq0
$$
and the other $b_i$ can be chosen sufficiently large.
Since $A|_U=a_\rho D_\rho|_U$, the rational section
$\chi^{-b}$ generates $\mathcal O_X(A)|_U$.
With respect to this generator, the basis section
$\chi^u$ is represented by the monomial
$$
f_u=z^{u+b}=z_1^{u_1+b_1}\cdots z_d^{u_d+b_d}.
$$
Thus the jet evaluation on $U$ is the restriction of
the jet evaluation of these monomials on $\A^d$.

Let $p_1,p_2:\A^d\times\A^d\to\A^d$ be the two
projections and put $w_i=p_2^*z_i-p_1^*z_i$.
Identifying $p_1^*z_i$ with $z_i$, the jet evaluation
of $f_u$ is represented by
$$
p_2^*f_u=(z+w)^{u+b}
\equiv
\sum_{|\alpha|\leq m}
\binom{u+b}{\alpha}z^{u+b-\alpha}w^\alpha
\pmod{(w_1,\ldots,w_d)^{m+1}},
$$
where $\alpha\in\Z_{\geq0}^d$ and
$$
\binom{u+b}{\alpha}
=\prod_{i=1}^d\binom{u_i+b_i}{\alpha_i}.
$$
Here a term is understood to be zero if
$\alpha_i>u_i+b_i$ for some $i$.
Thus, with respect to the basis of the principal-parts
module consisting of the monomials $w^\alpha$ with
$|\alpha|\leq m$, the jet evaluation matrix is
$$
J=\left(
\binom{u+b}{\alpha}z^{u+b-\alpha}
\right)_{|\alpha|\leq m,\,u\in S}.
$$
Factoring $z^{u+b}$ from the column corresponding to
$u$ and $z^{-\alpha}$ from the row corresponding to
$\alpha$ over the function field gives
$$
\det J
=Cz^{\sum_{u\in S}(u+b)-\sum_{|\alpha|\leq m}\alpha},
$$
where
$$
C=\det\left(
\binom{u+b}{\alpha}
\right)_{|\alpha|\leq m,\,u\in S}.
$$
Since
$$
\binom{u+b}{\alpha}
=\frac{u^\alpha}{\alpha!}
+\text{terms of total degree less than }|\alpha|,
$$
where $\alpha!=\prod_{i=1}^d\alpha_i!$, the change-of-basis
matrix from the monomials $u^\alpha$ to these polynomials
is triangular with diagonal entries $1/\alpha!$.
Hence
$$
C=\frac{\det V_m(S)}{\prod_{|\alpha|\leq m}\alpha!}.
$$
It follows that the jet evaluation is generically
invertible if and only if $\det V_m(S)\neq0$, in which
case it is invertible everywhere on $T$.
This proves (1).

For (2), assume that $X,A$ is $m$-jet stable.
By the above calculation, $R_m(X,A)$ is supported on
the toric boundary. Since $z_2,\ldots,z_d$ are invertible
on $U$, the multiplicity of $R_m(X,A)$ along $D_\rho$
is the exponent of $z_1$ in $\det J$. Using
$$
\sum_{|\alpha|\leq m}\alpha_1
=\sum_{l=1}^m\binom{d+m-l}{d}
=\binom{d+m}{d+1}
=c_{d,m},
$$
we obtain
$$
\begin{aligned}
b_\rho
&=\operatorname{mult}_{D_\rho}R_m(X,A)\\
&=\sum_{u\in S}(u_1+b_1)-c_{d,m}\\
&=\sum_{u\in S}
\bigl(\langle u,v_\rho\rangle+a_\rho\bigr)-c_{d,m}.
\end{aligned}
$$
In particular, $b_\rho\geq0$.
Finally, since $|S|=r_{d,m}$, we have
$$
b_\rho=r_{d,m}a_\rho-c_{d,m}
+\langle U_S,v_\rho\rangle.
$$
Together with the formulas
$$
K_X=-\sum_{\rho\in\Sigma(1)}D_\rho,\qquad
\operatorname{div}(\chi^{U_S})
=\sum_{\rho\in\Sigma(1)}
\langle U_S,v_\rho\rangle D_\rho,
$$
this gives
$$
R_m(X,A)
=r_{d,m}A+c_{d,m}K_X+\operatorname{div}(\chi^{U_S}),
$$
as required.
\end{proof}

\begin{exa}[A singular toric surface with nonzero second-jet divisor]
\label{exa-toric-second-jets}
Let $X=X_\Sigma$ be the toric surface defined by the
complete fan $\Sigma$ in $N_\R=\R^2$ whose rays have
primitive generators
$$
v_1=(-1,3),\qquad v_2=(-2,-1),\qquad v_3=(3,-2).
$$
The maximal cones are generated by the consecutive
pairs of rays. Since
$$
\det(v_1,v_2)=\det(v_2,v_3)=\det(v_3,v_1)=7,
$$
the surface $X$ has three cyclic quotient singularities
of order seven.

Let $D_i$ be the toric prime divisor corresponding to
$v_i$ and put $A=7D_2$. The associated polygon is
$$
\begin{aligned}
P_A
&=\{u\in M_\R:
\langle u,v_1\rangle\geq0,\
\langle u,v_2\rangle\geq-7,\
\langle u,v_3\rangle\geq0\}\\
&=\operatorname{Conv}\{(0,0),(3,1),(2,3)\}.
\end{aligned}
$$
One checks that $A$ is Cartier. Since $\rho(X)=1$
and $A$ is nonzero and effective, it is ample. Moreover,
$$
A^2=2!\operatorname{Area}(P_A)=7.
$$

The lattice points of $P_A$ are
$$
S=\{(0,0),(1,1),(2,1),(2,2),(2,3),(3,1)\}.
$$
In particular, $h^0(X,A)=6=r_{2,2}$.
The quadratic evaluation matrix $V_2(S)$, with rows
indexed by the 
$$
\alpha=(0,0),\ (1,0),\ (0,1),\ (2,0),\ (1,1),\ (0,2)
$$
and columns indexed by the elements of $S$ in the
order displayed above, is
$$
V_2(S)=
\begin{pmatrix}
1&1&1&1&1&1\\
0&1&2&2&2&3\\
0&1&1&2&3&1\\
0&1&4&4&4&9\\
0&1&2&4&6&3\\
0&1&1&4&9&1
\end{pmatrix}.
$$
Its determinant is $-8$. Hence, by
Proposition~\ref{prop-toric-jet-criterion},
the polarised surface $X,A$ is $2$-jet stable.

Moreover,
$$
U_S=\sum_{u\in S}u=(10,8),
\qquad c_{2,2}=4.
$$
Thus
$$
\begin{aligned}
b_1&=\langle U_S,v_1\rangle-4=10,\\
b_2&=6\cdot7+\langle U_S,v_2\rangle-4=10,\\
b_3&=\langle U_S,v_3\rangle-4=10.
\end{aligned}
$$
Therefore, by Proposition~\ref{prop-toric-jet-criterion},
we have
$$
R_2(X,A)=10(D_1+D_2+D_3).
$$
\end{exa}

%%%%%%%%%%%%%%%%%%

\small
Caucher Birkar

\textsc{Yau Mathematical Sciences Center, JingZhai, Tsinghua University, Hai Dian District, Beijing, China 100084  } \endgraf
\vspace{0.5cm}
\email{Email: birkar@tsinghua.edu.cn\\}
\pagebreak

\end{document}